\documentclass{amsart}
\usepackage[T1]{fontenc}
\usepackage{lmodern}
\usepackage{amsmath,amssymb,amsthm,booktabs,array}
\usepackage[expansion=false]{microtype}
\usepackage[hidelinks,pdftitle={Stochastic Transport Calculus},pdfauthor={Elena Boguslavskaya}]{hyperref}

\newtheorem{theorem}{Theorem}[section]
\newtheorem{proposition}[theorem]{Proposition}
\newtheorem{lemma}[theorem]{Lemma}
\newtheorem{corollary}[theorem]{Corollary}
\theoremstyle{definition}
\newtheorem{definition}[theorem]{Definition}
\newtheorem{example}[theorem]{Example}
\theoremstyle{remark}
\newtheorem{remark}[theorem]{Remark}
\numberwithin{equation}{section}
\newcommand{\R}{\mathbb R}

\newcommand{\Q}{\mathbb Q}
\newcommand{\N}{\mathbb N}
\newcommand{\E}{\mathbb E}
\newcommand{\Prob}{\mathbb P}
\newcommand{\Var}{\operatorname{Var}}
\newcommand{\Pois}{\operatorname{Pois}}
\newcommand{\one}{\mathbf 1}
\newcommand{\OO}{\mathcal O}
\newcommand{\SSS}{\mathcal S}
\newcommand{\KK}{\mathcal K}
\newcommand{\MM}{\mathcal M}
\newcommand{\II}{\mathcal I}
\newcommand{\FF}{\mathcal F}
\newcommand{\DD}{\mathcal D}
\newcommand{\LC}{\operatorname{lcm}}

\newcommand{\dd}{\mathrm d}
\newcommand{\loc}{\mathrm{loc}}
\newcommand{\intens}{\mathrm{int}}
\newcommand{\fall}[2]{#1^{\underline{#2}}}
\newcommand{\doilink}[1]{\unskip\space\mbox{\url{https://doi.org/#1}}}
\newcommand{\arxiv}[1]{\mbox{\href{https://arxiv.org/abs/#1}{arXiv:#1}}}
\allowdisplaybreaks[2]
\title[Stochastic Transport Calculus]{Stochastic Transport Calculus}
\author{Elena Boguslavskaya}
\thanks{Department of Mathematics, Brunel University of London, Uxbridge UB8 3PH, UK}
\thanks{Corresponding author\enspace \href{mailto:elena@boguslavsky.net}{elena@boguslavsky.net}.\quad
ORCID \href{https://orcid.org/0000-0001-7347-7115}{0000-0001-7347-7115}.}

\date{26 December 2026}

\begin{document}
\begin{abstract}
We introduce stochastic transport calculus, a unifying framework for deterministic and stochastic calculus. The starting point is that different probability models can represent the same deterministic function as an expectation. Given a family of probability laws $(K_x)$, we say that an observable $F$ represents a function $f$ if
\[
                f(x)=\int F(y)\,K_x(\dd y).
\]
For point masses $K_x=\delta_x$ we recover the deterministic setting, $F=f$.

Whenever each function in a common space has a unique representative in each model, matching mean functions allows us to transport differentiation, integration and multiplication together with the identities relating them. We obtain the same result whether we perform a calculation in one model and transfer the result to another or first transfer the inputs and then perform the corresponding calculation.

The resulting calculus depends on how the probability law varies. Different laws may realise the same calculus, while a single law may support different calculi.

We investigate which operations determine the calculus, how the interaction between ordinary and transported multiplication reveals probabilistic information, and under what conditions transported integration gives rise to stochastic integration. We also study which operations and which information are preserved when only restricted averages are available.

We illustrate the framework through Gaussian, Poisson and geometric models, with applications to L\'evy processes, minimum variance estimation and random integer partitions.
\end{abstract}
\maketitle

\section{Introduction}\label{intro}

How can we carry out the same calculation in different probability models? When differentiation becomes a forward difference, what happens to the product rule and the constant of integration?

Consider three ways of representing $x^2$ as an expectation. For $0<x<1$,
\[
  \E[(x+Z)^2-1]=\E[N_x(N_x-1)]
            =\Prob(L_x\ge2)=x^2,
\]
where $Z$ is standard normal, $N_x$ is Poisson of mean $x$, and $L_x$ counts successes before the first failure in independent trials of success probability $x$.

Write $y$ for the observation and $\one_A$ for the indicator of $A$. At $x=0$ the Gaussian example gives the Wick square of $Z$. The others use a falling factorial and an indicator.

To represent $(x^2)'=2x$, we differentiate $y^2-1$ or take the forward difference of $y(y-1)$. Both give $2y$. For the geometric count we replace $\one_{\{y\ge2\}}$ by $2\cdot\one_{\{y\ge1\}}$. In every case the new mean is $2x$.

Let $K_x$ be the law of the observation at parameter $x$. For a measurable function $F$ integrable under each $K_x$, write $(PF)(x)$, or $PF(x)$, for its mean under $K_x$. We call $F$ an \emph{observable} and its mean function $f=PF$ its \emph{symbol}. The three observables $y^2-1$, $y(y-1)$ and $\one_{\{y\ge2\}}$ have the same symbol $x^2$ in their respective models.

In the deterministic model we observe $x$ itself. The law $K_x$ is the point mass $\delta_x$, so $PF(x)=F(x)$ and the observable with symbol $x^2$ is simply $y^2$. Ordinary differentiation, multiplication and integration then act directly on the symbols.

Whenever $f$ determines $F$ within the class under consideration, we may use it as a coordinate for $F$. For example, in the Gaussian model $y^2-1$ and $y^2-1+cy$ both have mean zero at the origin. Their mean functions are $x^2$ and $x^2+cx$, so the family detects every $c\ne0$.

Suppose averaging is a bijection onto a space of symbols and write $A=P^{-1}$. To differentiate $F$, we differentiate its symbol and return to observables. This gives $D_PF=A((PF)')$. We use the same inverse to transport products, primitives and any other specified operations, on their respective domains. We call the resulting system a \emph{stochastic transport calculus}.

Now suppose two averaging maps $P_1,P_2$ are bijections onto the same symbol space, with inverses $A_1,A_2$. The passage from the first model to the second is then
\[
   F\ \xrightarrow{\ P_1\ }\ f\ \xrightarrow{\ A_2\ }\ A_2f,
   \qquad U_{21}=A_2P_1 .
\]
Take the Gaussian and Poisson models in that order, with polynomials as observables and as symbols. The observables $y^2-1$ and $y(y-1)$ correspond because their common symbol is $x^2$. More generally, we can perform a calculation in the first model and transfer the result, or transfer the inputs and perform the corresponding calculation in the second. Proposition~\ref{comparison} makes this statement precise, including the domains of the operations.

We can retain the usual product rule in both models by multiplying the symbols and returning to observables. This gives
\[
 \begin{aligned}
 F\diamond_P G &= A[(PF)(PG)],\\
 D_P(F\diamond_P G)&=(D_PF)\diamond_P G+F\diamond_P(D_PG).
 \end{aligned}
\]
Here $D_PF(y)=F'(y)$ for Gaussian shifts and $D_PF(y)=F(y+1)-F(y)$ for Poisson counts. In the Gaussian model $y\diamond_P y=y^2-1$. In the Poisson model $y\diamond_P y=y(y-1)$. Thus $U_{21}$ preserves transported squares. For the coordinate and its two squares we obtain
\[
 U_{21}y=y,\qquad U_{21}(y^2-1)=y(y-1),\qquad U_{21}(y^2)=y(y-1)+1 .
\]
In either model the mean of the ordinary square exceeds that of the transported square by the variance. For two observables the corresponding difference is their covariance. The constant of integration also has a common meaning. Requiring the mean of the primitive to vanish at $x=0$ gives a centred Gaussian primitive in one model and a sum starting at zero in the other (Section~\ref{examples}).

Transport by an invertible linear map is classical. In probability the choice of what to preserve matters. Privault \cite{PrivTransfer} realises Poisson functionals on Wiener space with their laws unchanged. Vershik and Tsilevich \cite{VT} identify the corresponding orthogonal chaoses by an isometry. We match mean functions. For Brownian shifts and Poisson intensity changes at unit rate, our map on state polynomials agrees with the Hermite--Charlier correspondence after centring the count (Section~\ref{bothito}).

\subsection*{Six foundational questions}
The first two questions concern the construction of the calculus. The third concerns the information needed for stochastic integration. The last three concern the information lost when we restrict the available means.
\begin{enumerate}
\item How does a family of laws give rise to a calculus? (\S\ref{alg})
\item How can we transport the calculus between models, and which operations determine the transport? (\S\ref{calculus})
\item When does a transported primitive give an It\^o integral, and what determines the integrand? (\S\ref{probability})
\item Which observables can restricted averages distinguish? (\S\ref{kernel})
\item Which operations preserve equality of the restricted averages? (\S\ref{multipliers})
\item How many coordinates must we test jointly to recover an observable? (\S\ref{recovery})
\end{enumerate}

\subsection*{Determining the transport}
On polynomial symbols in one variable, multiplication by $t$ and integration from zero give the creation operator $M_P$ and the primitive $J_P$ on observables. Starting from the unit $1$, either operation determines $P$. Indeed, Proposition~\ref{reconstruct} gives
\[
          A(t^n)=M_P^n1=n!\,J_P^n1,\qquad n\ge0 .
\]
The distinction between the two operations emerges when the symbols include exponentials. In Example~\ref{twoaverages}, a Gaussian observation $X$ and an independent count $Y$ supply the two generators of $\R[t,e^t]$,
\[
                 \E_t X=t,\qquad \E_t[(Y-2)/2]=e^t .
\]
Even with the mean of $Y$ and the law at zero fixed, a whole interval of averages can have the same creation operator (Theorem~\ref{rateclassification}). On this space the primitive and the unit still determine the average (Proposition~\ref{anchor} and \cite{JP}).

Readers interested primarily in stochastic integration can pass from Section~\ref{examples} directly to Section~\ref{probability}. The rest of Section~\ref{calculus} examines how much of the average we can recover from individual operations or finite tests.

\subsection*{One law and two calculi}
Let $N$ be a Poisson process of rate $\lambda$ and put $Y_t=N_t-\lambda t$. To increase the mean by $x$, we can translate $Y_t$ by $x$ or change the Poisson mean to $\lambda t+x$ while keeping the centring fixed. Translation gives ordinary differentiation. Varying the intensity gives a forward difference. At the reference law their representatives of $x^2$ differ by $Y_t$. Writing $Y_{s-}$ for the left limit, we obtain
\[
 Y_t^2-\lambda t=\int_0^t(2Y_{s-}+1)\,\dd Y_s,\qquad
 Y_t^2-N_t=\int_0^t 2Y_{s-}\,\dd Y_s .
\]
The integrands differ because the terminal observables differ. Theorem~\ref{charint} relates the Brownian and Poisson integrands in every degree.

\subsection*{How many covariances determine a stochastic integrand?}
Let $X$ be a centred L\'evy process with positive variance and all moments. Fix a polynomial $\Psi$ of degree $p\ge2$ and a maturity $T>0$. We seek a predictable square-integrable $H$ such that
\[
                 \Psi(X_T)-\E\Psi(X_T)=\int_0^T H_s\,\dd X_s .
\]
How much of the law of $X$ do we need to decide whether such an $H$ exists? Even when equality fails, we want to recover the best integrand in mean square.

For translations $PF(x)=\E F(x+X_1)$ the representatives of monomials are the classical Appell polynomials \cite{Ta},
\[
       B_n=P^{-1}(x^n),\qquad \E[B_n(x+X_1)]=x^n .
\]
Comparing the two products at the reference law gives, for $j,k\ge1$,
\[
  \E[(B_j\diamond_P B_k)(X_1)]=0,\qquad
  G_{jk}=\E[B_j(X_1)B_k(X_1)]=\operatorname{Cov}(B_j(X_1),B_k(X_1)).
\]
Each observation gives one exact entry $G_{jk}$. We may choose any pair of indices after seeing the preceding answers. Even the variance $G_{11}$ is initially unknown. The first row gives the cumulants, $G_{1j}=\kappa_{j+1}(X_1)$. Recovering the centred moments through order $2n$ requires $2n-1$ entries (Theorem~\ref{mom}).

\smallskip
\noindent\emph{Deciding exactness (Theorem~\ref{decisioncost}).}
Put $u(s,y)=\E\Psi(y+X_{T-s})$. The two criteria in Corollary~\ref{rowtest} give the following sharp worst-case counts.
\[
 \begin{array}{@{}lcc@{}}
 \text{Is the representation exact?} & \text{Criterion} & \text{Minimum entries}\\
 \midrule
 H_s=\partial_y u(s,X_{s-}) & G_{13}=0 & 1\\
 \text{For some predictable }H & G_{11}G_{13}=G_{12}^2 & 3
 \end{array}
\]
No two entries anywhere in the table suffice for the second decision. For the square, \O ksendal and Sulem \cite[Chap.~2]{OS} identify the two possible laws. Theorem~\ref{single} gives the same conclusion for \emph{any} fixed $\Psi$ of degree at least two at a single positive maturity. Exact representation is possible precisely for scaled Brownian motion or a scaled compensated Poisson process.

\smallskip
\noindent\emph{Recovering the integrand (Theorem~\ref{statecost}).}
At time $0<s<T$ the first $p$ entries of row one determine the polynomial version of the optimal integrand. Combining the Wick product construction \cite{EF}, the cumulant expansion \cite{LM} and the projection of Geiss and Nguyen \cite{GN} gives \eqref{optimalrow} in the form
\[
 H^*(s,y)=\frac1{G_{11}}\sum_{j=1}^p G_{1j}
                     \frac{\partial_y^j u(s,y)}{j!},
 \qquad H_s^*=H^*(s,X_{s-}).
\]
Knowing the state in advance usually saves no observations. Outside a finite set of $y$, even the single value $H^*(s,y)$ requires $p$ entries in the worst case, as many as the whole polynomial. At an exceptional state the minimum can depend on the time remaining.

\subsection*{Restricted averages}
Consider two successive Brownian increments $\xi_1,\xi_2$ with mean displacements $x_1,x_2$. Their difference has symbol $f(x_1,x_2)=x_1-x_2$. When we vary both means together, the difference has mean zero. The integrand still takes opposite signs on the two intervals,
\[
          f(t,t)=0,\qquad (\partial_1 f,\partial_2 f)=(1,-1).
\]
This loss of information raises a question about products. If two observables have the same restricted means, multiplying both by a fixed factor using $\diamond_P$ preserves the agreement. We classify the factors, called \emph{multipliers}, for which ordinary multiplication also preserves it (Theorems~\ref{lapmult} and~\ref{general}). In the polynomial models they minimise variance among polynomial estimators with the same restricted means.

\subsection*{Random partitions}
Draw independent geometric counts $X_i$ with $\Prob_q(X_i\ge a)=q^{ia}$ for integers $a\ge0$ and $0<q<1$. Independently draw a partition of $n$ and write $M_i$ for the number of parts of size $i$. Call a trial successful if $X_i\ge M_i$ for all $i$. For every partition we have
\[
      \Prob_q(X_i\ge M_i\text{ for all }i\mid M)=q^{\sum_i iM_i}=q^n .
\]
At one known $q$, the conditional law of selected counts given success and the joint law of the corresponding multiplicities determine each other (Section~\ref{selectedcoords}). When we vary $q$, the same sums of coefficients govern recovery in the Gaussian, Poisson and geometric models (Theorem~\ref{main}). Individual multiplicity distributions suffice through weight six and can fail at seven (Example~\ref{seven}). The least $r$ for which the joint distributions for every choice of $r$ sizes determine every partition law is of order $\sqrt n$ (Proposition~\ref{growth}).

\section{Stochastic transport calculus}\label{alg}

\subsection{Observables, symbols and operations}\label{stcdefinition}
To use means as coordinates we need a unique observable for each admissible mean function. To transport multiplication we also need the product of two such functions to be admissible.

Let $E$ be a measurable space, $\Theta$ a nonempty set, and $K_x$, $x\in\Theta$, probability measures on $E$. Let $\OO$ be a real unital algebra of measurable functions integrable under each $K_x$. We identify two functions if they agree almost surely under each $K_x$. Let $\SSS$ be a real unital algebra of functions on $\Theta$. Both algebras initially have pointwise multiplication.

\begin{definition}[Stochastic transport calculus]\label{def}
Suppose that averaging defines a linear bijection
\begin{equation}\label{P}
           P:\OO\longrightarrow\SSS,\qquad
           PF(x)=\int_E F(y)\,K_x(\dd y).
\end{equation}
Write $A=P^{-1}$. We call $A$ the \emph{stochastic transport} and $(K_x)_{x\in\Theta}$ a probabilistic realisation of $P$. Fix a collection of operations $L:\operatorname{Dom}L\subseteq\SSS^k\to\SSS$, including ordinary multiplication.

The \emph{stochastic transport calculus} associated with $P$ and this collection is the system of operations $L_P$ on $\OO$ defined by
\begin{equation}\label{definingrule}
 P\bigl(L_P(F_1,\ldots,F_k)\bigr)=L(PF_1,\ldots,PF_k)
\end{equation}
on precisely those tuples for which $(PF_1,\ldots,PF_k)\in\operatorname{Dom}L$. We denote the transported product by $\diamond_P$ and retain the pointwise product on $\OO$.
\end{definition}

Existence and uniqueness in \eqref{definingrule} follow by applying $A$. For multiplication and for a linear operator $L$ the rule gives
\begin{equation}\label{forms}
        F\diamond_P G=A[(PF)(PG)],\qquad
        L_P=ALP,\quad \operatorname{Dom}(L_P)=A(\operatorname{Dom}L).
\end{equation}
\smallskip
\noindent\emph{Notation.}
We write $F,G$ for observables and $f=PF$, $g=PG$ for their symbols. Each row gives the same calculation in the two coordinates.
\begin{center}
\begin{tabular}{@{}lll@{}}
\toprule
 & Observables in $\OO$ & Symbols in $\SSS$\\
\midrule
Corresponding functions & $F=Af$ & $f=PF$\\
Transport of a linear operation & $L_P F$ & $Lf$\\
Product of symbols & $F\diamond_P G$ & $fg$\\
Product of observables & $FG$ & $C_P(f,g)=P(FG)$\\
\bottomrule
\end{tabular}
\end{center}
Thus $C_P$ expresses ordinary multiplication in symbol coordinates. We write $I$ for the identity operator and $1$ for the unit, and often omit $P$ from $\diamond_P$. For $Y$ of law $K_x$, the random variable $(Af)(Y)$ has mean $f(x)$.

Identities pass to the transported operations on their common domain. For instance, cancelling $PA$ in the composition of two unary operations gives $(L_1\circ L_2)_P=(L_1)_P\circ(L_2)_P$, including equality of domains.

For independent $Y,Y'$ with law $K_x$, ordinary multiplication uses $Y$ twice. The mean of the transported square uses both copies. Their difference in means is the variance,
\[
 \begin{aligned}
 P(F^2)(x)-P(F\diamond_P F)(x)
    &=\E[F(Y)^2]-\E[F(Y)F(Y')]\\
    &=\Var_{K_x}(F).
 \end{aligned}
\]

\subsection{From the Wick square to the Wick product}\label{wick}
Take $K_x=N(x,1)$, $\OO=\R[y]$ and $\SSS=\R[x]$. For a standard normal $Z$,
\[
                  PF(x)=\E F(x+Z).
\]
Each $P(y^n)$ is monic of degree $n$, so $P$ is a bijection in each finite degree and hence on all polynomials. By \eqref{forms}, with $H_n$ denoting the inverse image of $x^n$,
\begin{equation}\label{wickproduct}
          F\diamond G=A[(PF)(PG)],\qquad H_n=A x^n .
\end{equation}
Since $\E e^{tZ}=e^{t^2/2}$, the average of $\exp(ty-t^2/2)$ is $e^{tx}$. Comparing coefficients and using $x^jx^k=x^{j+k}$ gives
\begin{equation}\label{wickseries}
 \exp(ty-t^2/2)=\sum_{n\ge0}H_n(y)\frac{t^n}{n!},
 \qquad H_j\diamond H_k=H_{j+k}.
\end{equation}
Thus $H_n$ are the probabilists' Hermite polynomials and $\diamond$ is the Gaussian Wick product. The density ratio of $N(x,1)$ to $N(0,1)$ gives the familiar $S$-transform formula
\[
         PF(x)=\E\big[F(Z)\exp(xZ-x^2/2)\big].
\]
These identities are classical \cite[\S2, Proposition~2.1]{Parczewski}. The series can be read one coefficient at a time.

One can also invert the average successively in each degree by subtracting the inverse images of lower-order terms. For instance,
\[
 \begin{aligned}
 P(y^3)&=x^3+3x,      & H_3(y)&=y^3-3H_1(y)=y^3-3y,\\
 P(y^4)&=x^4+6x^2+3, & H_4(y)&=y^4-6H_2(y)-3=y^4-6y^2+3 .
 \end{aligned}
\]
Hence
\[
         H_2\diamond H_2=H_4,\qquad
         H_2^2=H_4+4H_2+2 .
\]
The constant $2$ is the mean square of $H_2(Z)$. The term $4H_2$ has mean zero at the reference law. Moving the centre to $x$ reveals its contribution,
\[
 P(H_2^2)(x)=x^4+4x^2+2,\qquad P(H_2\diamond H_2)(x)=x^4.
\]

\subsection{Two squares of a Poisson variable}\label{poissonintro}
Does knowing the law at the starting point determine the analogue of the Wick square?

Let $N$ have a Poisson distribution of mean $m>0$ and put $Y=N-m$.
There are two natural candidates for a centred square,
\begin{equation}\label{two}
                  Y^2-m,\qquad Y^2-N .
\end{equation}
Their difference is $Y$. Both have mean zero and give martingales for a Poisson process $(N_t)$ of rate $\lambda$ with its natural filtration $(\FF_t)$. Set $m=\lambda t$ and $Y_t=N_t-\lambda t$. For $s<t$, independent increments give
\[
 \E[Y_t^2-Y_s^2\mid\FF_s]=\lambda(t-s)=\E[N_t-N_s\mid\FF_s].
\]
Subtracting either $\lambda t$ or $N_t$ therefore makes the conditional mean of the increment zero.

The observable representing $x^2$ depends on how we change the mean by $x$. We can shift $Y$ or vary the Poisson intensity. For a polynomial $F$ the respective averages are
\begin{equation}\label{pert}
 P_{\loc}F(x)=\E F(Y+x),\qquad
 P_{\intens}F(x)=\E F(N_x^*-m),\quad N_x^*\sim\Pois(m+x).
\end{equation}
Here $x>-m$ in the second average. The centring constant $m$ remains fixed.
Both averages are invertible since each takes $y^n$ to a monic polynomial of degree $n$. For $P_{\loc}$ this follows from the binomial formula. For $P_{\intens}$ use the monic falling factorial $\fall K n=K(K-1)\cdots(K-n+1)$, with $\fall K0=1$. Shifting the Poisson summation index gives $\E\fall K n=a^n$ for $K\sim\Pois(a)$. Both averages send $y$ to $x$, but they differ on $y^2$.
\[
 \begin{aligned}
 P_{\loc}y^2&=x^2+m, &P_{\loc}^{-1}(x^2)&=y^2-m,\\
 P_{\intens}y^2&=x^2+m+x, &P_{\intens}^{-1}(x^2)&=y^2-y-m .
 \end{aligned}
\]
Evaluating these representatives at $Y$ gives \eqref{two} since $Y+m=N$.

Differentiation with respect to the shift averages $F'$. Differentiation with respect to the Poisson mean averages the forward difference $\Delta F(y)=F(y+1)-F(y)$.
\begin{equation}\label{lower}
 (P_{\loc} F)'=P_{\loc} F',\qquad
 (P_{\intens} F)'=P_{\intens}\Delta F.
\end{equation}
For the second identity, differentiate the Poisson probabilities with respect to their mean. With $p_{-1}=0$ we have
\[
 p_k(a)=e^{-a}\frac{a^k}{k!},\qquad
 p_k'(a)=p_{k-1}(a)-p_k(a)\quad(k\ge0,\ a>0).
\]
Local uniform convergence permits termwise differentiation for polynomials. Shifting the index in the terms involving $p_{k-1}$ gives the forward difference,
\[
 \sum_{k\ge0} F(k-m)p_k'(a)
   =\sum_{k\ge0}\bigl(F(k+1-m)-F(k-m)\bigr)p_k(a).
\]
We shall return to the two squares as stochastic integrals in \eqref{special}.

\subsection{Injectivity and closure under products}
Retain only the Gaussian average at zero. The coordinate $y$ and the zero function have the same mean, so injectivity fails. Even when the average is injective, its range need not be closed under pointwise multiplication.

Consider one Bernoulli trial $Y$ with success probability $p\in(0,1)$. Every function $F$ on $\{0,1\}$ has an affine mean function,
\[
                  (PF)(p)=F(0)+p\{F(1)-F(0)\}.
\]
This determines both $F(0)$ and $F(1)$, yet $Py=p$ and no function of one trial has mean $p^2$ for every $p$. Two independent trials suffice since $\E_p[Y_1Y_2]=p^2$.

In general, $P$ is invertible on its range precisely when $PF=0$ implies $F=0$ almost surely under every $K_x$. If the range is a unital algebra, we may take it as $\SSS$. Each further operation, such as differentiation, must map its stated domain into $\SSS$. Invertibility in Definition~\ref{def} is algebraic. Continuity of the inverse or extension to a completion requires a separate proof.

\smallskip
\noindent\emph{Determining the calculus.}
Fix the observables with their identification, the parameter labels, the symbol algebra and the unit. If $x\in\SSS$ and $M$ is multiplication by $x$, then $M_PF=(Ax)\diamond_P F$. Whenever $M_P$ determines $P$, it recovers all the prescribed operations and their domains by \eqref{definingrule}. A base point for integration, a coupling or a filtration must be supplied when needed. To recover the laws themselves, the observables must determine them.

\subsection{Laplace averaging on a smooth algebra}\label{lapinv}
A polynomial is determined by its values on any nondegenerate interval. To examine the effect of omitting an interval of parameters, we use an algebra containing smooth functions of compact support and closed under differentiation and integration from zero.

Let $\mathcal A$ consist of real $C^\infty$ functions $F$ on $\R$ for which, for every integer $j\ge0$, there exist constants $C_j,d_j\ge0$ such that
\[
                  |F^{(j)}(y)|\le C_j(1+|y|)^{d_j}.
\]
The product rule and the bound for $j=0$ show that $\mathcal A$ has all the stated closure properties. We average over a translation by a random variable with centred Laplace density $\tfrac12 e^{-|y|}$. Write $\partial$ for differentiation, with a subscript when we need to specify the variable. The tails make every average below finite.

\begin{proposition}[Laplace averaging]\label{laplaceinverse}
On $\mathcal A$ the map
\begin{equation}\label{laplace}
       P_LG(x)=\tfrac12\int_{\R}e^{-|x-y|}G(y)\,\dd y
       \qquad\text{has inverse}\qquad A_L=I-\partial^2 .
\end{equation}
\end{proposition}
\begin{proof}
Write the integral as $\E G(x+Z)$ for a Laplace variable $Z$. On bounded sets of $x$, a polynomial in $|Z|$ dominates each derivative of the integrand. Hence $(P_LG)^{(j)}=P_LG^{(j)}$, and the growth bounds pass to these averages by $1+|x+Z|\le(1+|x|)(1+|Z|)$. Split $P_LG=L+R$ at $y=x$, where
\[
 L(x)=\tfrac12e^{-x}\int_{-\infty}^x e^yG(y)\,\dd y,\qquad
 R(x)=\tfrac12e^x\int_x^\infty e^{-y}G(y)\,\dd y .
\]
Then $L'=-L+G/2$ and $R'=R-G/2$. Thus $(P_LG)'=R-L$ and $(P_LG)''=P_LG-G$. This proves $A_LP_L=I$. Commutation with differentiation gives $P_LA_L=I$.
\end{proof}

This classical Green function identity for $I-\partial^2$ also allows one to prescribe a mean under Laplace noise \cite[Theorem~10]{CalLap}. Since the inverse is local, omitting an interval $(a,b)$ can hide a nonzero observable supported there, even though every retained density is everywhere positive. Take $0\ne h\in C_c^\infty((a,b))$. Then
\[
 G=h-h''\ne0,\qquad P_LG=h,\qquad (P_LG)|_{\R\setminus(a,b)}=0.
\]

\section{Transport between models and determination of the average}\label{calculus}

The Poisson squares in \eqref{two} arise from two families through the same law. We compare families by matching mean functions, then reverse the question. When does a single transported operation, together with the unit, determine the average? By \eqref{definingrule} this suffices to recover all the prescribed operations.

\subsection{Multiplying before or after averaging}
Ordinary multiplication of symbols gives $\diamond_P$ on observables. Ordinary multiplication of observables gives $C_P$ on symbols. The distinction is between using two independent copies and using the same outcome twice.

\begin{proposition}[Two products]\label{products}
Recall the products from Section~\ref{stcdefinition},
\begin{equation}\label{twoP}
 F\diamond_P G=A[(PF)(PG)],\qquad
 C_P(f,g)=P[(Af)(Ag)] .
\end{equation}
Both products are commutative, associative and unital. If $Y,Y'$ are independent with law $K_x$, then
\begin{equation}\label{shared}
 P(FG)(x)=\E[F(Y)G(Y)],\qquad
 P(F\diamond_P G)(x)=\E[F(Y)G(Y')].
\end{equation}
Consequently $C_P(f,g)(x)-f(x)g(x)$ is the covariance of $(Af)(Y)$ and $(Ag)(Y)$. For each $x$ this difference is a positive semidefinite bilinear form.
\end{proposition}
\begin{proof}
The bijections $P$ and $A$ carry their respective products in \eqref{twoP} to pointwise multiplication and fix $1$. Independence gives \eqref{shared}. For $f=g$ the difference is a variance.
\end{proof}

For the classical algebraic construction by a linear bijection fixing $1$ and its application to Wick polynomials, see Ebrahimi-Fard et al.\ \cite[preprint, Remark~5.2 and Theorem~5.3]{EF}. Here the difference in symbol coordinates records the covariance at \emph{each} parameter.

To average a product at two parameters $x,x'$, one must specify how the two laws are coupled. For a fair sign $R$, the pairs $(R,R)$ and $(R,-R)$ have the same marginals and opposite expected products,
\[
                    \E[R^2]=1,\qquad \E[R(-R)]=-1 .
\]

\subsection{Transport between probability models}
Matching observables by their mean functions requires no coupling of the models.

\begin{proposition}[Comparison]\label{comparison}
Let $P_i:\OO_i\to\SSS$ be averaging bijections as in \eqref{P}, with inverses $A_i$. For each pair define
\[
                 U_{ji}=A_jP_i:\OO_i\longrightarrow\OO_j .
\]
The map $U_{21}$ intertwines all the transported operations, mapping each domain onto the corresponding domain. In particular, for a unary operation $L$ and for multiplication,
\[
 U_{21}L_{P_1}=L_{P_2}U_{21},\qquad
 U_{21}(F\diamond_{P_1}G)=(U_{21}F)\diamond_{P_2}(U_{21}G).
\]
It preserves ordinary products if and only if $C_{P_1}=C_{P_2}$. For three such averages, $U_{32}U_{21}=U_{31}$.
\end{proposition}
\begin{proof}
The claims about transported operations follow by cancellation of $P_i A_i$. For $F=A_1 f$, $G=A_1g$,
\[
 P_2 U_{21}(FG)=C_{P_1}(f,g),\qquad
 P_2[(U_{21}F)(U_{21}G)]=C_{P_2}(f,g).
\]
Use injectivity of $P_2$. For the last identity cancel $P_2A_2$ in $A_3P_2A_2P_1$.
\end{proof}

The composition rule lets us calculate in a convenient intermediate model. For the two Poisson families in \eqref{pert}, the map $U=P_{\intens}^{-1}P_{\loc}$ carries one centred square to the other but fails to preserve the ordinary square of $y$,
\[
 Uy=y,\qquad U(y^2-m)=y^2-y-m,\qquad
 U(y^2)=y^2-y\ne(Uy)^2.
\]

\subsection{Differentiation, creation and the constant of integration}
On symbols we use differentiation, multiplication by the coordinate and integration from zero,
\[
        Df=f',\qquad Mf=xf,\qquad Jf(x)=\int_0^x f(v)\,\dd v .
\]
Their transports are $D_P$, $M_P$ (creation) and $J_P$ (the primitive based at zero). On a differentiable function algebra closed under these operations, the product rule gives
\[
 D_P(F\diamond_P G)=(D_P F)\diamond_P G+F\diamond_P(D_PG).
\]
In the same way $DJ=I$ and $JDf=f-f(0)1$ give
\begin{equation}\label{primitive}
          D_P J_P F=F,\qquad J_P D_P F=F-(PF)(0)1 .
\end{equation}
Thus the integration constant is fixed by the mean $(PJ_PF)(0)=0$. For polynomial symbols we can also use these formulas on a parameter interval excluding zero, by unique polynomial extension. With $B_n=A x^n$ we obtain
\begin{equation}\label{monomialops}
 D_P B_n=nB_{n-1},\qquad M_P B_n=B_{n+1},\qquad
 J_P B_n=\frac{B_{n+1}}{n+1},\qquad B_j\diamond_P B_k=B_{j+k},
\end{equation}
where $D_P B_0=0$. Applying $P$ verifies all four rules. In particular, starting from $1$, either raising operation recovers the entire basis.

\begin{proposition}[Reconstruction from one operation]\label{reconstruct}
If $\SSS=\R[x]$, the unit together with either $M_P$ or the primitive $J_P$ based at zero determines $P$. In particular, if $F=p(M_P)1$, then
\[
                     F\diamond_P G=p(M_P)G .
\]
\end{proposition}
\begin{proof}
Since $A1=1$, iteration of \eqref{monomialops} gives
\[
             A x^n=M_P^n1=n!\,J_P^n1,\qquad n\ge0 .
\]
Either formula determines $A$ on a basis, hence also its inverse $P$. In particular $Ap=p(M_P)1$. Now $PF=p$ and $P(p(M_P)G)=p\,PG$, proving the product formula.
\end{proof}

In this proof only the \emph{symbols} need be polynomials in one variable. The observables may include indicators (Section~\ref{examples}). The proof uses the raising operator construction of the monomiality principle \cite[preprint, (4)--(7)]{Bla}, with divided powers $x^n/n!$ for integration. For differentiation and finite differences see finite operator calculus \cite{Rota}.

\subsection{The Gaussian operators}
For the Gaussian average in Section~\ref{wick}, $B_n=H_n$. Differentiation under the average and Gaussian integration by parts, $P(yF)=xPF+P(F')$, give the derivative $D_P$ and the creation operator $\delta=M_P$,
\begin{equation}\label{wickops}
       D_P F=A\partial_x PF=F',\qquad
       \delta F=A[xPF]=y\diamond F=yF-F'.
\end{equation}
Thus creation is Wick multiplication by $y$, and \eqref{monomialops} gives
\begin{equation}\label{wickprimitive}
                 J_P H_n=\frac{H_{n+1}}{n+1}.
\end{equation}
For example $\delta y=y^2-1$, while the centred primitive of $y$ is $(y^2-1)/2$. We shall see the same factor in the Brownian and Poisson integrals in Section~\ref{sameprimitive}.

\subsection{Appell polynomials for random translations}
The Hermite polynomials in the Gaussian example belong to a larger family. For translation by a random variable $Z$ with moments of all orders, the Appell polynomial $B_n$ of $Z$ is characterised by the mean identity \cite[preprint, Proposition~2.7]{Ta}
\[
                   \E[B_n(x+Z)]=x^n .
\]
On polynomials $PF(x)=\E F(x+Z)$ is invertible since $P(y^n)$ is monic of degree $n$. Hence $B_n=A x^n$. With $M_Z(t)=\sum_{n\ge0}\E[Z^n]t^n/n!$, we have the formal series identity
\begin{equation}\label{appell}
     \sum_{n\ge0} B_n(y)\frac{t^n}{n!}=\frac{\exp(ty)}{M_Z(t)}.
\end{equation}
Applying $P$ to the right side gives $\exp(tx)$. Each coefficient uses only finitely many moments, so \eqref{appell} requires no exponential moment assumption. Differentiation commutes with translations, and multiplication of monomials adds their degrees. Hence
\[
  D_P=\partial_y,\qquad B_n'=nB_{n-1}\quad(n\ge1),\qquad
  B_j\diamond_P B_k=B_{j+k}.
\]
For standard normal $Z$ this construction recovers \eqref{wickseries}.

The same normalisation applies to a superposition of exponentials. Let $\mu$ be a finite signed measure on $\R$. Suppose $\E e^{tZ}<\infty$ for $|\mu|$-almost every $t$ and both integrals below converge absolutely at every real argument. Then
\[
 f(x)=\int_{\R} e^{tx}\,\mu(\dd t),\qquad
 F(y)=\int_{\R}\frac{e^{ty}}{\E e^{tZ}}\,\mu(\dd t)
 \quad\Longrightarrow\quad PF=f .
\]
At $y=x+Z$, the integral of the absolute value against $|\mu|$ has expectation $\int e^{tx}\,|\mu|(\dd t)<\infty$. Thus Fubini's theorem applies. Wherever $P$ is invertible on a class containing $F$, we have $F=Af$. Boguslavskaya \cite[Definition~2.1, (2.1)]{BogA} introduced the $A$-transform using the bilateral Laplace transform. Boguslavskaya and Shishkina \cite[\S7.1]{BS} give the Laplace version under the name \emph{Appell integral transform}.

\subsection{Creation and the cumulants of the noise}\label{creationmoments}
For random translations, the difference between multiplication by $y$ and creation depends on the \emph{cumulants} $\kappa_j$ of $Z$, defined by the formal series
\[
       K_Z(t)=\log M_Z(t)=\sum_{j\ge1}\kappa_j\frac{t^j}{j!}.
\]
For example $\kappa_1=\E Z$ and $\kappa_2=\Var Z$. The formal logarithm is defined because $M_Z(0)=1$.

\par\ifdim\dimexpr\pagegoal-\pagetotal\relax<10\baselineskip\newpage\fi
\begin{proposition}[Creation for a random translation]\label{creation}
For every polynomial $F$,
\begin{equation}\label{raiseappell}
       M_P F=yF-\sum_{j\ge0}\frac{\kappa_{j+1}}{j!}\,\partial_y^j F .
\end{equation}
The sum ends at the degree of $F$.
\end{proposition}
\begin{proof}
Put $W(t,y)=\exp(ty)/M_Z(t)$. Differentiating the series in \eqref{appell} with respect to $t$ replaces $B_n$ by $B_{n+1}$, so $\partial_t W=M_P W$ coefficientwise. Differentiating the quotient gives $(y-K_Z'(t))W$. Since $\partial_y^jW=t^jW$, comparison of coefficients proves \eqref{raiseappell} on every $B_n$, hence on every polynomial.
\end{proof}

Formula~\eqref{raiseappell} is also the Appell case of the Sheffer raising formula \cite[preprint, (12)]{Bla}, with lowering series $z$ and invertible series $M_Z(z)$. The formal computation only requires moments.

Only the first two cumulants contribute for a Gaussian law. For $Z=N-m$ with $N\sim\Pois(m)$, the series is $K_Z(t)=m(e^t-1-t)$. For translations the higher derivatives in \eqref{raiseappell} sum to a forward difference by Taylor's formula,
\[
 M_{P_{\loc}}F(y)=yF(y)-m\sum_{j\ge1}\frac{F^{(j)}(y)}{j!}
                =yF(y)-m\Delta F(y).
\]
For the two averages in \eqref{pert}, applying creation to $y$ and evaluating at $Y$ gives the two squares in \eqref{two},
\[
 M_{P_{\loc}}y=y^2-m,\qquad M_{P_{\intens}}y=y^2-y-m .
\]

The difference between the two orders of composition, called the \emph{commutator}, follows from $D(xf)-xDf=f$,
\[
                    D_PM_P-M_PD_P=I .
\]
Neither this identity nor $D_P$ alone determines $P$. Every random translation here gives $D_P=\partial_y$, whereas creation depends on the cumulants through \eqref{raiseappell}.

\subsection{Three families with the same symbols}\label{examples}
The symbol $u^a$ can also be a probability. In the third row, $X$ counts successes before the first failure in independent trials of success probability $u$. In all three rows $PB_a=u^a$ for $a\in\N_0=\{0,1,2,\ldots\}$, with $B_0=1$ and $D_P1=0$.
\begin{center}
\begin{tabular}{@{}lll@{}}
\toprule
Law of $X$ & $B_a(y)$ & $D_P$ on the basis\\
\midrule
$N(u,1)$ & $H_a(y)$ & $\partial_y$\\
$\Pois(u)$ & $\fall{y}{a}=y(y-1)\cdots(y-a+1)$ & $\Delta$\\
$\Prob_u(X\ge a)=u^a$ & $\chi_a(y)=\one_{\{y\ge a\}}$ & $\chi_a\mapsto a\chi_{a-1}$ ($a\ge1$)\\
\bottomrule
\end{tabular}
\end{center}
The parameter ranges are $\R$, $(0,\infty)$ and $(0,1)$ respectively. Restricting all three to $(0,1)$ preserves polynomial identities. The first two models use polynomial observables. In the third, finite linear combinations of the $\chi_a$ are eventually constant and form an algebra since $\chi_a\chi_b=\chi_{\max(a,b)}$.

The Gaussian assertion follows from \eqref{appell}. Shifting the Poisson summation index by $a$ gives $\E_u\fall X a=u^a$, and $\Delta\fall y a=a\fall y{a-1}$ for $a\ge1$. The geometric assertion follows from the tail probabilities. This proves bijectivity in each case. In particular, for each of the three models
\begin{equation}\label{raise}
 B_a\diamond_P B_b=B_{a+b},\qquad J_P B_a=B_{a+1}/(a+1).
\end{equation}
In the Poisson row, telescoping gives $(J_PF)(y)=\sum_{j=0}^{y-1}F(j)$, with the empty sum equal to zero. The forward difference obeys the Leibniz rule for $\diamond_P$. For the ordinary product there is an extra term,
\[
 \begin{aligned}
 \Delta(F\diamond_P G)&=(\Delta F)\diamond_P G+F\diamond_P(\Delta G),\\
 \Delta(FG)&=(\Delta F)G+F(\Delta G)+(\Delta F)(\Delta G).
 \end{aligned}
\]

\smallskip
\noindent\emph{From a Gaussian primitive to a finite sum.}
Take the Gaussian and Poisson rows in that order. Proposition~\ref{comparison} gives $U_{21}H_a=\fall{y}{a}$, hence
\[
       U_{21}(F')=\Delta(U_{21}F),\qquad
       (U_{21}J_{P_1}F)(k)=\sum_{j=0}^{k-1}(U_{21}F)(j)
       \quad(k\in\N_0).
\]
The ordinary primitive $J_{P_1}F$ has its constant chosen to give mean zero under the standard Gaussian law. In the Poisson model this means vanishing at $k=0$, by polynomial extension to $u=0$.

The centred Gaussian primitive of $y^2$ is $y^3/3$. To transfer this calculation, write both polynomials in the Hermite basis,
\[
                 y^2=H_2+1,\qquad y^3/3=H_3/3+H_1 .
\]
Starting with the Wick square $H_2$ instead of $y^2$ removes $1$ from each summand in the Poisson model and hence $k$ from the sum,
\[
 \begin{aligned}
 \sum_{j=0}^{k-1}\bigl(j(j-1)+1\bigr)&=\frac{k(k-1)(k-2)}{3}+k,\\
 \sum_{j=0}^{k-1}j(j-1)&=\frac{k(k-1)(k-2)}{3}.
 \end{aligned}
\]

The transported square of $\chi_1$ tests for two successive successes. Its ordinary square tests the same success twice. Squaring a Poisson count includes pairs in which the same point is chosen twice. Compare the corresponding transported squares,
\[
 \begin{aligned}
 \chi_1\diamond_P\chi_1&=\chi_2,&\chi_1^2&=\chi_1,\\
 y\diamond_P y&=y(y-1),& y^2&=y(y-1)+y .
 \end{aligned}
\]

For the centred intensity family in \eqref{pert} the monic Charlier polynomials satisfy
\begin{equation}\label{char}
 \sum_{a\ge0}(P_{\intens}^{-1} x^a)(y)\frac{t^a}{a!}
       =e^{-mt}(1+t)^{y+m}.
\end{equation}
Indeed its mean under $N_x^*-m$ is $e^{xt}$. At $x=0$ the expected product of two such series at $s,t$ is $e^{mst}$. Thus the polynomials are orthogonal with squared norms $a!m^a$. Already at degree two, orthogonality to $Y$ selects the intensity square in \eqref{two}. Indeed $\E Y^3=m$ and $N=Y+m$, so
\[
   \E[(Y^2-m)Y]=m,\qquad \E[(Y^2-N)Y]=m-\E[Y^2]=0.
\]

\smallskip
\noindent\emph{From one Poisson family to the other.}
At the same reference law, translating the observation gives an Appell basis lowered by differentiation. Varying the intensity gives a Charlier basis lowered by the forward difference. For the two averages in \eqref{pert} and $n\ge1$,
\[
 \begin{aligned}
 B_n^{\loc}&=P_{\loc}^{-1}x^n, & \partial_y B_n^{\loc}&=nB_{n-1}^{\loc},\\
 B_n^{\intens}&=P_{\intens}^{-1}x^n, & \Delta B_n^{\intens}&=nB_{n-1}^{\intens}.
 \end{aligned}
\]
Both bases start with $1$. Write $S(n,k)$ for the Stirling numbers of the second kind.

Privault's relation between generalised Bell and Charlier polynomials \cite[(2.1) and Proposition~4.1]{PrivBell} then takes the form
\begin{equation}\label{stirling}
 B_n^{\loc}(y)=\sum_{k=0}^n S(n,k)\,B_k^{\intens}(y).
\end{equation}
Indeed, substituting $e^t-1$ for the series variable in \eqref{char} gives
\[
 e^{-m(e^t-1)}e^{(y+m)t}
       =\exp\{yt-m(e^t-1-t)\}.
\]
This is the translation series in \eqref{appell}. Comparing coefficients using
$(e^t-1)^k/k!=\sum_{n\ge k}S(n,k)t^n/n!$ proves \eqref{stirling}.
For $n=2$ the two polynomials differ by the linear term $B_1^{\intens}(y)=y$. Evaluating at $Y=N-m$ as in \eqref{two} gives
\[
                B_2^{\loc}(Y)-B_2^{\intens}(Y)=(Y^2-m)-(Y^2-N)=B_1^{\intens}(Y)=Y .
\]
For the symbol $x^2/2$ this accounts for the extra $1/2$ in the integrand obtained by translation in \eqref{special}.

\subsection{A smooth product under Laplace averaging}
The operations also make sense on the whole class $\mathcal A$ of Section~\ref{lapinv}. For $f=P_L F$ and $g=P_L G$ we can write the product without a series. Apply $I-\partial^2$ to $fg$ to obtain
\[
 F\diamond_{P_L}G=fg-f''g-2f'g'-fg'' .
\]
Here the functions on the right are evaluated at the state variable. For instance $P_L(\sin)(x)=\frac12\sin x$, since $A_L(\frac12\sin)=\sin$. Consequently
\[
 (\sin\diamond_{P_L}\sin)(y)=\frac{1-5\cos(2y)}8,
 \qquad \sin^2 y=\frac{1-\cos(2y)}2 .
\]
The two averages at zero are $0$ and $2/5$, respectively. The derivative is still ordinary differentiation. For the primitive of $F$ we get
\[
    J_{P_L}F(y)=\int_0^y f(s)\,\dd s-f'(y)
               =\int_0^y F(s)\,\dd s-f'(0).
\]
The last constant enforces zero mean under the centred Laplace law.

Applying $I-\partial^2$ to $xf(x)$ gives $M_{P_L}F(y)=yF(y)-2f'(y)$. Its iterates on $1$ span only the polynomials. Division by $x-a$ will recover the average at $a$ even for smooth functions of compact support.

\begin{proposition}[Recovery by division]\label{division}
Suppose $\SSS$ contains $x$ and, at each parameter $a$, every $f\in\SSS$ can be written as $f(a)+(x-a)g$ with $g\in\SSS$. Then the unit and the action of $M_P$ on $\OO$ determine $P$ by
\begin{equation}\label{evaluation}
       (PF)(a)=c\quad\Longleftrightarrow\quad
       F-c1\in (M_P-aI)\OO .
\end{equation}
This applies in particular to the smooth Laplace average on $\mathcal A$.
\end{proposition}
\begin{proof}
Writing $PF=c+(x-a)g$ and applying $A$ gives $F-c1=(M_P-aI)Ag$. Conversely, apply $P$ to a representation on the right of \eqref{evaluation} and evaluate at $a$. For $f\in\mathcal A$ take
\[
             g(x)=\int_0^1 f'(a+s(x-a))\,\dd s .
\]
The fundamental theorem of calculus gives the factorisation. The $j$th derivative of the integrand is $s^j f^{(j+1)}(a+s(x-a))$, bounded for fixed $a$ by a polynomial in $1+|x|$ uniformly in $0\le s\le1$. Hence $g\in\mathcal A$.
\end{proof}

In \eqref{evaluation} the scalar is the coefficient of the unit in the direct sum
\[
                 \OO=\R 1\oplus (M_P-aI)\OO .
\]
Compare the distinguished vector in Kre\u{\i}n's range decomposition \cite[preprint, \S3, (3.3)]{Silva}, the quotient construction in \cite[Theorem~1.6]{Esch}, and division for operators commuting with coordinate multiplication \cite[Corollary~3 and Lemma~5]{Prz}. Here the decomposition is purely algebraic.

Let $Z$ have density $e^{-|z|}/2$. Integration by parts on the two half-lines expresses the derivative in the correction term of $M_{P_L}$ as an expectation,
\[
 (P_LF)'(x)=\E[\operatorname{sgn}(Z)F(x+Z)] .
\]
Applying $P_L$ to $M_{P_L}F=yF-2(P_LF)'$ averages this correction once more. Since $P_L M_{P_L}F=xP_LF$, we obtain the Laplace integration by parts identity
\[
 \E[ZF(x+Z)]=2P_L\big[(P_LF)'\big](x).
\]
Compare the infinitely divisible identities in \cite[Example~1]{Aver} and \cite[preprint, Example~3.1(v) and (3.15)]{Arras}.

\subsection{Adding Gaussian exponentials}\label{beyond}
To compare a Gaussian mean with an exponentially varying Poisson intensity (Section~\ref{twoalgebras}), take the exponential in \eqref{wickseries} itself as an observable. For $Z\sim N(0,1)$ put
\[
     PF(x)=\E F(x+Z),\qquad E_a(y)=e^{ay-a^2/2},\quad a\in\R .
\]
Then $PE_a(x)=e^{ax}$. The constant $E_0=1$ has transported primitive $y$. To include this primitive as well as the exponentials, take on both sides the algebra of real exponential polynomials
\[
 \mathcal E_x=\left\{\sum_{a\in S}p_a(x)e^{ax}:
               S\subset\R\text{ finite},\ p_a\in\R[x]\right\},
\]
with variable $y$ on the observable side. This algebra is closed under multiplication and differentiation. It is also closed under $J$. For $a\ne0$ the map $q\mapsto q'+aq$ is triangular with diagonal $a$ on polynomials of bounded degree, so $p(x)e^{ax}$ has a primitive $q(x)e^{ax}$ from which we subtract $q(0)$. At $a=0$ we simply integrate the polynomial.

Distinct exponents give a unique expansion even on $\N_0$. If the sum vanishes there, divide by the largest exponential and let the integer argument tend to infinity. Its polynomial coefficient tends to zero and hence vanishes identically. Repeat for the remaining exponents.

Every member of $\mathcal E_y$ is integrable under every Gaussian translate. For any $H\in\mathcal E_y$, completing the square gives
\begin{equation}\label{exptilt}
       P(E_a H)(x)=e^{ax}(PH)(x+a).
\end{equation}
For polynomial $H$, both averaging and translation are invertible. Using the polynomial inverse $A$ on the right gives the inverse on each summand,
\[
       A[e^{a\,\cdot}q](y)=E_a(y)(Aq)(y-a),\qquad q\in\R[x].
\]
This proves that $P:\mathcal E_y\to\mathcal E_x$ is a bijection. In particular,
\[
 \begin{aligned}
    E_a\diamond_P E_b&=E_{a+b},&
               E_aE_b&=e^{ab}E_{a+b},\\
    D_P E_a&=aE_a,&
    J_P E_a&=\begin{cases}
       (E_a-1)/a,& a\ne0,\\
       y,&a=0 .
    \end{cases}
 \end{aligned}
\]
The factor $e^{ab}$ records the use of the same Gaussian variable in the ordinary product. All these identities hold for functions at fixed real parameters. No infinite expansion is needed.

The division hypothesis of Proposition~\ref{division} fails for exponential polynomials. The quotient below has a removable singularity at $a$, but its continuous extension lies outside the symbol space,
\[
        e^x-e^a\in\mathcal E_x,\qquad
        \frac{e^x-e^a}{x-a}\notin\mathcal E_x .
\]
Indeed, if the quotient belonged to $\mathcal E_x$, comparison of the coefficients of $e^x$ after multiplication by $x-a$ would give a polynomial $p$ with $(x-a)p(x)=1$.

In this space creation and the unit admit several linear changes of coordinates. Choose nonzero constants $c_s$ with $c_0=1$ and let
\[
                    T(p(x)e^{sx})=c_s p(x)e^{sx}
\]
on each summand. Uniqueness of the expansion makes $T$ a linear bijection. Since $T1=1$ and $TM=MT$, the map $TP$ fixes the unit and gives the same creation operator as $P$,
\[
        (TP)^{-1}M(TP)=P^{-1}T^{-1}MTP=P^{-1}MP .
\]
For probability averages, the Gaussian Stein identity rules out this freedom (see also Proposition~\ref{stein}).

\par\ifdim\dimexpr\pagegoal-\pagetotal\relax<8\baselineskip\newpage\fi
\begin{proposition}[Gaussian averages on exponential polynomials]\label{gaussexp}
Among probability averaging bijections $\mathcal E_y\to\mathcal E_x$, the creation operator $F\mapsto yF-F'$ determines the Gaussian translates $N(x,1)$.
\end{proposition}
\begin{proof}
Gaussian integration by parts gives $P(yF-F')=xPF$ also for $F\in\mathcal E_y$, since each polynomial times an exponential times the Gaussian density tends to zero at both ends. Let $K_a$ be a competing law at parameter $a$. Its moment generating function
\[
                      m_a(s)=\int e^{sy}\,K_a(\dd y)
\]
is finite for every real $s$ by the choice of observables. Exponential moments on either side of $s$ justify differentiation under the integral. Apply the competing average to $ye^{sy}-se^{sy}$ at $a$. The creation identity and total mass give
\[
                  m_a'(s)-s m_a(s)=a m_a(s),\qquad m_a(0)=1 .
\]
Thus $m_a(s)=\exp(as+s^2/2)$, which determines $K_a=N(a,1)$ by uniqueness of moment generating functions.
\end{proof}

This is a form of Stein's Gaussian characterisation \cite[Lemma~2.1]{Ross}. For the generating function argument see Henze and Visagie \cite[preprint, (1.2)--(1.3)]{HV}. In fact, for the moments $\mu_n(a)=\int y^nK_a(\dd y)$ the polynomial tests alone give
\[
 \mu_{n+1}(a)=a\mu_n(a)+n\mu_{n-1}(a)\quad(n\ge1),\qquad
 \mu_0(a)=1,\quad\mu_1(a)=a .
\]
These moments determine the Gaussian law.

\subsection{A prescribed creation operator in two coordinates}\label{samecreation}
The Gaussian creation operator fixes the law of one coordinate. We now add an integer-valued coordinate depending on the same parameter.

Put $u=e^t$, $\SSS=\R[t,e^t]$, and $\OO=\R[x,y]$. Here $x,y$ are state coordinates and $t\in\R$ is the only parameter. Denote multiplication by $t$ and $e^t$ on $\SSS$ by $M$ and $R$, respectively. If both transported operators are known, then
\[
          P^{-1}(t^je^{kt})=M_P^jR_P^k1,\qquad j,k\ge0,
\]
determines $P^{-1}$ on a basis. Knowing $M_P$ and only $R_P1$ leaves room for different probability averages.

\begin{example}[Two ways to vary a count]\label{twoaverages}
At each real $t$, let $X\sim N(t,1)$, and independently let $Y=N_1+2N_2$, where $N_1,N_2$ are independent Poisson counts of rates $\lambda_1,\lambda_2$. Thus the events counted by $N_2$ contribute two units each. This count law is the classical Hermite distribution \cite{Kemp}. Write $P_rF(t)=\E_{r,t}F(X,Y)$ for the two choices below, where $m=2+2u$.
\begin{center}
\renewcommand{\arraystretch}{1.15}
\begin{tabular}{@{}ccccc@{}}
\toprule
$r$ & $(\lambda_1,\lambda_2)$ & $\E_{r,t}Y$ & $\Var_{r,t}Y$ & $y\diamond_{P_r}y$\\
\midrule
$0$ & $(2u,1)$ & $m$ & $m+2$ & $y^2-y-2$\\
$1$ & $(2,u)$ & $m$ & $2m-2$ & $y^2-2y+2$\\
\bottomrule
\end{tabular}
\end{center}
At $t=0$ both rate pairs are $(2,1)$, so the joint laws agree. At every $t$, the symbols of $x$ and $(y-2)/2$ are $t$ and $e^t$. Both maps are bijections onto $\SSS$, as we verify below. Conditioning on $Y$ and integrating by parts in $X$ gives
\begin{equation}\label{sameop}
   P_r(xF-\partial_xF)=tP_rF,\qquad M_{P_r}F=xF-\partial_xF .
\end{equation}
Yet $\Var_{r,t}Y=\lambda_1+4\lambda_2$ differs between the two families away from zero. The means of the ordinary and transported squares are $m^2+\Var_{r,t}Y$ and $m^2$, respectively. To obtain the last column, subtract from $y^2$ the observable whose mean is the variance. For the two rows we have
\[
 \Var_{0,t}Y=P_0(y+2)(t),\qquad
 \Var_{1,t}Y=P_1(2y-2)(t).
\]
\end{example}

The first iterate of $R_P$ on $1$ agrees for the two averages, but the second distinguishes them. Indeed $R_P^21=(y\diamond_P y-4y+4)/4$, so the table gives
\[
 R_{P_0}1=R_{P_1}1=\frac{y-2}{2},\qquad
 (R_{P_1}^2-R_{P_0}^2)1=\frac{4-y}{4}.
\]
We can classify the whole family and deduce bijectivity from the moment and distributional assumptions.

\par\ifdim\dimexpr\pagegoal-\pagetotal\relax<22\baselineskip\newpage\fi
\begin{theorem}[Classification in the two-jump model]\label{rateclassification}
For each $t\in\R$ let $(X,Y)$ have a joint law with moments of all orders and $Y$ taking values in $\N_0$. Write $PF(t)=\E_t F(X,Y)$. Suppose that
\[
 \begin{gathered}
 P(xF-\partial_xF)=t\,PF\quad(F\in\R[x,y]),\\
 Py=2+2e^t,\qquad P(y^2)\in\R[t,e^t].
 \end{gathered}
\]
Assume that the probability generating function of $Y$ is
\[
 G_t(z)=\exp\{\lambda_1(t)(z-1)+\lambda_2(t)(z^2-1)\},
 \qquad 0\le z\le1,
\]
with nonnegative rates and $(\lambda_1(0),\lambda_2(0))=(2,1)$. Then $X$ has law $N(t,1)$ independently of $Y$, and for a unique $r\in[0,1]$,
\begin{equation}\label{allrates}
 \lambda_1(t)=2\{(1-r)e^t+r\},\qquad
 \lambda_2(t)=1-r+r e^t .
\end{equation}
Conversely every such $r$ gives a family satisfying the hypotheses. Each resulting average $P_r$ is a linear bijection from $\R[x,y]$ onto $\R[t,e^t]$ with creation operator $x-\partial_x$, and
\begin{equation}\label{allsquares}
            y\diamond_{P_r} y=y^2-(1+r)y-2+4r .
\end{equation}
\end{theorem}

\begin{proof}
\emph{What creation fixes.}
At fixed $t$, put $\mu_{n,k}=\E_t[X^nY^k]$. Apply the first hypothesis to $F=x^ny^k$. This gives
\[
   \mu_{1,k}=t\mu_{0,k},\qquad
   \mu_{n+1,k}=t\mu_{n,k}+n\mu_{n-1,k}\quad(n\ge1).
\]
For $k=0$ these are the moments of $N(t,1)$, a moment-determinate law. For every $k$, induction gives $\mu_{n,k}=\mu_{n,0}\mu_{0,k}$. The two marginal laws have exponential moments of every real order. By Cauchy--Schwarz, $\E_t\exp(c|X|+c|Y|)<\infty$ for every $c>0$. Expanding the joint moment generating function and using the mixed moment identities gives
\[
 \E_t[e^{sX+vY}]=\E_t[e^{sX}]\E_t[e^{vY}]
                =e^{ts+s^2/2}\E_t[e^{vY}]\qquad(s,v\in\R).
\]
This proves independence.

\emph{Determination of the rates.}
Put $m=2+2u$, $u=e^t$. Subtracting the mean from the variance gives
\[
         \lambda_2=\tfrac12\{P(y^2)-m^2-m\}\in\SSS,\qquad
         0\le\lambda_2\le 1+u .
\]
Any $h(t)=\sum_{j=0}^d p_j(t)e^{jt}$ with polynomial $p_j$ and $|h(t)|\le C(1+e^t)$ is affine in $u$. Indeed, at $+\infty$ the highest nonzero exponent cannot exceed one and $p_1$ must be constant if present. At $-\infty$ the same bound makes $p_0$ constant. Hence $\lambda_2=1-r+ru$ since $\lambda_2(0)=1$. Nonnegativity as $u$ tends to zero and infinity gives $0\le r\le1$. Now $\lambda_1=m-2\lambda_2$ gives \eqref{allrates}.

\emph{Converse and invertibility.}
For any such $r$, both rates are positive at each finite $t$. Take independent coordinates with the stated marginals. The joint support is $\R\times\N_0$, so no nonzero polynomial vanishes almost surely. The $j$th Gaussian moment is monic of degree $j$ in $t$. The $k$th count moment is a polynomial in $u$ with leading term $2^ku^k$. Indeed, each count cumulant $\lambda_1+2^\ell\lambda_2$ of order $\ell\ge1$ is affine in $u$. In the exponential of the cumulant series only the product of $k$ first cumulants contributes degree $k$ to the $k$th moment.

By independence, the images of $x^jy^k$ are the products of these two moment polynomials. They form a basis by triangular change of basis from $t^ju^k$. These latter functions are linearly independent by the largest-exponent argument of Section~\ref{beyond}. Thus the maps are bijections, and Gaussian integration by parts proves \eqref{sameop}. Finally $\Var_{r,t}Y=(1+r)m+2-4r$, proving \eqref{allsquares}. The coefficient of $y$ distinguishes all $r$.
\end{proof}

\subsubsection*{The role of the parameter set}
The deduction of \eqref{allrates} uses both tails of the parameter line. On $-1<t<\infty$, for instance, $\lambda_2=1+t$ and $\lambda_1=2(e^t-t)$ are positive, have the specified mean and reference values, and fall outside \eqref{allrates}. Take an independent $N(t,1)$ coordinate as before. The count cumulants are affine in $u=e^t$ over $\R[t]$, and the $k$th count moment has leading coefficient $2^k$ in $u$. The same triangular argument over $\R[t]$ gives a bijection onto the restricted symbol algebra.

\subsubsection*{Relation to earlier results}
At a fixed parameter the classical inversion for the Hermite distribution of Kemp and Kemp \cite{Kemp} gives the rates from the mean $m$ and variance $V$ \cite[Example~1]{Puig},
\[
 \lambda_1=2m-V,\qquad \lambda_2=(V-m)/2,\qquad m\le V\le2m .
\]
With the mean function and reference law fixed, Theorem~\ref{rateclassification} uses $P(y^2)\in\R[t,e^t]$ to force \eqref{allrates} for the entire family. Once the law of $Y$ is fixed, the intertwining identity determines the joint law and bijectivity follows.

The endpoint log rates $(\log 2+t,0)$ and $(\log 2,t)$ fit the regression specifications of Giles \cite[\S4.1]{Giles}. At $r=0$, $V-m$ is constant as in J{\o}rgensen and Kokonendji \cite[Example~2.1]{JK}. At $r=1/2$, $V/m=3/2$ as in Mori\~na et al.\ \cite{Mor}.

The Gaussian part of the proof uses the mixed moment form of the one-coordinate generating function identity of Henze and Visagie \cite[preprint, (1.3)]{HV}. Their free factor is the generating function of the remaining coordinates. Conditional Stein tests likewise separate the conditional law from the unspecified marginal \cite{Jit}. Azmoodeh, Gasbarra and Gaunt \cite[Theorem~5.1]{AGG} prove the existence of a common polynomial Stein operator for finitely many continuous laws under holonomicity hypotheses. Here we prescribe the first-order operator in advance.

In Section~\ref{twoalgebras} we return to the curve $(t,e^t)$, keep the family of laws fixed and ask how enlarging the class of observables affects injectivity.

\subsection{Determination by integration from zero}\label{primitivefromzero}
In Theorem~\ref{rateclassification} creation leaves a whole interval of possibilities. To see why a primitive can determine the average, take $\SSS=\R[t,e^t]$. Iterating $M$ or $J$ on $1$ never produces $e^t$. Yet the range of $J$ contains every symbol vanishing at zero, since
\[
 Jf(t)=\int_0^t f(v)\,\dd v,\qquad Jf'=f-f(0)1.
\]
Multiplication by $t$ misses $e^t-1$ by the division argument in Section~\ref{beyond}. Thus
\[
  e^t-1=J(e^t)\in J\SSS=\{f\in\SSS:f(0)=0\},\qquad
  e^t-1\notin M\SSS .
\]
This difference explains the following result.

\par\ifdim\dimexpr\pagegoal-\pagetotal\relax<11\baselineskip\newpage\fi
\begin{proposition}[Determination by a primitive]\label{anchor}
Let $\SSS$ be a real vector space of smooth functions on a nondegenerate interval containing zero. Suppose $1\in\SSS$, $D\SSS\subseteq\SSS$, $J\SSS\subseteq\SSS$, and
\[
     f^{(n)}(0)=0\ \text{for all }n\ge0,\quad f\in\SSS
                   \quad\Longrightarrow\quad f=0 .
\]
Let $P,Q:V\to\SSS$ be linear bijections with $Pe=Qe=1$ for a fixed $e\in V$. If $P^{-1}JP=Q^{-1}JQ$, then $P=Q$. In particular, this holds for $\SSS=\R[t,e^t]$.
\end{proposition}

\begin{proof}
The map $T=QP^{-1}$ fixes $1$ and satisfies $TJ=JT$. Apply $T$ to $f=f(0)1+Jf'$ to obtain
\[
    Tf=f(0)1+J(Tf'),\qquad (Tf)(0)=f(0),\qquad (Tf)'=T(f').
\]
Iteration gives $(Tf)^{(n)}(0)=f^{(n)}(0)$ for every $n$, hence $Tf=f$ and $Q=P$. The stated algebra consists of analytic functions and is stable under both operations by Section~\ref{beyond}.
\end{proof}

\subsubsection*{One primitive within the two-jump family}
Only one test is needed within the interval of Theorem~\ref{rateclassification}. From the variance formula,
\[
   P_r(y^2)=4u^2+(10+2r)u+8-2r,\qquad u=e^t .
\]
Integration gives
\[
  J_{P_r}(y^2)=\tfrac12 y^2+\tfrac{5+r}{2}y+(8-2r)x-21-2r .
\]
Indeed its symbol vanishes at zero and has derivative $P_r(y^2)$. In particular
\[
              (J_{P_r}-J_{P_s})(y^2)=(s-r)(2x-y/2+2).
\]
Thus $J_{P_r}(y^2)$ alone determines $r$, although every one of these primitives has mean zero under the common reference law.

Proposition~\ref{anchor} recovers all derivatives at zero. Appendix~\ref{sequences} relates this argument to the convolution theorem of Jacob and Partington \cite{JP} for one-sided sequences.

\begin{example}[Smooth functions flat at the origin]\label{flat}
What can the primitive miss if the derivatives at zero no longer determine a symbol? On $I=(-1,1)$ let $\mathcal H$ be the space of smooth functions $h$ with $h^{(j)}(0)=0$ for every $j\ge0$. A nonzero example is $h_0(t)=e^{-1/t^2}$ for $t\ne0$, extended by zero. Take
\[
 \SSS=\R[t]\oplus\mathcal H,\qquad
 \OO=\{p(x)+b h(x):p\in\R[x],\ h\in\mathcal H\}
\]
with symbols on $I$ and observables on $I\times\{0,1\}$. A flat polynomial is zero, so the sum is direct. Both spaces are algebras because $\mathcal H$ is an ideal in $C^\infty(I)$ and $b^2=b$. Both summands of $\SSS$ are stable under $D$, $M$ and $J$.

For $0<a\le1$ take $X=t$. Let the indicator $B$ have success probability $a$ when $t\ne0$, and put $B=0$ at $t=0$. All the laws at zero are therefore $\delta_{(0,0)}$. Since $h(0)=0$, the average $T_a$ and its inverse are
\[
 T_a(p+bh)=p+ah,\qquad T_a^{-1}(p+h)=p+bh/a .
\]
In particular the means separate the observables. For $L=D,M,J$ we obtain
\[
 L_{T_a}(p+bh)=Lp+bLh .
\]
The product, however, is
\[
 (p+bh)\diamond_{T_a}(q+bk)=pq+b(pk+qh+ahk).
\]
Thus $(bh_0)\diamond_{T_a}(bh_0)=ab h_0^2$ distinguishes every $a$. The products are isomorphic by Proposition~\ref{comparison}. On the \emph{same} observables they differ even when we know the reference law and all three linear operations.

\smallskip
\noindent\emph{How much freedom remains?}
The displayed primitive leaves exactly two free constants in the averaging map, one on each side of zero. Indeed, let $Q$ be any probability averaging bijection with this primitive. Since $J_Q^n1=x^n/n!$, we have $Qx=t$ and $Q(x^2)=t^2$, so $X=t$ almost surely. Put $q(t)=\Prob_t(B=1)$. On either side of zero, $q=Q(bh_0)/h_0$ is smooth. Applying $QJ_Q=JQ$ to $bh_0$ gives
\[
              qJh_0=J(qh_0),\qquad q'Jh_0=0 .
\]
The primitive $Jh_0$ never vanishes there. Hence $q$ is constant on each half of $I$. Neither constant can be zero, since then every symbol would be polynomial on that half. Conversely, any $a_-,a_+\in(0,1]$ give a bijection by taking $q=a_-$ on the left and $q=a_+$ on the right. Multiplying or dividing a flat function by these constants preserves flatness and commutes with $D,M,J$. The observables do not see the value of $B$ at zero, so we may keep the same reference law.

\smallskip
\noindent\emph{Continuity.}
In the topology inherited from $C^\infty(I)$, $T_cT_a^{-1}$ is discontinuous for $c\ne a$. Indeed, polynomials are dense. On a compact interval containing zero, approximate the highest derivative required by a polynomial and integrate back with matching initial values. Choose polynomials $p_n\to h_0$ in $C^\infty(I)$. The map fixes every $p_n$ but changes the limit,
\[
    T_cT_a^{-1}p_n=p_n\longrightarrow h_0\ne(c/a)h_0=T_cT_a^{-1}h_0 .
\]

Continuity of the change of coordinates is a separate issue from weak continuity of the probability kernels. The latter can be imposed in this example. Take success probability $at^2$ on all of $I$. The new average $\widetilde T_a(p+bh)=p+at^2h$ is bijective since division by $t^2$ preserves $\mathcal H$. Indeed, for $h\in\mathcal H$,
\[
             \frac{h(t)}{t^2}=\int_0^1(1-s)h''(st)\,\dd s
\]
extends smoothly and flatly to zero. For $L=D,M,J$ the new transport sends $p+bh$ to $(Lp)(x)+b\,x^{-2}[L(t^2h)](x)$, with the same convention at zero. Again this operator is independent of $a$. The transported square distinguishes the averages, since
\[
 \big[(bh)\diamond_{\widetilde T_a}(bh)\big](x,b)=ab\,x^2h(x)^2 .
\]
In particular, the common primitive in this variant acts on the flat summand by
\[
       J_{\widetilde T_a}(bh)(x,b)
           =\frac{b}{x^2}\int_0^x s^2h(s)\,\dd s
\]
with value zero at the origin. It differs from $bJh$ in the first construction.
\end{example}

The product is the weighted semidirect product described by Das \cite[Proposition~2.1 in the preprint]{Das}. For differentiation, integration and multiplication by powers of the coordinate on a one-sided space of flat functions see Jord\'a \cite[Proposition~1 and Corollary~13]{Jorda}. The probability model rescales precisely the functions whose derivatives at zero all vanish.

\par\ifdim\dimexpr\pagegoal-\pagetotal\relax<19\baselineskip\newpage\fi
\subsection{A criterion for the two-jump law}\label{pgfscope}
The first two count moments give the rates in the two-jump model of Theorem~\ref{rateclassification}. To deduce the two-jump form itself we use all count moments and a condition on generating functions at infinitely many parameters.

\begin{corollary}[Polynomial logarithms on an infinite set]\label{logpgf}
For each $t\in\R$ let $(X,Y)$ have moments of all orders, with $Y\in\N_0$. Write $PF(t)=\E_t F(X,Y)$ and $G_t(z)=\E_t z^Y$. Assume that
\[
 \begin{gathered}
 P(xF-\partial_xF)=t\,PF\quad(F\in\R[x,y]),\\
 P(y^k)\in\R[t,e^t]\quad(k\ge1),\qquad Py=2+2e^t,\\
 G_0(z)=\exp\{2(z-1)+(z^2-1)\}.
 \end{gathered}
\]
Suppose that for some finite $d$ and infinitely many distinct $t$, $\log G_t(z)$ on $0<z<1$ is a polynomial of degree at most $d$. Then $P=P_r$ for a unique $r\in[0,1]$, with rates \eqref{allrates}. In particular $P$ is bijective onto $\SSS$. If $\log G_t$ is polynomial for uncountably many $t$, no uniform bound is needed.
\end{corollary}

\begin{proof}
\emph{Propagation in the parameter.}
Put $a_0=1$ and $a_k(t)=\E_t\fall{Y}{k}$ for $k\ge1$. Differentiating in the unit disc and letting $z\uparrow1$ gives $G_t^{(k)}(1-)=a_k(t)$ by monotone convergence. Since $G_t(1)=1$, the factorial cumulants $b_k(t)=(\log G_t)^{(k)}(1-)$ exist. Differentiating $G_t'=G_t(\log G_t)'$ gives
\begin{equation}\label{factrec}
 a_{k+1}=\sum_{j=0}^k\binom{k}{j}a_{k-j}b_{j+1},\qquad k\ge0 .
\end{equation}
Since $a_0=1$, induction gives $b_k\in\SSS$. Every nonzero element of $\SSS$ has finitely many real zeros. The extreme exponential terms fix the signs on the two tails, and analyticity deals with the remaining compact interval. Thus $b_k\equiv0$ for $k>d$, even if the given set has no finite accumulation point.

\emph{From moments to the law.}
For fixed $t$ put $L_t(z)=\sum_{k=1}^d b_k(t)(z-1)^k/k!$. By \eqref{factrec} we have the formal identity $\sum_{k\ge0}a_k(t)s^k/k!=\exp L_t(1+s)$. The right side is entire. For real $s\ge0$ the binomial formula and Tonelli's theorem now give
\[
 \E_t(1+s)^Y=\sum_{k\ge0}\E_t\binom{Y}{k}s^k
             =\exp L_t(1+s)<\infty .
\]
Thus $G_t$ is entire, and $G_t=\exp L_t$ by the identity theorem.

\emph{The reference law bounds the degree.}
For fixed $0<z<1$, Jensen's inequality gives $(2+2u)\log z\le L_t(z)\le0$, where $u=e^t$. Since $t\mapsto L_t(z)$ belongs to $\SSS$, the growth argument in Theorem~\ref{rateclassification} makes it affine in $u$. Evaluating at $u=1,2$ gives
\[
 L_t(z)=U(z)+uV(z),\qquad
 U=2L_0-L_{\log 2},\quad V=L_{\log 2}-L_0 .
\]
This polynomial identity extends to all $z$. For $z\ge1$, $G_t(z)\ge1$, so $U(z)+uV(z)\ge0$ for every $u>0$. Letting $u\downarrow0$ and then letting $u\to\infty$ after division by $u$ shows that $U(z),V(z)\ge0$. Hence
\begin{equation}\label{logdegree}
        0\le L_t(z)\le\max(1,u)L_0(z),\qquad z\ge1 .
\end{equation}
Thus $\deg L_t\le\deg L_0=2$. As $L_t(1)=0$, write $L_t(z)=\lambda_1(t)(z-1)+\lambda_2(t)(z^2-1)$. Nonnegativity for large $z$ gives $\lambda_2(t)\ge0$, and $\lambda_1(t)=G_t'(0)/G_t(0)\ge0$. Theorem~\ref{rateclassification} gives the rates, independence and bijectivity. The last assertion follows since a countable union of finite sets is countable.
\end{proof}

Up to \eqref{logdegree} the proof uses only $Y$ and assumes no exponential moments. The identity involving $x$ then determines the joint law.

Retain the hypotheses of Corollary~\ref{logpgf} except for the condition on the logarithms. For each integer $d\ge0$, let
\[
 E_d=\{t\in\R:\log G_t(z)\text{ is a polynomial of degree at most }d
               \text{ on }(0,1)\}.
\]
If the family lies outside the two-jump model, each $E_d$ is finite. Can $\bigcup_{d\ge0}E_d$ be infinite?

\subsubsection*{Fixed laws and parameterised families}
For truncation of factorial cumulants of a single count law see Puig and Barquinero \cite[pp.~900--901 and Table~1]{PB} and Puig and Valero \cite[pp.~553--554]{Puig}. For a probability generating function $G$, four is the least degree at which a polynomial $\log G$ can have a negative coefficient of $z^j$ for some $j\ge1$ \cite[p.~263]{Levy37}, \cite[Remark~3]{Milne}. Hence the proof bounds the degree before identifying the rates.

Puig and Valero \cite[Theorem~1]{Puig} assume closure under addition and binomial subsampling. Here the mean range $(2,\infty)$ precludes arbitrary thinning. The moment algebra propagates the degree bound and the prescribed mean forces affine dependence on $e^t$.

This last dependence also explains the connection with classical factorisation. For $u=e^t$ choose an integer $n>\max(1,u)$ and put $w=(n-u)/(n-1)$. Since $u+(n-1)w=n$, affinity of the logarithm gives
\begin{equation}\label{factorpgf}
                      G_t\,(G_{\log w})^{n-1}=G_0^n .
\end{equation}
Thus each count law is a convolution factor of a power of the reference law. L\'evy's argument \cite[pp.~281--282, (6)]{Levy37} already bounds the logarithmic degree of such a factor by two. Cuppens \cite[Theorem~3]{Cuppens} also gives the two possible jump sizes, up to translation, by taking the single chain $1,2$. Both factors in \eqref{factorpgf} are supported on $\N_0$ and charge zero, so the translation vanishes. Inequality~\eqref{logdegree} gives a direct proof in the polynomial case. Appendix~\ref{germs} uses \eqref{factorpgf} to treat logarithms lying in a finite-dimensional space of analytic germs at $1$.

\begin{example}[Distinguishing the averages by the primitive of $y^3$]\label{cluster}
In the family \eqref{allrates}, start at the midpoint $r=1/2$. We perturb $P_{1/2}$ while keeping the first two count moments fixed at every $t$. Write
\[
 u=e^t,\qquad v=1+u,\qquad
 h=\frac{c(u-1)^2}{v^3},\qquad 0\le c\le1 .
\]
Take independent Poisson variables $N_1,N_2,N_3$ with respective means
\[
             v+h(v^2-v),\qquad \tfrac12(v-hv^2),\qquad h .
\]
The first two means are positive because $v>1$ and $hv=c((u-1)/(u+1))^2<1$. Independently take i.i.d.\ $Z_i\sim\Pois(v)$ and set
\[
                  Y=N_1+2N_2+\sum_{i=1}^{N_3}Z_i .
\]
The last sum is a Neyman type~A count, the total size of a Poisson number of groups. Thinning by group size and discarding the empty groups gives the jump intensities
\[
 \nu_j=\big[v+h(v^2-v)\big]\one_{\{j=1\}}
       +\tfrac12(v-hv^2)\one_{\{j=2\}}+he^{-v}\frac{v^j}{j!},
 \qquad j\ge1 .
\]

Take $X\sim N(t,1)$ independently of $Y$. Write $Q_c$ for the joint average and $G_{c,t}$ for the generating function of $Y$. In particular $Q_0=P_{1/2}$.

Conditioning on $N_3$ gives, for real $s>-1$,
\[
 \log G_{c,t}(1+s)
   =2vs+\frac{v}{2}s^2+
            h\left(e^{vs}-1-vs-\frac{v^2s^2}{2}\right).
\]
At $t=0$ the rates are $(2,1,0)$ for all $c$. For $c>0$ and $t\ne0$ the logarithm is nonpolynomial. The factorial cumulants are
\[
 b_1=2v,\qquad b_2=v,\qquad b_k=c(u-1)^2v^{k-3}\quad(k\ge3).
\]
For $k\ge2$ the degree of $b_k$ in $u$ is at most $k-1$. Hence only $b_1^k$ contributes to degree $k$ in the $k$th factorial moment, by \eqref{factrec}. The ordinary moment has the same leading term $2^ku^k$. The triangular argument of Theorem~\ref{rateclassification} proves bijectivity, and Gaussian integration by parts gives $M_{Q_c}=x-\partial_x$.

The first two moments are $Q_c y=2v$ and $Q_c(y^2)=4v^2+3v$. Thus $y^2-\tfrac32y$ has symbol $4v^2$. The integral of the second moment is
\[
            J[Q_c(y^2)]=2(u^2-1)+11(u-1)+7t.
\]
Inverting these two symbols shows that the transported square and the transported primitive of $y^2$ are both independent of $c$,
\begin{equation}\label{commonsquare}
  y\diamond_{Q_c}y=y^2-\tfrac32 y,\qquad
  J_{Q_c}(y^2)=\tfrac12y^2+\tfrac{11}{4}y+7x-22 .
\end{equation}
Among the powers of $y$, the cube is the first whose primitive distinguishes the averages. Indeed,
\begin{equation}\label{cubetest}
 (J_{Q_c}-J_{Q_0})(y^3)
       =c\left(x+\frac{y^2}{24}-\frac{43y}{48}+\frac83\right).
\end{equation}
To see this, write
$d_c=Q_c(y^3)-Q_0(y^3)=c(u-1)^2$. The leading term of $Q_0(y^3)$ is $8u^3$, so integration gives
$J_{Q_0}(y^3)=y^3/3+R(x,y)$ with $\deg_y R\le2$. The two averages agree on $R$ by independence and equality of the first two moments of $Y$. Applying $Q_c$ to the left side of \eqref{cubetest} therefore gives
\[
       Jd_c-\tfrac13 d_c
           =c\left(t+\tfrac16u^2-\tfrac43u+\tfrac76\right).
\]
This is the symbol of the right side of \eqref{cubetest}, since $Q_c x=t$ and the first two count moments are common. The coefficient of $x$ in \eqref{cubetest} alone recovers $c$.
\end{example}

Hermite and Neyman type~A laws with the same mean and dispersion index occur in Higueras et al.\ \cite[\S2]{Higueras}. For the two exponents see J{\o}rgensen and Kokonendji \cite[Example~2.1 and \S3.7]{JK}. Why use groups whose mean size grows with $v$? With jumps of sizes $1,2,3$ alone, the prescribed first two factorial cumulants and a third factorial cumulant $q$ would require rates $v+q/2,(v-q)/2,q/6$ \cite[Table~1]{PB}. For $q=c(u-1)^2$ and $c>0$ the middle rate eventually becomes negative,
\[
         \frac{v-q}{2}=\frac{1+u-c(u-1)^2}{2}
              \longrightarrow-\infty\qquad(u\to\infty).
\]
Allowing the group size to grow keeps the rates nonnegative for all $t$, preserves the law at zero and gives a triangular basis of moment functions.

\par\ifdim\dimexpr\pagegoal-\pagetotal\relax<23\baselineskip\newpage\fi
\subsection{What can finite tests determine?}\label{finitecounts}
Knowing the joint law at finitely many parameters cannot replace the infinite set in Corollary~\ref{logpgf}. Even adding finitely many pairs $(PF,J_PF)$ need not identify $P$. Indeed, the tests have bounded degree in $y$, and part~(2) below allows every polynomial up to that bound, with arbitrary degree in $x$.

\begin{proposition}[Finite sets of parameters and polynomial tests]\label{finitetests}
Retain the hypotheses of Corollary~\ref{logpgf} except for the condition on the logarithms. Let $E\subset\R$ be finite with $0\in E$.
\begin{enumerate}
\item There is a family of compound Poisson counts for which the joint law agrees with that of $P_{1/2}$ on $E$ and the count logarithm is nonpolynomial off $E$. Its average is bijective and satisfies \eqref{commonsquare}.
\item For each $d\ge2$ there are two averaging bijections $Q_+,Q_-$ with compound Poisson counts and the joint law of $P_{1/2}$ on $E$. Their averages and primitives agree through degree $d$ in $y$ and differ on $y^{d+1}$. More precisely, for every $F\in\R[x,y]$ with $\deg_y F\le d$,
\[
 \begin{aligned}
 Q_+F&=Q_-F, & J_{Q_+}F&=J_{Q_-}F,\\
 Q_+(y^{d+1})&\ne Q_-(y^{d+1}), &
 J_{Q_+}(y^{d+1})&\ne J_{Q_-}(y^{d+1}).
 \end{aligned}
\]
For $d=2$ one of the two averages can be $P_{1/2}$.
\end{enumerate}
\end{proposition}

\begin{proof}
Put $u=e^t$, $v=1+u$, $p(t)=\prod_{a\in E}(t-a)^2$ and $w=1+p(t)$. For a finitely supported probability $\eta$ on $[1,\infty)$ use the exponent
\begin{equation}\label{groupexp}
  \log G_t(1+s)=2vs+\tfrac12vs^2+
       p\int\frac{e^{aws}-1-aws-(aws)^2/2}{(aw)^3}\,\eta(\dd a).
\end{equation}
At each atom $a$ take a Poisson number of groups with mean $p\eta\{a\}/(aw)^3$ and group sizes of law $\Pois(aw)$. Take all counts and sizes independent. Add independent single and double jumps at rates
\[
 v+p\int\left(\frac1{aw}-\frac1{(aw)^2}\right)\eta(\dd a),
 \qquad
 \frac12\left(v-p\int\frac{\eta(\dd a)}{aw}\right).
\]
These are positive since $aw\ge1$ and $p/w<1<v$. Adding the exponents gives \eqref{groupexp}. On $E$ only the midpoint law remains. The first two factorial cumulants are $2v,v$, and the others are
\[
             b_k=pw^{k-3}\int a^{k-3}\,\eta(\dd a),\qquad k\ge3 .
\]
These polynomials in $t$ are positive off $E$, so the logarithm is nonpolynomial there. The $k$th count moment has leading term $2^ku^k$ as a polynomial in $u$ over $\R[t]$. Take the same independent $N(t,1)$ coordinate as before. The Gaussian moments span $\R[t]$, so triangularity in $u$ gives a bijection. This proves the first assertion, even for $\eta=\delta_1$.

For $d=2$ compare this last choice with $P_{1/2}$. The third moments differ by $p$. For $d\ge3$ put $n=d-2$ and take $\eta_+,\eta_-$ to be the positive and negative parts of
\[
             2^{1-n}\sum_{j=0}^{n}(-1)^j\binom nj\delta_{j+1}.
\]
Each has mass one. By the $n$th finite difference identity their moments agree through order $n-1$ and differ at order $n$ by $(-1)^n n!/2^{n-1}$. By \eqref{factrec} the count moments agree through order $d$ and differ at order $d+1$ by $(-1)^n n!pw^n/2^{n-1}$.

In either case let $\varepsilon(t)=(Q_+-Q_-)(y^{d+1})(t)$ be the first nonzero count moment difference. By independence and triangularity the averages agree on $\{F\in\R[x,y]:\deg_y F\le d\}$ and map it bijectively onto $\sum_{j=0}^d\R[t]e^{jt}$. Integration by parts shows that $J$ preserves this common symbol space. The two inverse averages agree on it. Returning to observables gives
\[
 J_{Q_+}F=J_{Q_-}F\qquad(F\in\R[x,y],\ \deg_y F\le d).
\]
As in \eqref{cubetest}, the leading term of $J_{Q_-}(y^{d+1})$ in $y$ is $y^{d+1}/(d+1)$. Hence
\[
 Q_+\big[(J_{Q_+}-J_{Q_-})(y^{d+1})\big]
                =J\varepsilon-\frac{\varepsilon}{d+1}\ne0 ,
\]
because integration raises the degree of the nonzero polynomial $\varepsilon$ in $t$.
\end{proof}

Identifying one particular law can require fewer tests than identifying every law in a class. For a compound Poisson count with positive integer jumps of intensities $\nu_j$, nonnegativity of the rates makes the third factorial cumulant a test for jumps above two,
\[
 b_3=\sum_{j\ge3}j(j-1)(j-2)\nu_j=0
 \quad\Longleftrightarrow\quad \nu_j=0\quad(j\ge3).
\]
Thus the first three moments identify the midpoint law in this class, although no finite list of polynomial tests identifies every family. Proposition~\ref{anchor} uses the full primitive.

We have asked which operations determine $P$. What does a comparison of two products tell us about the law? The transported product obeys the same rules in every model with the given symbol space. The ordinary product can distinguish these models. For $f=PF$ and $g=PG$, the difference in symbol coordinates gives the covariance under each law,
\[
 \operatorname{Cov}_{K_x}(F,G)=C_P(f,g)(x)-f(x)g(x).
\]

\section{Covariance, duality and stochastic integration}\label{probability}

How much of the law of the noise do we need for stochastic integration? Comparing ordinary and transported products gives a covariance table. Theorem~\ref{mom} first determines how many entries recover a given set of centred moments. We then relate transported primitives to Brownian and Poisson stochastic integrals. For a centred L\'evy process, Theorems~\ref{decisioncost} and~\ref{statecost} distinguish two tasks. Deciding whether an exact integrand exists takes three entries in the worst case, whatever the polynomial degree $p\ge2$. Recovering the optimal integrand generally takes $p$, even at one state.

\subsection{Recovery of centred moments from inner products}\label{entryrule}
At a fixed parameter $x$, ordinary multiplication gives the bilinear form
\[
        \langle F,G\rangle_x=\int F(y)G(y)\,K_x(\dd y)
                            =C_P(PF,PG)(x).
\]
Identifying functions equal $K_x$-almost surely gives an inner product. For translations by $Z$, the Appell polynomials $B_j$ of \eqref{appell} have mean zero at $x=0$ for $j>0$, so their inner products there are covariances. With $\mu=\E Z$, the first two polynomials $B_1(y)=y-\mu$ and $B_2(y)=(y-\mu)^2-\Var Z$ give
\[
     \langle B_1,B_1\rangle_0=\Var Z,\qquad
     \langle B_1,B_2\rangle_0=\E[(Z-\mu)^3].
\]
In each case the index sum equals the order of the moment. This suggests reading the table in order of increasing index sum.

\smallskip
\noindent\emph{What counts as an observation?}
The monomials $x^j,x^k$ specify an entry even when the law of $Z$ is unknown. One observation returns the exact constant term of their product in \eqref{twoP},
\[
              G_{jk}=C_P(x^j,x^k)(0)=\E[B_j(Z)B_k(Z)],\qquad j,k\ge1 .
\]
We identify $(j,k)$ with $(k,j)$. Only the selected entries are supplied, with no prior knowledge of the variance or the coefficients of the $B_j$. A deterministic rule may use earlier answers to choose the next pair or stop. We count the observations required in the worst case for an exact answer on every law in the stated class. With unrestricted positive indices we assume moments of every order.

\par\ifdim\dimexpr\pagegoal-\pagetotal\relax<12\baselineskip\newpage\fi
\begin{theorem}[A minimal finite table]\label{mom}
Let $n\ge1$. In the square $1\le j,k\le n$, choose one entry for each value of $j+k$ from $2$ to $2n$. These $2n-1$ entries and the centred moments of $Z$ through order $2n$ determine one another. This requires only $\E|Z|^{2n}<\infty$. One possible choice is
\begin{equation}\label{strip}
 G_{jj}\quad(1\le j\le n),\qquad
 G_{j,j+1}\quad(1\le j<n).
\end{equation}
Among laws with all moments the minimum remains $2n-1$ even when the indices can be chosen adaptively anywhere in the table. This lower bound holds even for compensated compound Poisson processes observed at time one. The full product $C_P$ on polynomial symbols determines exactly the centred moment sequence.
\end{theorem}
\begin{proof}
Recall the formal cumulant series $K_Z=\log M_Z$ from Section~\ref{creationmoments}. Extend the inner products to index zero by setting $B_0=1$, so $G_{00}=1$ and $G_{j0}=G_{0j}=0$ for $j>0$. If only finitely many moments are assumed, truncate the series at the corresponding total degree. Equation \eqref{appell} gives
\begin{equation}\label{gram}
 \sum_{j,k\ge0}G_{jk}\frac{s^jt^k}{j!k!}
 =\frac{M_Z(s+t)}{M_Z(s)M_Z(t)}
 =\exp\left(\sum_{a,b\ge1}\kappa_{a+b}\frac{s^at^b}{a!b!}\right).
\end{equation}
There is a useful way to read the coefficients in \eqref{gram}. Give $j$ labels one colour and $k$ labels a second colour. In expanding the exponential, each term in the exponent describes one block with $a$ labels of the first colour and $b$ of the second. Thus $G_{jk}$ is the sum over partitions in which every block meets both colours, with each block of size $r$ contributing a factor $\kappa_r$. The factorials count the choices of labels and remove the ordering of the blocks.

Each term in the exponent has degree at least two. Hence, for $m=j+k$ and $j,k>0$,
\[
 G_{jk}=\kappa_m+Q_{jk}(\kappa_2,\ldots,\kappa_{m-2}),
\]
where $Q_{jk}=0$ for $m<4$. In particular $\kappa_{m-1}$ cannot occur. Reading the chosen entries in increasing order of $j+k$ thus determines one new cumulant at each step, with coefficient one. The two diagonals in \eqref{strip} supply the even and odd orders, respectively. Exponentiating $K_Z(t)-\kappa_1t$ converts these cumulants to centred moments. At a general location $x$ the right side of \eqref{gram} acquires the factor $e^{(s+t)x}$. Comparing coefficients gives the full product,
\[
 C_P(x^j,x^k)(x)=\sum_{a=0}^j\sum_{b=0}^k
       \binom ja\binom kb x^{j+k-a-b}G_{ab}.
\]
This proves the last assertion.

For the lower bound, put strictly positive probabilities on $\{-n,\ldots,n\}$ with total mass one and mean zero. They form a connected open set in an affine space of dimension $2n-1$, containing the uniform law. The Vandermonde determinant shows that the moments of orders $2,\ldots,2n$ distinguish its points. Every entry, however high its indices, is a polynomial in the probabilities.

Write $V_0$ for this open set. After $m$ observations retain a connected smooth patch $V_m$ on which the answers so far are constant. These answers fix the next pair of indices. If its entry is constant on $V_m$, keep the patch. Otherwise its differential is nonzero somewhere on $V_m$. By the implicit function theorem we can retain a connected local piece of the corresponding level set of dimension one less. Give the value on that piece as the next answer. Each observation thus reduces the dimension by at most one,
\[
 \dim V_m\ge\dim V_{m-1}-1\ge 2n-1-m>0
                   \qquad(1\le m<2n-1).
\]
Stopping after fewer than $2n-1$ observations would give the same answer for two different moment vectors.

For the compound Poisson lower bound, take $2n-1$ distinct positive jump sizes $z_i$ and vary their positive rates $\lambda_i$, compensating to give mean zero. The map to cumulants $\kappa_j=\sum_i\lambda_i z_i^j$, $2\le j\le2n$, is invertible by the Vandermonde determinant after factoring $z_i^2$ from column $i$. All entries are polynomial in the rates, so the same argument applies.
\end{proof}

\noindent\emph{Compulsory index sums.}
A shortest list can omit some index sums. For $n\ge3$, taking both entries with $j+k=4$ allows us to omit $G_{11}$, since \eqref{gram} gives $G_{22}-G_{13}=2\kappa_2^2$ and $\kappa_2\ge0$. Thus
\[
           G_{11}=\kappa_2=\sqrt{(G_{22}-G_{13})/2}.
\]
In the $n$ by $n$ square the only sums common to all minimum fixed lists for $n\ge3$ are the last four, $2n-3,\ldots,2n$. With unrestricted indices only the last two remain compulsory. Proposition~\ref{compulsory} in Appendix~\ref{countproofs} gives the full statement and proof.

\smallskip
\noindent\emph{The first row.}
The expansion in \eqref{gram} is the case of two Wick polynomials in the cumulant formula of Lukkarinen and Marcozzi \cite[Proposition~3.8 in the preprint]{LM}. Lukkarinen, Marcozzi and Nota \cite[preprint, proof of Theorem~4.3, before (4.24)]{LMN} recover the leading cumulant by subtracting the terms with several blocks. For L\'evy processes see also Szab{\l}owski \cite[Lemma~1(i) and~(iii)]{Szab}. To isolate the first row, compare coefficients linear in $s$. Only one term of the exponent can contribute, so
\begin{equation}\label{firstrow}
             G_{1j}=\kappa_{j+1}\qquad(j\ge1).
\end{equation}
The same entries measure the difference between the two multiplications by the coordinate. For any polynomial $h$,
\begin{equation}\label{rowproduct}
 C_P(x,h)-xh=\sum_{j\ge1}G_{1j}\frac{h^{(j)}}{j!}.
\end{equation}
Indeed, $Ax=y-\kappa_1$. Apply $P$ to \eqref{raiseappell} with $F=Ah$ and use $P(\partial_y^j Ah)=h^{(j)}$. The term with $j=0$ cancels the centring constant. In Section~\ref{productintegral} the right side of \eqref{rowproduct} will give the optimal predictable integrand after normalisation by the variance.

The word \emph{centred} cannot be dropped, since a deterministic shift cancels in \eqref{gram}. Nor can one infer a law from moments without a determinacy assumption. For example, multiply the standard lognormal density on $(0,\infty)$ by $1+\epsilon\sin(2\pi\log y)$ with $|\epsilon|<1$ \cite{Heyde}. For a standard normal variable $W$ the change in the $j$th moment is the imaginary part of $\epsilon\exp((j+2\pi\mathrm i)^2/2)$. It vanishes at every nonnegative integer,
\[
 \epsilon\,\E[e^{jW}\sin(2\pi W)]
     =\epsilon e^{j^2/2-2\pi^2}\sin(2\pi j)=0
                        \qquad(j\in\N_0).
\]
The resulting laws are distinct and have the same polynomial table.

For real $Z$, the law of $e^Z$ determines that of $Z$ because $\Prob(Z\le z)=\Prob(e^Z\le e^z)$. Knowing only the nonnegative integer moments of $e^Z$ need not determine either law.

\subsection{The adjoint of differentiation}
For a standard Gaussian $Z$, integration by parts and \eqref{wickops} relate ordinary differentiation $D_P$ to Gaussian creation $\delta=M_P$,
\[
       \E[(D_PF)(Z)G(Z)]=\E[F(Z)(\delta G)(Z)].
\]
This is Malliavin derivative--divergence duality in one unit direction \cite[\S3]{LRS}. For a centred Gaussian of variance $v>0$, applying the scalar adjoint and the transported primitive to the unit gives
\[
                  (\partial_y)^*1=y/v,\qquad J_P1=y .
\]

\subsection{Recognising the law from the derivative}
Conversely, let the reference law $K_0$ of $W$ have mean zero, variance $v>0$ and all moments. Suppose $Py=x$ and $M_P/v$ is adjoint to $D_P$ on polynomials under this law. Testing against $1$ and using $M_P1=y$ gives
\begin{equation}\label{steinpoly}
                \E[W F(W)]=v\,\E[(D_P F)(W)]
                \qquad\text{for every polynomial } F.
\end{equation}
For the two derivatives in \eqref{lower}, this necessary condition already identifies the law. The calculation is the polynomial form of the classical Gaussian and Poisson Stein identities. For their usual test classes see Ross \cite[Lemmas~2.1 and~4.1]{Ross}.

\par\ifdim\dimexpr\pagegoal-\pagetotal\relax<8\baselineskip\newpage\fi
\begin{proposition}\label{stein}
For $D_P=\partial_y$, identity \eqref{steinpoly} holds precisely for $W\sim N(0,v)$. For $D_P=\Delta$ it holds precisely for $W$ distributed as $N-v$ with $N\sim\Pois(v)$.
\end{proposition}
\begin{proof}
Write $M_W(t)=\sum_{n\ge0}\E[W^n]t^n/n!$ for the formal moment series. Apply \eqref{steinpoly} coefficient by coefficient to $y\mapsto e^{ty}$. Both operators act on $y$, so
\[
      \partial_y e^{ty}=t e^{ty},\qquad
      \Delta e^{ty}=(e^t-1)e^{ty}.
\]
The left side of \eqref{steinpoly} gives the derivative of $M_W$ in $t$. Hence
\[
   M_W'=v\,tM_W \quad\text{or}\quad M_W'=v(e^t-1)M_W,
           \qquad M_W(0)=1 .
\]
The respective solutions are $\exp(vt^2/2)$ and $\exp(v(e^t-1-t))$. These are the moment series of the two stated laws, and conversely satisfy the identities. To justify identification of the law, the even coefficients give $\E\cosh(tW)<\infty$ for every real $t$ by monotone convergence, since both series are entire. Hence $\E e^{|tW|}<\infty$, and the moment generating function determines the law.
\end{proof}

Of the two Poisson averages in \eqref{pert}, only the intensity change gives the derivative required by \eqref{steinpoly}. We first compare the two squares in \eqref{two} as stochastic integrals.

\par\ifdim\dimexpr\pagegoal-\pagetotal\relax<6\baselineskip\newpage\fi
\subsection{The It\^o integrands for the two Poisson squares}\label{sameprimitive}
Let $B$ be standard Brownian motion, $N$ a Poisson process of rate $\lambda>0$ and $Y_t=N_t-\lambda t$. For $X=B$ or $X=Y$ use its completed right-continuous natural filtration $(\FF_t)$. Write $\FF_{s-}$ for the information strictly before $s$ and $X_{s-}$ for the left limit. At maturity $T>0$ the It\^o product formula \cite{Ito,Applebaum} gives
\begin{equation}\label{twosquares}
        \int_0^T X_{s-}\,\dd X_s=\frac{X_T^2-[X]_T}{2}.
\end{equation}
Since $[B]_T=T$ and $[Y]_T=N_T$, we obtain half the Brownian Wick square or half the Poisson intensity square. The factor $1/2$ comes from integrating the symbol $x$ as in \eqref{wickprimitive}. For the Poisson process, translation adds $Y_T/2$ to the terminal value since $N_T-\lambda T=Y_T$. The two representatives of $x^2/2$ therefore satisfy
\begin{equation}\label{special}
 \begin{aligned}
 \text{translation}\qquad &\frac{Y_T^2-\lambda T}{2}
       =\int_0^T\left(Y_{s-}+\tfrac12\right)\dd Y_s,\\
 \text{intensity change}\qquad &\frac{Y_T^2-N_T}{2}
       =\int_0^T Y_{s-}\,\dd Y_s .
 \end{aligned}
\end{equation}
See Ruiz de Chavez \cite{Ruiz} on compensated powers and iterated Poisson integrals, and Sol\'e and Utzet \cite{SU} on both processes in the Kailath--Segall identities.

To recover the integrand, perturb the driving noise at time $s$ by shifting a Brownian increment infinitesimally or inserting a Poisson point. For a terminal polynomial the resulting Malliavin derivative $\DD_s^X$ is, for $0<s\le T$,
\begin{equation}\label{terminalD}
 \DD_s^B F(B_T)=F'(B_T),\qquad
 \DD_s^Y F(Y_T)=F(Y_T+1)-F(Y_T).
\end{equation}
We will give the construction for functions of several increments in Section~\ref{duality}.

Applying \eqref{terminalD} to $(B_T^2-T)/2$ gives $B_T$. In the Poisson case insertion increases \emph{both} $Y_T$ and $N_T$ by one, giving
\[
       \DD_s^Y\!\left(\frac{Y_T^2-N_T}{2}\right)
        =\tfrac12\big((Y_T+1)^2-(N_T+1)-Y_T^2+N_T\big)=Y_T .
\]
In either case conditioning the derivative on the past recovers the integrand,
\begin{equation}\label{projectsquare}
   \DD_s^X\!\left(\frac{X_T^2-[X]_T}{2}\right)=X_T,\qquad
   \E\!\left[\DD_s^X\!\left(\frac{X_T^2-[X]_T}{2}\right)\Bigm|\FF_{s-}\right]=X_{s-}.
\end{equation}
The last equality uses independent centred increments and specifies a predictable version. Replacing $N_T$ by $\lambda T$ leaves the extra $1/2$ in \eqref{special},
\[
 \DD_s^Y\!\left(\frac{Y_T^2-\lambda T}{2}\right)=Y_T+\tfrac12,\qquad
 \E[Y_T+\tfrac12\mid\FF_{s-}]=Y_{s-}+\tfrac12 .
\]
This is the simplest instance of the Clark--Ocone formula used here \cite{Clark,Ocone,LPmart}.

\subsection{Creation, differentiation and integration}\label{operations}
To explain the factor $1/2$ in \eqref{twosquares}, compare creation and integration on the monomials in \eqref{monomialops}.

For $t>0$, take $P_t^B F(x)=\E F(x+B_t)$ and let $P_t^Y$ be the intensity average in \eqref{pert} with $m=\lambda t$. Both use the mean displacement $x$. Write $m_t=\E X_t^2$ and, for $P=P_t^X$ and $A=A_t^X=(P_t^X)^{-1}$, put
\[
   D^X=D_P=A\partial_x P,\quad M_t^X=M_P=AMP,\quad J_t^X=J_P=AJP.
\]
These operators act on state functions. The derivative $D^X$ is independent of $t$. The path derivative also specifies the perturbation time $s$. For terminal polynomials $\DD_s^X G(X_T)=(D^XG)(X_T)$ for $0<s\le T$.
\begin{center}
\begin{tabular}{@{}llll@{}}
\toprule
Process & $m_t$ & $D^XG(y)$ & $M_t^XG(y)$\\
\midrule
$B$ & $t$ & $G'(y)$ & $yG(y)-tG'(y)$\\
$Y$ & $\lambda t$ & $G(y+1)-G(y)$ & $(y+m_t)G(y-1)-m_tG(y)$\\
\bottomrule
\end{tabular}
\end{center}
For the Gaussian row use integration by parts. For the Poisson row use \eqref{lower} and the identity $\E[KH(K-1)]=a\E H(K)$ for $K\sim\Pois(a)$, first with $a=m_t+x$. These calculations give $P(M_t^XG)=xPG$. At the reference law they yield the full adjoint identity
\begin{equation}\label{onedadj}
   \E[F(X_t)(M_t^XG)(X_t)]
     =m_t\,\E[(D^XF)(X_t)G(X_t)] .
\end{equation}
Thus $M_t^X/m_t$ is adjoint to $D^X$ on polynomials, as anticipated in \eqref{steinpoly}. Creation $M_t^X$ is Wick multiplication by the coordinate for the chosen average.

For the basis $p_n^X(t,y)=(A_t^X x^n)(y)$ the rules in \eqref{monomialops} read
\begin{equation}\label{triple}
 D^Xp_n^X=np_{n-1}^X,\qquad
 M_t^Xp_n^X=p_{n+1}^X,\qquad
 J_t^Xp_n^X=\frac{p_{n+1}^X}{n+1},
\end{equation}
with derivative zero for $n=0$. The Brownian polynomials are scaled Hermite polynomials and the Poisson polynomials are centred Charlier polynomials.

For $t>0$ the two models have the same polynomial symbols by extension from $x>-\lambda t$ in the Poisson case. The map $U_t=A_t^Y P_t^B$ of Proposition~\ref{comparison} sends $p_n^B(t,\cdot)$ to $p_n^Y(t,\cdot)$. By \eqref{triple},
\[
     U_t D^B=D^Y U_t,\qquad U_t M_t^B=M_t^Y U_t,\qquad
     U_t J_t^B=J_t^Y U_t .
\]
For instance, $U_t$ takes $y^2-t$ to $y^2-y-\lambda t$. At $B_t$ and $Y_t$ these give the two centred squares in \eqref{twosquares}, before division by two.

Conditioning explains the factor $1/(n+1)$ in \eqref{triple}. Sections~\ref{duality}--\ref{conditioning} show that the \emph{divergence}, the adjoint of the path derivative, gives creation on the process $u_s=G(X_T)$ for $0<s\le T$. If we condition $u_s$ on the past before taking the divergence, we obtain the transported primitive,
\begin{equation}\label{predictprimitive}
     (J_T^XG)(X_T)
       =\int_0^T \E[G(X_T)\mid\FF_{s-}]\,\dd X_s .
\end{equation}
For $G(y)=y$, independent increments give $\E[X_T\mid\FF_{s-}]=X_{s-}$, recovering \eqref{twosquares}.

\subsection{Perturbations of individual increments}\label{duality}

The map $U_t$ compares observables at a fixed time. To interpret \eqref{predictprimitive} we also need to know how the noise evolves. Compare standard Brownian motion $B$ with $W_t=\sqrt t\,Z$, where the same standard normal variable $Z$ is used at every time. Their one-time laws agree, yet $W$ has finite variation on compact intervals. In particular,
\[
       W_t\stackrel{\mathrm d}=B_t\sim N(0,t),\qquad [W]_t=0,\qquad [B]_t=t .
\]
The averages at individual times leave this distinction unresolved.

We use the independent increments of $X=B$ or $X=Y$ with the filtration of Section~\ref{sameprimitive}. The variance of $X_b-X_a$ is $m_b-m_a$, so $\dd m_s=\dd s$ for $B$ and $\dd m_s=\lambda\,\dd s$ for $Y$. We identify integrands up to $\dd m_s\,\dd\Prob$-null sets. Writing $\Omega$ for the sample space, we take the predictable $\sigma$-field on $(0,T]\times\Omega$ generated by $(a,b]\times E$ with $0\le a<b\le T$ and $E\in\FF_a$. We use predictable versions when conditioning on $\FF_{s-}$.

Perturbing the noise at $s$ affects only the increment containing $s$.

For a partition $0=t_0<\cdots<t_\ell=T$, put $I_j=(t_{j-1},t_j]$, $\xi_j=X_{t_j}-X_{t_{j-1}}$ and $\xi=(\xi_1,\ldots,\xi_\ell)$. A \emph{polynomial cylinder} is a random variable $F=H(\xi)$ with $H$ polynomial. Write $\partial_j$ for the $j$th partial derivative and $e_j$ for the $j$th coordinate vector. For $s\in I_j$ set
\begin{equation}\label{cylinder}
 \DD_s^X F=
 \begin{cases}
   \partial_j H(\xi),&X=B,\\
   H(\xi+e_j)-H(\xi),&X=Y .
 \end{cases}
\end{equation}
For $B$ this gives the derivative in the direction of a path $t\mapsto\int_0^t h_s\,\dd s$ by pairing with $h$ in $L^2(\dd s)$. For $Y$ it measures the effect of one additional jump. Subdivision of an interval gives the same expression on each subinterval, since the original increment is their sum. On a common partition equality almost surely of two polynomials implies a polynomial identity, by full support on a product of lines or infinite arithmetic progressions. Thus \eqref{cylinder} is well defined and implies \eqref{terminalD}.

Duality as in \eqref{onedadj} defines the divergence even for processes depending on the future.

On $(0,T]\times\Omega$ use the product of the Borel $\sigma$-field and $\FF_T$. A process $u\in L^2(\dd m_s\,\dd\Prob)$ belongs to the domain of $\delta_X$ if there exists $V\in L^2(\FF_T)$ such that
\begin{equation}\label{adjoint}
    \E[FV]=\E\int_0^T (\DD_s^X F)u_s\,\dd m_s
                \qquad\text{for all polynomial cylinders }F .
\end{equation}
We then set $\delta_X(u)=V$.

To see that $V$ is unique, it suffices to prove density of the polynomial cylinders in $L^2(\FF_T)$. On a fixed partition, let $g(\xi)$ be square-integrable and orthogonal to every polynomial in the increments. Multiplying the increment law by $g$ gives a finite signed measure. Its Laplace transform is entire by Cauchy--Schwarz and exponential moments, and every derivative at zero vanishes,
\[
 \left.\partial_z^\alpha\E[g(\xi)e^{z\cdot\xi}]\right|_{z=0}
       =\E[g(\xi)\xi^\alpha]=0\qquad(\alpha\in\N_0^\ell).
\]
The transform is therefore identically zero, and uniqueness of the Fourier transform gives the zero measure. Increasing dyadic partitions generate $\FF_T$ up to completion for these two processes. Conditional expectation along them proves density. For the general theories see \cite{LRS,LP,LPmart}. For the identification of the divergence with the stochastic integral on adapted fields see Privault \cite[Proposition~3.3.1]{PrivBook}.

\par\ifdim\dimexpr\pagegoal-\pagetotal\relax<12\baselineskip\newpage\fi
\begin{proposition}[Creation and the divergence]\label{creatediv}
For any polynomial $G$,
\begin{equation}\label{future}
     \delta_X\big(\one_{(0,T]}G(X_T)\big)
          =(M_T^XG)(X_T).
\end{equation}
For any predictable $u\in L^2(\dd m_s\,\dd\Prob)$,
\begin{equation}\label{adapted}
                  \delta_X(u)=\int_0^T u_s\,\dd X_s .
\end{equation}
\end{proposition}
\begin{proof}
Apply \eqref{onedadj} to the $j$th increment with the others held fixed. Write $v_j=m_{t_j}-m_{t_{j-1}}$ for its variance. With $u_s=G(X_T)$ the contribution of $I_j$ to the right side of \eqref{adjoint} is the expectation of the product of $F$ with
\[
 \begin{cases}
   \xi_jG(X_T)-v_jG'(X_T),& X=B,\\
   (\xi_j+v_j)G(X_T-1)-v_jG(X_T),& X=Y .
 \end{cases}
\]
Summing over $j$ gives \eqref{future}, since $\sum_j \xi_j=X_T$ and $\sum_j v_j=m_T$. The variance factor in \eqref{onedadj} is already included in $\dd m_s$.

Now let $u$ be a predictable step process whose values are polynomials in past increments. Refine the partition to include the times of $F$ and write $u_s=U_j(\xi)$ on $I_j$. Since $U_j$ depends only on $\xi_1,\ldots,\xi_{j-1}$, it is constant in the $j$th variable. Applying creation in that variable gives the $j$th term of the It\^o sum, so
\[
   (M^X_{t_j-t_{j-1}}U_j)(\xi)=\xi_j U_j(\xi),\qquad
   \sum_j\xi_j U_j(\xi)=\int_0^T u_s\,\dd X_s .
\]
This proves \eqref{adapted} for these processes. They are dense in the predictable $L^2$ space by approximation of the past coefficients by cylinders. The It\^o isometry gives convergence on the left of \eqref{adjoint}, and Cauchy--Schwarz gives convergence on the right.
\end{proof}

To differentiate limits of cylinders we need \emph{closability}. If cylinders tend to zero and their derivatives converge, the derivatives must tend to zero,
\[
 F_k\xrightarrow{L^2(\FF_T)}0,\qquad
 \DD^XF_k\xrightarrow{L^2(\dd m_s\,\dd\Prob)}V
     \quad\Longrightarrow\quad V=0 .
\]
Thus whenever both limits exist, the derivative of the limit is independent of the approximating sequence.

The calculation in the proof of Proposition~\ref{creatediv} gives this property for $\DD^X$. Indeed, for a polynomial $G$ of all the increments the field $\one_{I_j}G(\xi)$ has divergence given by applying $M^X_{t_j-t_{j-1}}$ to $G$ in its $j$th argument and evaluating at $\xi$. To test against a cylinder on another partition, refine both partitions. In the Brownian formula the subincrements and their variances add. In the Poisson formula subtracting one from any subincrement decreases $\xi_j$ by one, so the coefficients again add. The span of these fields is dense in $L^2(\dd m_s\,\dd\Prob)$ by step approximation in time and cylinder density. For any $u$ in this span and any sequence as above, \eqref{adjoint} gives
\[
 \langle V,u\rangle=\lim_k\langle\DD^XF_k,u\rangle
      =\lim_k\E[F_k\delta_X(u)]=0.
\]
Thus $V=0$. We use the same notation for the closure and write $\mathbb D_X^{1,2}$ for its domain.

\smallskip
\noindent\emph{Why the Poisson perturbation matters in $L^2$.}
For the intensity average we have just proved closability of the add-one derivative. Ordinary differentiation under translation can fail this test even at a single time. On polynomials in $L^2$ of the law of $Y_T=N_T-\lambda T$, consider $F(Y_T)\mapsto F'(Y_T)$. Let $F_n$ be the Taylor polynomials of $\sin(2\pi(y+\lambda T))$ about $-\lambda T$. Since $N_T$ is integer-valued,
\[
       F_n(Y_T)\longrightarrow0,\qquad
       F_n'(Y_T)\longrightarrow 2\pi .
\]
The square-integrable bound $(1+2\pi)e^{2\pi N_T}$ gives both limits in $L^2$ by dominated convergence. Thus the translation derivative on this polynomial domain is not closable. The algebraic identities in \eqref{lower} remain valid.

\subsection{A transported primitive and its predictable integrand}\label{bothito}
For a polynomial terminal symbol $f$, the two steps in \eqref{projectsquare} have a simple form. Differentiate $f$ in the mean parameter, then replace $T$ by $s$ in the inverse average. We use Brownian shifts and Poisson intensity changes as in Section~\ref{operations}.

\par\ifdim\dimexpr\pagegoal-\pagetotal\relax<17\baselineskip\newpage\fi
\begin{theorem}[Polynomial Clark--Ocone formula in transport coordinates]
\leavevmode\label{charint}Let $f\in\R[x]$ and $F=(A_T^Xf)(X_T)$. For $0<s\le T$,
\begin{align}
 \DD_s^X F&=(A_T^X f')(X_T),\label{firstgrad}\\
 \E[\DD_s^X F\mid\FF_{s-}]&=(A_s^X f')(X_{s-}).\label{projectgrad}
\end{align}
The last equality specifies a predictable version. Since $\E F=(P_T^X A_T^Xf)(0)=f(0)$, the following integral represents the centred terminal value.
\begin{equation}\label{rep}
 F-f(0)=\int_0^T (A_s^X f')(X_{s-})\,\dd X_s .
\end{equation}
In particular, for every polynomial $h$,
\begin{equation}\label{intprim}
   (A_T^XJh)(X_T)=\int_0^T (A_s^Xh)(X_{s-})\,\dd X_s .
\end{equation}
\end{theorem}
\begin{proof}
Identity \eqref{firstgrad} follows from \eqref{cylinder} and $D^XA_T^X=A_T^X\partial_x$. For the conditional expectation and the integral, use the generating functions in \eqref{wickseries} and \eqref{char}. For $z$ near zero they give
\begin{equation}\label{stochexp}
 Z_t^X(z)=\sum_{n\ge0}p_n^X(t,X_t)\frac{z^n}{n!}
 =\begin{cases}
      \exp(zB_t-tz^2/2),&X=B,\\
      \exp(-\lambda tz)(1+z)^{N_t},&X=Y .
   \end{cases}
\end{equation}
For $s<t$ each expression at $t$ is its value at $s$ times an independent factor of mean one. Exponential moments near zero justify comparing coefficients, so each $p_n^X(t,X_t)$ is a martingale. By linearity, for every polynomial $h$ we have
\[
       \E[(A_T^Xh)(X_T)\mid\FF_{s-}]=(A_s^Xh)(X_{s-}) .
\]
Indeed the polynomial martingale has a left limit of this form, and conditional expectations at increasing times tending to $s$ converge to the conditional expectation given $\FF_{s-}$. Taking $h=f'$ proves \eqref{projectgrad}.

This is where the law of the process enters. Independent increments connect the inverse averages at different times. Invertibility at a single time in Definition~\ref{def} alone gives no such identity.

Both generating functions satisfy $\dd Z_t^X=zZ_{t-}^X\,\dd X_t$. For Brownian motion the coefficients solve the backward heat equation in $(t,y)$, and $\partial_y p_n^B=n p_{n-1}^B$. Applying It\^o's formula to each polynomial gives
\begin{equation}\label{powerrec}
 p_{n+1}^X(T,X_T)=(n+1)\int_0^T p_n^X(s,X_{s-})\,\dd X_s,
                  \qquad n\ge0 .
\end{equation}
For the counting process the time derivative between jumps is $-\lambda z Z_t^Y$ and each jump adds $zZ_{t-}^Y$. Coefficient comparison is pathwise on the finitely many jump intervals and at their endpoints, giving the same recurrence. In both cases $Z_0^X=1$. For the intensity family the polynomial extension to $t=0$ gives $(A_0^Y x^n)(y)=\fall y n$. Only its value at $y=0$ enters the initial condition. Linearity of \eqref{powerrec} gives \eqref{rep}, and replacing $f$ by $Jh$ proves \eqref{intprim}.
\end{proof}

\noindent\emph{Transporting the integrand.}
By \eqref{rep}, the terminal functions have symbol $f$ and the functions defining their predictable integrands have symbol $f'$. At time $s$ we evaluate the latter at $B_s$ and $Y_{s-}$, respectively. Thus
\[
       U_T(A_T^B f)=A_T^Y f,\qquad
       U_s(A_s^B f')=A_s^Y f' \quad(0<s\le T).
\]
The martingale identity in the proof of Theorem~\ref{charint} links the transfer at maturity to those at earlier times. No identification of sample paths is needed.

\smallskip
\noindent\emph{Privault's transfer principle.}
Privault \cite[Sections~2--3]{PrivTransfer} constructs a rate-one Poisson process on Wiener space. Let $(Z_i)$ be independent standard Gaussian coordinates. Disjoint pairs give the successive waiting times,
\[
 E_j=\frac{Z_{2j-1}^2+Z_{2j}^2}{2}\sim\operatorname{Exp}(1),\qquad
 N_t=\max\Big\{n\ge0:\sum_{j=1}^n E_j\le t\Big\}.
\]
In this realisation $N_t-t$ is a Wiener functional with its original centred Poisson law. Matching mean functions instead gives the Brownian representative $B_t$, since $U_t^{-1}$ fixes the coordinate function $y$. For $t>0$ the symbols agree and the laws differ,
\[
 (U_t^{-1}y)(B_t)=B_t,\quad P_t^B y=P_t^Y y=x,\quad
 \operatorname{Law}(B_t)\ne\operatorname{Law}(N_t-t).
\]

The distinction extends to stochastic integration. Privault uses a gradient obtained by shifting jump times and represents a compensated Poisson integral on Wiener space as a Skorohod integral whose integrand may be anticipative. Here varying the intensity gives the add-one difference in \eqref{terminalD}. In \eqref{rep} each centred terminal polynomial has an It\^o representation in its own model. The map $U_s$ relates the functions defining the two predictable integrands.

\smallskip
\noindent\emph{The isometry of Vershik and Tsilevich.}
For $t>0$ let $\Phi$ denote their Gaussian--Poisson isometry from $L^2(N(0,t))$ to $L^2(\Pois(t))$. It sends each monic Hermite polynomial to the monic Charlier polynomial of the same degree \cite[(11)--(12)]{VT}. The corresponding identity for generalised Hermite and Charlier functionals is given in \cite[(26)]{VT}. At $\lambda=1$ the generating functions in \eqref{stochexp} agree with theirs once we write $Y_t=k-t$ for a count $N_t=k$. Comparing coefficients gives
\[
       (\Phi F)(k)=(U_tF)(k-t),\qquad F\in\R[y],\quad k\in\N_0 .
\]
Thus on state polynomials the two maps agree after centring the count.

For general $\lambda>0$ the same generating functions give
\[
 \E[p_n^B(t,B_t)^2]=n!\,t^n,\qquad
 \E[p_n^Y(t,Y_t)^2]=n!\,(\lambda t)^n .
\]
Indeed, the expected product of the series at $z$ and $w$ is $\exp(m_tzw)$ in either model. The map $U_t$ preserves the symbol $x^n$ and multiplies the $L^2$ norm of the $n$th basis polynomial by $\lambda^{n/2}$. Rescaling its image to preserve the norm would give the symbol $\lambda^{-n/2}x^n$. The choice of the same mean displacement in both models fixes the normalisation in \eqref{rep}.

\smallskip
\noindent\emph{The classical identities and the choice of average.}
Theorem~\ref{charint} is the terminal polynomial case of the Brownian and Poisson Clark--Ocone formulas \cite{Clark,Ocone,LPmart}. The Hermite and Charlier recursions also follow from the classical multiple integral formulas. See It\^o \cite{ItoMultiple} and Kabanov and Skorokhod \cite[pp.~7 and~19 of the English translation]{KS}. For the Charlier case see also Privault \cite[Proposition~6.2.9]{PrivBook}. In our normalisation the ordered $n$-fold integral of $1$ is
\[
 \int_{0<t_1<\cdots<t_n\le t}\dd X_{t_1}\cdots\dd X_{t_n}
     =\frac{p_n^X(t,X_t)}{n!}\qquad(n\ge1).
\]
One more integration gives \eqref{powerrec}, hence \eqref{intprim} by linearity.

Privault \cite[discussion preceding Proposition~4.2.3]{PrivBook} compares the proof of the Clark formula by chaos expansion with termwise integration of a power series. In \eqref{intprim} the variable integrated in $J$ is the displacement of the terminal mean. At the same Poisson law, translating the count and changing its intensity yield the two bases in \eqref{stirling}.

There is also a transform interpretation. Lee and Shih \cite{LS} on Wiener space and Lee, Privault and Shih \cite[Theorems~3.1 and~4.2]{LPS} on Poisson space apply the fundamental theorem of calculus to the $S$-transform as the truncation time varies. Both scalar averages $P_t^X$ occur in the Segal--Bargmann formulas of Kodsueb and Lytvynov \cite[preprint, (18) and Theorem~8]{KL}. In their Poisson formula take $\alpha=1$, $\sigma=\lambda t$ and apply the transform to $k\mapsto G(k-\lambda t)$.

\par\ifdim\dimexpr\pagegoal-\pagetotal\relax<6\baselineskip\newpage\fi
\subsection{The role of predictable projection}\label{conditioning}
Take $h=P_T^XG$ in \eqref{intprim}. Then $A_T^Xh=G$, so the martingale identity in the proof of Theorem~\ref{charint} turns $(A_s^Xh)(X_{s-})$ into $\E[G(X_T)\mid\FF_{s-}]$. This proves \eqref{predictprimitive}.

Let $u_s=G(X_T)$ on $(0,T]$. Testing against predictable step processes gives its orthogonal projection $(\Pi u)_s=\E[G(X_T)\mid\FF_{s-}]$ onto the predictable $L^2$ space. By Proposition~\ref{creatediv},
\begin{equation}\label{twodiv}
  \delta_X(u)=(M_T^XG)(X_T),\qquad
  \delta_X(\Pi u)=(J_T^XG)(X_T).
\end{equation}
On symbols these two operations are multiplication by $x$ and integration from zero. Averaging turns both the Brownian derivative and the Poisson unit difference into differentiation in the mean by \eqref{lower}. Changing from intensity variation to translation in \eqref{special} adds $1/2$ to the integrand for the symbol $x^2/2$,
\[
 H_s^{\rm translation}=Y_{s-}+\tfrac12,\qquad
 H_s^{\rm intensity}=Y_{s-}.
\]

The factor by which predictable projection changes the divergence depends on the degree. For $u_s=p_n^X(T,X_T)$ throughout $(0,T]$, \eqref{triple} gives
\[
 \delta_X(\Pi u)=\frac{\delta_X(u)}{n+1}
          =\frac{p_{n+1}^X(T,X_T)}{n+1}.
\]

For $n=1$, projecting first halves the divergence $X_T^2-[X]_T$. For a sum of terms of different degrees we apply the formula to each term separately. Writing $B_t^{\diamond n}=p_n^B(t,B_t)=t^{n/2}H_n(B_t/\sqrt t)$ for $t>0$, we obtain from \eqref{powerrec}
\begin{equation}\label{brownianwick}
 \int_0^T B_s^{\diamond n}\,\dd B_s
      =\frac{B_T^{\diamond(n+1)}}{n+1},\qquad
 \int_0^T p_n^Y(s,Y_{s-})\,\dd Y_s
      =\frac{p_{n+1}^Y(T,Y_T)}{n+1}.
\end{equation}

\subsection{Reading the integrand from several increments}
Give each increment its own mean parameter. At time $s$ we differentiate in the parameter of the current increment. Conditioning retains past increments, shortens the current one and sets all future parameters to zero on symbols.

Use the intervals $I_j$ of \eqref{cylinder} and let $\boldsymbol\tau=(\tau_1,\ldots,\tau_\ell)$ with $\tau_i=t_i-t_{i-1}$. The inverse $A_{\boldsymbol\tau}$ applies $A^X_{\tau_i}$ separately in each variable $i$. For $s\in I_j$ let $A_{<s}$ act on the first $j$ variables for durations $\tau_1,\ldots,\tau_{j-1},s-t_{j-1}$. The corresponding vector of increments is $\xi_{<s}=(\xi_1,\ldots,\xi_{j-1},X_{s-}-X_{t_{j-1}})$.

\par\ifdim\dimexpr\pagegoal-\pagetotal\relax<12\baselineskip\newpage\fi
\begin{corollary}[Polynomials of increments]\label{pathpoly}
For $f\in\R[x_1,\ldots,x_\ell]$ and $F=(A_{\boldsymbol\tau} f)(\xi)$ the integrand in $F=f(0)+\int_0^T H_s\,\dd X_s$ is given on $I_j$ by
\begin{equation}\label{projectmulti}
 H_s=\E[\DD_s^X F\mid\FF_{s-}]
    =\left(A_{<s}\big[(\partial_j f)(\,\cdot\,,0,\ldots,0)\big]\right)(\xi_{<s}),
\end{equation}
where the last $\ell-j$ arguments of $\partial_j f$ are set to zero.
\end{corollary}
\begin{proof}
It suffices to take $f(x)=\prod_i f_i(x_i)$. On $I_j$ the derivative replaces $f_j$ by $f'_j$. Conditioning keeps the earlier factors, applies the martingale identity of Theorem~\ref{charint} to the current one and replaces each later factor by $f_i(0)$. Thus
\[
 H_s=\left(\prod_{i<j}(A_{\tau_i}^Xf_i)(\xi_i)\right)
      (A_{s-t_{j-1}}^X f'_j)(X_{s-}-X_{t_{j-1}})
      \prod_{i>j}f_i(0),
\]
which is \eqref{projectmulti}. Apply \eqref{rep} to the current factor on $I_j$ and multiply by the earlier factors and the constants from the later ones. This gives
\[
 \int_{I_j}H_s\,\dd X_s
     =\E[F\mid\FF_{t_j}]-\E[F\mid\FF_{t_{j-1}}].
\]
Sum over $j$ and use $\E F=f(0)$.
\end{proof}

The It\^o isometry now gives
\[
    \E\int_0^T |H_s|^2\,\dd m_s=\E|F-\E F|^2 .
\]
Every polynomial cylinder has the indicated form since the separate averages are invertible. Density therefore extends $F\mapsto H$ uniquely to an isometry from centred $L^2(\FF_T)$ into the predictable $L^2$ space. Passing to the limit in the integral gives the representation of every $F\in L^2(\FF_T)$ after adding back its mean. If $F\in\mathbb D_X^{1,2}$, choose cylinders converging to $F$ together with their derivatives in the respective $L^2$ spaces. The projection $\Pi$ is a contraction. Since \eqref{projectmulti} gives $H=\Pi\DD^X F$ on cylinders, this identity passes to the limit on $\mathbb D_X^{1,2}$.

For $f(x_1,x_2)=x_1x_2$ we have $F=\xi_1\xi_2$. The derivatives $x_2$ and $x_1$ have representatives $\xi_2$ and $\xi_1$, respectively, so conditioning gives
\[
 H_s=\begin{cases}
       \E[\xi_2\mid\FF_{s-}]=0,&s\in I_1,\\
       \E[\xi_1\mid\FF_{s-}]=\xi_1,&s\in I_2,
     \end{cases}
 \qquad F=\xi_1\int_{t_1}^T\dd X_s .
\]

\subsection{Translation averages for L\'evy processes}\label{levytranslations}
In \eqref{special} translating the count added $1/2$ to the integrand. For processes with jumps we now distinguish exact representation by the ordinary derivative from exact representation by any predictable scalar integrand against the same driving process.

Let $X$ be a real centred L\'evy process starting at zero, with moments of every order and variance rate $v=\E X_1^2>0$. Use its completed right-continuous natural filtration. From now on we translate the observation, even for the compensated Poisson process $Y$. The superscript $\loc$ distinguishes this choice from the intensity average $P_t^Y$ in Section~\ref{operations}. Put
\[
       P_t^{\loc}F(y)=\E F(y+X_t),\qquad A_t^{\loc}=(P_t^{\loc})^{-1}
\]
on $\R[y]$, using the same variable on both sides. For a polynomial symbol $f$, put $Jf(y)=\int_0^y f(x)\,\dd x$. Write $V_s$ for the representative of $Jf$ at time $s$ and use a prime for differentiation in $y$. Thus
\begin{equation}\label{proc}
    V_s=A_s^{\loc}Jf,\qquad V_s'=A_s^{\loc}f.
\end{equation}
Differentiation commutes with translation averaging and its inverse. The transported primitive of $A_s^{\loc}f$ is centred under the reference law,
\[
 J_{P_s^{\loc}}(A_s^{\loc}f)=A_s^{\loc}Jf=V_s,\qquad
 \E[V_s(X_s)]=(P_s^{\loc}V_s)(0)=(Jf)(0)=0 .
\]
Centring need not give $V_s(0)=0$. For $f(y)=y$,
\[
             V_s(y)=\tfrac12(y^2-sv),\qquad V_s(0)=-sv/2 .
\]

The following lemma shows that $(V_t(X_t))_{t\ge0}$ is a martingale. For $h(y)=y^n$ the functions $(A_t^{\loc}h)(y)$ are the time--space harmonic polynomials of Sol\'e and Utzet \cite[Theorem~1]{SUtime}.

\par\ifdim\dimexpr\pagegoal-\pagetotal\relax<12\baselineskip\newpage\fi
\begin{lemma}\label{space}
Let $\sigma^2$ and $\nu$ be the Gaussian variance rate and the L\'evy measure of $X$. On polynomials $h$ define the operator $\mathcal L$ by
\[
 \mathcal Lh(y)=\frac{\sigma^2}2 h''(y)+
 \int_{\R\setminus\{0\}}[h(y+z)-h(y)-zh'(y)]\,\nu(\dd z).
\]
Then $(A_t^{\loc}h)(X_t)$ is a square-integrable martingale for every polynomial $h$. The coefficients of $V_s$ are continuously differentiable in $s$ and $\partial_s V_s+\mathcal L V_s=0$.
\end{lemma}
\begin{proof}
Triangularity gives invertibility. For $s\le t$,
\[
 \E[(A_t^{\loc}h)(X_t)\mid\FF_s]=(P_{t-s}^{\loc}A_t^{\loc}h)(X_s)=(A_s^{\loc}h)(X_s)
\]
by independence and $P_t^{\loc}=P_s^{\loc}P_{t-s}^{\loc}$. The moment assumptions give square integrability.

On polynomials of degree at most $n$ the generator formula follows from the characteristic function $\exp(t\psi(\xi))$ with
\[
 \psi(\xi)=-\sigma^2\xi^2/2+
     \int_{\R\setminus\{0\}}(e^{\mathrm i\xi z}-1-\mathrm i\xi z)\,\nu(\dd z).
\]
By centring and the L\'evy moment criterion \cite{Applebaum}, we have $\int_{|z|>1}|z|^p\nu(\dd z)<\infty$ for all positive integers $p$. Near zero the compensated integrand and its first derivative are $O(z^2)$ locally uniformly in $\xi$. Higher derivatives are bounded there by $|z|^2$. Differentiating $\exp(\mathrm i\xi y+t\psi(\xi))$ at $\xi=0$ up to order $n$ therefore gives differentiable coefficients of $P_t^{\loc}$ and $\left.\partial_t P_t^{\loc}\right|_{t=0}=\mathcal L$. On this finite-dimensional space $P_t^{\loc}=e^{t\mathcal L}$. Choose $n\ge\deg(Jf)$. Inverting and differentiating gives
\[
 A_s^{\loc}=e^{-s\mathcal L},\qquad
 \partial_sV_s=\partial_s(A_s^{\loc}Jf)=-\mathcal L A_s^{\loc}Jf=-\mathcal L V_s .
\]
Spatial differentiation commutes with $P_t^{\loc}$ and $A_t^{\loc}$.
\end{proof}

\subsection{The error of using a single integrand}\label{levyerror}
At a jump of size $z$ from $y=X_{s-}$, the change in $V_s$ is $V_s(y+z)-V_s(y)$ and that in an integral against $X$ is $zH_s$. We therefore compare the predictable integrand $H_s$ with the slope across the jump. The continuous component uses the limiting slope at zero. Write $z$ for the mark, $\delta_a$ for unit mass at $a$ and $D_zF$ for the slope of a polynomial $F$. The measure $\rho$ weights each contribution by its variance rate,
\[
 \rho(\dd z)=\sigma^2\delta_0(\dd z)+z^2\nu(\dd z),\qquad
 D_zF(y)=
 \begin{cases}
   F'(y),&z=0,\\[1pt]
   (F(y+z)-F(y))/z,&z\ne0 .
 \end{cases}
\]
For the quadratic primitive above, the slope depends explicitly on the mark,
\[
     V_s(y)=\tfrac12(y^2-sv),\qquad D_zV_s(y)=y+z/2 .
\]
A single $H_s$ must match all relevant slopes for an exact representation.

The measure $\rho$ has mass $v$. For $T>0$ write $I_T(H)=\int_0^T H_s\,\dd X_s$ on the space $\mathcal H_T$ of predictable $H$ with $\E\int_0^T H_s^2\,\dd s<\infty$, identifying processes equal $\dd s\,\dd\Prob$-almost everywhere. We use the L\'evy--It\^o decomposition, isometry and It\^o formula with jumps \cite{Applebaum}.

For a payoff polynomial $\Psi$ of degree $p\ge2$, translation averaging preserves its leading term, so $f=(P_T^{\loc}\Psi)'$ has degree $p-1$. Integrating from zero and applying $A_s^{\loc}$ gives
\[
 \begin{aligned}
 Jf&=P_T^{\loc}\Psi-(P_T^{\loc}\Psi)(0),\\
 V_s&=P_{T-s}^{\loc}\Psi-(P_T^{\loc}\Psi)(0),\qquad V_T(X_T)=\Psi(X_T)-\E \Psi(X_T).
 \end{aligned}
\]
For fixed $T$ and law of $X$, prescribing $f$ is equivalent to fixing $\Psi$ modulo constants. We first use the derivative of the conditional mean, then allow any $H\in\mathcal H_T$.

\par\ifdim\dimexpr\pagegoal-\pagetotal\relax<22\baselineskip\newpage\fi
\begin{theorem}[Two tests for a fixed polynomial payoff]\label{single}
For translation averages, fix $T>0$ and a nonconstant polynomial $f$. With the notation of \eqref{proc}, put $S_s(z)=D_zV_s(X_{s-})$. Then
\begin{equation}\label{isom}
 \E|V_T(X_T)-I_T(H)|^2
     =\int_0^T\!\int_{\R}\E|S_s(z)-H_s|^2\,\rho(\dd z)\,\dd s
          \qquad(H\in\mathcal H_T).
\end{equation}
In particular the following assertions hold.
\begin{enumerate}
\item With the prescribed integrand $H_s=(A_s^{\loc}f)(X_{s-})$, equality $V_T(X_T)=I_T(H)$ almost surely holds if and only if $\nu=0$.
\item Among all $H\in\mathcal H_T$, the unique minimiser is
\[
 H_s^*=\frac1v\int_{\R}S_s(z)\,\rho(\dd z).
\]
The minimum squared error is
\begin{equation}\label{err}
 \frac1{2v}\int_0^T\!\iint_{\R^2}
       \E|S_s(z)-S_s(z')|^2\,\rho(\dd z)\rho(\dd z')\,\dd s .
\end{equation}
It vanishes if and only if $\rho$ is concentrated at one point. Equivalently $X$ is a scaled Brownian motion or $X_t=c(N_t-\lambda t)$ in law, with $c\ne0$ and $N$ a Poisson process of rate $\lambda>0$.
\end{enumerate}
\end{theorem}
\begin{proof}
Let $B$ denote the Brownian motion in the continuous part of the decomposition when present. Write $X_t=\sigma B_t+\int_{(0,t]\times(\R\setminus\{0\})}z\,\widetilde N(\dd s,\dd z)$, omitting any absent component. Here $\widetilde N$ is the jump measure compensated by $\dd s\,\nu(\dd z)$. It\^o's formula and Lemma~\ref{space} cancel the drift, and $V_0(0)=0$. Hence
\[
 V_T(X_T)=\sigma\int_0^T S_s(0)\,\dd B_s+
       \int_{(0,T]\times(\R\setminus\{0\})}
                 zS_s(z)\,\widetilde N(\dd s,\dd z).
\]
The divided difference is a polynomial in $X_{s-}$ and $z$, with coefficients bounded for $0\le s\le T$. It is predictable in $(s,\omega)$ and Borel in $z$. All moments of $\rho$ are finite. The even moments of $X_s$ are bounded on $[0,T]$ by the polynomial semigroup calculation in Lemma~\ref{space}, and $X_{s-}=X_s$ almost surely at each deterministic $s>0$ by stochastic continuity. Thus the divided difference is square-integrable against $\dd s\,\dd\Prob\,\rho(\dd z)$, and the displayed stochastic integrals are square-integrable martingales evaluated at $T$. Subtract $I_T(H)$ and use orthogonality of the continuous and purely discontinuous martingales and their isometries. This proves \eqref{isom}.

For each $(s,\omega)$, projection onto constants in $L^2(\rho)$ gives the unique minimiser $H^*$, which is predictable and belongs to $\mathcal H_T$ by Jensen's inequality. The squared norm of the residual is $v$ times the variance under $\rho/v$. Using two independent marks with this law gives
\[
 \begin{aligned}
 \int_\R |S_s(z)-H_s^*|^2\,\rho(\dd z)
   &=v\Var_{\rho/v}(S_s)\\
   &=\frac1{2v}\iint_{\R^2}|S_s(z)-S_s(z')|^2\,\rho(\dd z)\rho(\dd z').
 \end{aligned}
\]
Taking expectations and integrating in time gives \eqref{err}.

For each $s>0$ the support of $X_s$ is infinite. Indeed, $X_s$ is the sum in law of $n$ independent copies of $X_{s/n}$, whose support contains at least two points since $vs/n>0$. Sums using those two points give at least $n+1$ distinct support points for every $n$.

The decisive point is that two different marks give different slopes in mean square for \emph{each} $s>0$. Let $p=\deg f+1\ge2$. By triangularity $V_s$ has degree $p$ and leading coefficient $a\ne0$ independent of $s$. When we subtract the slopes for $z\ne z'$, the common first derivative cancels. Taylor's formula gives
\[
 q_{z,z'}(y):=(D_z-D_{z'})V_s(y)
   =\sum_{r=2}^{p}\frac{V_s^{(r)}(y)}{r!}
       \bigl(z^{r-1}-(z')^{r-1}\bigr).
\]
This formula also holds if either mark is zero. Only the term $r=2$ contributes to the coefficient of $y^{p-2}$, so
\[
 [y^{p-2}]\,q_{z,z'}=a\binom p2(z-z')\ne0 .
\]
Thus $q_{z,z'}$ has degree $p-2$ and only finitely many zeros. For $p=2$ it is a nonzero constant. The infinite support of $X_{s-}$ therefore gives a strictly positive mean square
\[
       \E|S_s(z)-S_s(z')|^2=\E\bigl[|q_{z,z'}(X_{s-})|^2\bigr]>0
       \qquad (s>0,\ z\ne z').
\]
First take $z'=0$. Since $S_s(0)=(A_s^{\loc}f)(X_{s-})$, Tonelli's theorem gives zero error in \eqref{isom} for the prescribed integrand precisely when $\rho(\R\setminus\{0\})=0$, equivalently $\nu=0$. Applying the same argument to both marks in \eqref{err} gives zero minimum error precisely when $\rho\otimes\rho$ is concentrated on the diagonal. Two distinct support points would have disjoint neighbourhoods of positive measure, so this is equivalent to $\rho=v\delta_c$ for some $c\in\R$. If $c=0$ then $X$ is a scaled Brownian motion. Otherwise $\sigma=0$ and $\nu=(v/c^2)\delta_c$, giving the stated compensated Poisson process by centring.
\end{proof}

For constant $f$ the slope is independent of the mark and both errors vanish. For $f(y)=y$, the slope $y+z/2$ gives squared error $T\int z^4\nu(\dd z)/4$ with the prescribed integrand.

\smallskip
\noindent\emph{From the square to a prescribed polynomial.}
In the additive model \O ksendal and Sulem \cite[Chap.~2]{OS} show that the square is replicable precisely in the Brownian and single-jump-size Poisson cases (see \href{https://imada.sdu.dk/u/njn/spring/oksendalsulem.pdf\#page=49}{Example~2.11, pp.~35--36 of the 2009 text}). For the square the slope across a jump differs from the derivative by $z$. The same classification follows for every quadratic since
\[
 (aX_T^2+bX_T+c)-\E(aX_T^2+bX_T+c)
       =a(X_T^2-vT)+\int_0^T b\,\dd X_s .
\]
Theorem~\ref{single} extends this test to each polynomial fixed in advance, of any degree $p\ge2$, including nonconvex polynomials. The leading term of $q_{z,z'}$ prevents the slopes at two distinct marks from agreeing almost surely. Thus at any one $T>0$ an exact representation exists if and only if $X$ is a scaled Brownian motion or a scaled compensated Poisson process. Prescribing $H_s=(P_{T-s}^{\loc}\Psi)'(X_{s-})$ singles out scaled Brownian motion.

The predictable representation property asks for an integral representation of \emph{every} centred square-integrable functional of the process in its natural filtration. For the classical classification see He and Wang \cite[Theorem~3.3]{HeWang} and Nualart and Schoutens \cite{NS}. For a related criterion involving power jumps and the whole family of Kailath--Segall polynomials see Sol\'e and Utzet \cite[Theorem~3.7]{SU}.

\smallskip
\noindent\emph{The projection and its antecedents.}
The minimisation in Theorem~\ref{single} is the classical quadratic hedging problem. For the error decomposition see Cont, Tankov and Voltchkova \cite[Proposition~4 and its proof]{CTV}. The Galtchouk--Kunita--Watanabe projection in Geiss and Nguyen \cite[(10.2), Proposition~10.1 and (10.4)]{GN} gives $H^*$ directly. Take their direction $D=1$ and terminal function $V_T$. Their conditional mean is $P_{T-s}^{\loc}V_T=V_s$, and their probability measure on marks is $\rho/v$.

For payoffs given by Fourier transforms of finite measures, Goutte, Oudjane and Russo \cite[(4.10) in the preprint]{GOR} obtain a related formula combining a derivative and jump differences under a first-moment condition. See also the projection by averaging the last mark in Geiss, Geiss and Laukkarinen \cite[Lemma~4.2 in the preprint]{GGL}. For pure jumps Last and Penrose \cite[Theorems~5.4--5.5 in the preprint]{LPmart} also give a criterion for exact representation of an individual claim.

\smallskip
\noindent\emph{Moment assumptions.}
For fixed $\Psi$ of degree $p\ge2$ both tests require only $\E|X_1|^{2p}<\infty$. The semigroup on polynomials of degree at most $p$ has bounded coefficients on $[0,T]$, giving
\[
 |D_zV_s(y)|^2\le C_{\Psi,T,X}\big(1+|y|^{2p-2}+|z|^{2p-2}\big).
\]
The moments of $X_s$ through order $2p$ are bounded on $[0,T]$ by the same characteristic function calculation. Moreover,
$\int |z|^{2p-2}\rho(\dd z)=\int |z|^{2p}\nu(\dd z)<\infty$.
These bounds justify the isometries in the proof. We assume all moments when treating arbitrary polynomial degrees or allowing observations at unrestricted indices in Section~\ref{entrycost}.

\smallskip
\noindent\emph{Why the polynomial hypothesis matters.}
A non-affine analytic payoff can have an exact integral representation even when there are two jump sizes. Let $N^1,N^2$ be independent Poisson processes of rate one and set
\[
 X_t=N_t^1+3N_t^2-4t,\qquad
 \Psi(y)=2^{y+4T}\cos\big(\pi(y+4T)\big).
\]
On the support of $X_T$ the values of $\Psi$ are $(-2)^k$, $k\in\N_0$. Consider
\[
 W_t=e^{-12(T-t)}(-2)^{N_t^1+3N_t^2},\qquad 0\le t\le T .
\]
The exponent of $-2$ is $X_t+4t$, so $W$ is adapted to the filtration of $X$. At jumps of size $1$ and $3$ the changes in $W$ are $-3W_{t-}$ and $-9W_{t-}$, respectively. Between jumps the derivative is $12W_t$. Thus $\dd W_t=-3W_{t-}\,\dd X_t$. The Poisson exponential moments give $\E\int_0^T W_{s-}^2\,\dd s<\infty$. Since $W_T=\Psi(X_T)$, we obtain
\[
 \Psi(X_T)-\E \Psi(X_T)=W_T-W_0=-3\int_0^T W_{s-}\,\dd X_s .
\]

\subsection{Reading the integrand from the covariance table}\label{productintegral}
The projection in Theorem~\ref{single} averages slopes under $\rho/v$. We can recover this mean slope from the difference between the two products in \eqref{rowproduct}. Taking $Z=X_1$ in Theorem~\ref{mom} gives
\[
 B_j=A_1^{\loc} y^j,\qquad G_{jk}=\E[B_j(X_1)B_k(X_1)] \quad (j,k\ge1).
\]
The first row determines the optimal integrand at every maturity. Its first three entries decide exactness. Section~\ref{entrycost} asks whether choosing entries from the whole table can reduce these numbers.

\par\ifdim\dimexpr\pagegoal-\pagetotal\relax<21\baselineskip\newpage\fi
\begin{corollary}[Covariances and the two representation tests]\label{rowtest}
Under the assumptions of Section~\ref{levytranslations}, fix $T>0$ and a polynomial $\Psi$ of degree $p\ge2$. On polynomials $h$ define
\[
 \mathcal R h=\sum_{j\ge1}G_{1j}\frac{h^{(j)}}{j!}.
\]
For $t>0$ the correction to ordinary multiplication on symbols satisfies
\begin{equation}\label{rowcorrection}
     \mathcal R h=\frac{C_{P_t^{\loc}}(y,h)-yh}{t}.
\end{equation}
Put $f=(P_T^{\loc}\Psi)'$. The optimal predictable integrand for $\Psi(X_T)-\E \Psi(X_T)$ in mean square is
\begin{equation}\label{optimalrow}
 H_s^*=\frac{(\mathcal R P_{T-s}^{\loc}\Psi)(X_{s-})}{G_{11}}
       =\frac{(A_s^{\loc}\mathcal R Jf)(X_{s-})}{G_{11}} .
\end{equation}
Thus $G_{11},\ldots,G_{1p}$ determine the polynomial to be evaluated at time $s$ and state $X_{s-}$. We call $H$ \emph{exact} if $I_T(H)=\Psi(X_T)-\E \Psi(X_T)$ almost surely. The two criteria for exactness are
\begin{align}
 H_s=(P_{T-s}^{\loc}\Psi)'(X_{s-})\ \text{is exact}
       &\quad\Longleftrightarrow\quad G_{13}=0,\label{rowexactD}\\
 \text{some }H\in\mathcal H_T\ \text{is exact}
       &\quad\Longleftrightarrow\quad G_{11}G_{13}=G_{12}^2.\label{rowexactH}
\end{align}
Thus $G_{13}$ alone decides \eqref{rowexactD}, and $G_{11},G_{12},G_{13}$ decide \eqref{rowexactH}.
\end{corollary}

\begin{proof}
Write $\kappa_j$ for the $j$th cumulant of $X_1$. At time $t$ the cumulants are $t\kappa_j$, so \eqref{firstrow} and \eqref{rowproduct} give \eqref{rowcorrection}. By the L\'evy exponent in Lemma~\ref{space},
\[
 G_{1j}=\kappa_{j+1}=\int_{\R}z^{j-1}\rho(\dd z)\qquad(j\ge1),
\]
with $z^0=1$ also at zero. The Taylor formula for a polynomial now gives
\begin{equation}\label{averagedslopes}
 (\mathcal R h)(y)=\int_{\R}D_z h(y)\,\rho(\dd z).
\end{equation}
In particular $G_{11}=v$. Since $V_s=A_s^{\loc}Jf=P_{T-s}^{\loc}\Psi-(P_T^{\loc}\Psi)(0)$, the projection in Theorem~\ref{single} yields \eqref{optimalrow}. Here $\mathcal R$ annihilates constants and commutes with $A_s^{\loc}$ by translation invariance. Centring and the cumulants $(T-s)\kappa_j$, $2\le j\le p$, determine $P_{T-s}^{\loc}\Psi$. The operator $\mathcal R$ on that polynomial uses only the first $p$ entries of the row.

The entries $G_{11},G_{12},G_{13}$ are the mass and first two moments of $\rho$. Thus $G_{13}=0$ precisely when $\rho$ is supported at zero. The second test measures the variance of the mark under $\rho/v$,
\[
 G_{11}G_{13}-G_{12}^2
    =v^2\Var_{\rho/v}(z)
    =v\int_{\R}\left(z-\frac{G_{12}}{v}\right)^2\rho(\dd z).
\]
It vanishes precisely when $\rho$ is concentrated at one point. Theorem~\ref{single} gives both assertions.
\end{proof}

The law condition in \eqref{rowexactH} is classical. Dividing $v\kappa_4-\kappa_3^2$ by $v^3$ gives the excess kurtosis of $X_1$ minus its squared skewness. For infinitely divisible laws see Rohatgi and Sz\'ekely \cite{RS} for the inequality and Gupta, M\'ori and Sz\'ekely \cite{GMS} for equality. The same difference enters second-order approximations of hedging errors in exponential L\'evy models \cite[Theorems~3.7--3.8 in the preprint]{CDK}. Here its vanishing decides exact representation of each fixed nonlinear polynomial in the additive model. Theorem~\ref{decisioncost} asks how many individual covariances are necessary to make that decision.

\smallskip
\noindent\emph{The role of each entry.}
By \eqref{gram} and \eqref{firstrow}, $G_{22}=\kappa_4+2v^2=G_{13}+2G_{11}^2$. Hence $G_{22}$ can replace $G_{13}$ once $G_{11}$ is known. To see why all three entries in this test matter, realise each $\rho$ below by setting $\sigma^2=\rho(\{0\})$, $\nu(\dd z)=z^{-2}\rho(\dd z)$ off zero and centring the process.
\begin{center}
\begin{tabular}{@{}lcccl@{}}
\toprule
$\rho$ & $G_{11}$ & $G_{12}$ & $G_{22}$ & Exact for some $H$\\
\midrule
$\delta_0$ & $1$ & $0$ & $2$ & yes\\
$\delta_1$ & $1$ & $1$ & $3$ & yes\\
$(\delta_{-1}+\delta_1)/2$ & $1$ & $0$ & $3$ & no\\
$(\delta_1+\delta_3)/4$ & $1/2$ & $1$ & $3$ & no\\
\bottomrule
\end{tabular}
\end{center}
Rows one and three agree on $G_{11},G_{12}$, rows two and three on $G_{11},G_{22}$, and rows two and four on $G_{12},G_{22}$. Each pair gives opposite answers. Theorem~\ref{decisioncost} rules out any other choice of two entries.

The generator in Lemma~\ref{space} gives \eqref{averagedslopes} through its commutator with $M_y$, multiplication by $y$,
\[
 \begin{aligned}
 ([\mathcal L,M_y]h)(y)
   &=\sigma^2h'(y)+\int_{\R\setminus\{0\}}z\big(h(y+z)-h(y)\big)\,\nu(\dd z)\\
   &=\int_{\R}D_z h(y)\,\rho(\dd z)=(\mathcal Rh)(y).
 \end{aligned}
\]
The mass of $\rho$ is $v$, so the mean slope is $(\mathcal Rh)(y)/v$.

The operator $\mathcal R$ also occurs in the covariance identity
\[
             \E[X_1 h(X_1)]=\E[(\mathcal R h)(X_1)] .
\]
Set $t=1$ in \eqref{rowcorrection}, replace $h$ by $P_1^{\loc}h$ and evaluate at zero, using $A_1^{\loc}y=y$ and $\mathcal R P_1^{\loc}=P_1^{\loc}\mathcal R$. Compare Arras and Houdr\'e \cite[Remark~3.1(i), (3.6) in the preprint]{Arras} after centring.

\smallskip
\noindent\emph{Do the three entries determine the integrand?}
Even when the three displayed covariances agree, the optimal integrands can differ. Take
\[
 \rho_1=(\delta_{-1}+\delta_1)/2,\qquad
 \rho_2=(4\delta_{-1/2}+\delta_2)/5 .
\]
Both measures give $(G_{11},G_{12},G_{22})=(1,0,3)$, but their third moments are $0$ and $3/2$. For $\Psi(y)=y^4$ the two polynomials $P_{T-s}^{\loc}\Psi$ agree, since they use only the first four cumulants. Write $h$ for this common polynomial and index $\mathcal R$ and the entries by the law. Only $G_{14}$ differs in the first four entries of the row. Since $G_{11}=1$ and $h^{(4)}=4!$, the difference of the optimal integrands at every time and state is
\[
 (\mathcal R_2 h)(y)-(\mathcal R_1 h)(y)
     =\left(G_{14}^{(2)}-G_{14}^{(1)}\right)\frac{h^{(4)}(y)}{4!}=\frac32 .
\]

For standard Brownian motion $\mathcal R=\partial_y$. For translations of $Y_t=N_t-\lambda t$ we have $\rho=\lambda\delta_1$. Hence
\[
 \mathcal R=\lambda\Delta,\qquad \mathcal R/v=\Delta,\qquad
 \Delta\big((y^2-\lambda T)/2\big)=y+\tfrac12 .
\]
This recovers the translation integrand in \eqref{special}, where varying the intensity changes both the terminal observable and its integrand.

\subsection{Sharp bounds for deciding exactness and recovering the integrand}\label{entrycost}
Keep the hypotheses of Corollary~\ref{rowtest}. We know $\Psi$ and $T$. As in Section~\ref{entryrule}, each observation gives one exact unit-time Appell covariance $G_{jk}$. A deterministic rule may choose any positive indices using the earlier answers. We count observations in the worst case over the laws of $X$. Neither the variance $v$ nor the centring constant $\E\Psi(X_T)$ is supplied. The tasks below do not require us to return the centring constant.

\par\ifdim\dimexpr\pagegoal-\pagetotal\relax<6\baselineskip\newpage\fi
\begin{theorem}[Minimum numbers of covariances for exactness]\label{decisioncost}
Fix $\Psi$ of degree $p\ge2$ and $T>0$. Deciding whether the prescribed derivative is exact in \eqref{rowexactD} requires exactly one observation in the worst case. Deciding whether \emph{any} exact integrand exists in \eqref{rowexactH} requires exactly three, even if the entries are chosen adaptively anywhere in the table.
\end{theorem}

The criteria in Corollary~\ref{rowtest} give the upper bounds. The difficulty is to exclude \emph{every} choice of two entries, including entries of arbitrarily high order. Appendix~\ref{decisionproof} constructs a single scaled compensated Poisson process at which an exact integrand exists. For any two entries selected there, we can add a second jump size and adjust the original rate and size to preserve both answers. For the resulting process,
\[
                    G_{11}G_{13}-G_{12}^2>0 .
\]
By \eqref{rowexactH}, no predictable square-integrable scalar integrand against the new process represents the centred payoff exactly.

\smallskip
\noindent\emph{Recovering the integrand.}
Fix $0<s<T$ and put $\tau=T-s$. Predictable integrands are defined only up to equality almost everywhere. The polynomial version in \eqref{optimalrow} specifies a value even outside the support of $X_s$. We have $H_s^*=H^*(s,X_{s-})$, where $H^*(s,y)$ is the mean slope
\[
 H^*(s,y)=\frac{(\mathcal R P_\tau^{\loc} \Psi)(y)}{v}
       =\int_{\R}D_z(P_\tau^{\loc} \Psi)(y)\,\frac{\rho(\dd z)}{v}.
\]
At one state, two freely chosen polynomial expectations suffice for any degree. By \eqref{rowcorrection} with $h=P_\tau^{\loc} \Psi$, $A_\tau^{\loc} y=y$ and $\E X_\tau^2=\tau v$, the slope is the regression coefficient of the future payoff on the remaining increment,
\begin{equation}\label{remaining}
 H^*(s,y)=\frac{\E[X_\tau \Psi(y+X_\tau)]}{\tau v}
         =\frac{\E[X_\tau \Psi(y+X_\tau)]}{\E[X_\tau^2]}.
\end{equation}
The numerator in \eqref{remaining} combines moments for a particular $\Psi$, $y$ and $\tau$. An individual $G_{jk}$ describes the process alone. For example, since $\kappa_{j+1}(X_\tau)=\tau G_{1j}$, the same entries $G_{11},\ldots,G_{1p}$ suffice for every payoff of degree at most $p$, at every state and maturity. Can we use fewer entries if we need only one value? We allow each choice of indices to depend on $\Psi$, $y$, $\tau$ and all preceding answers.

Write $q=\tau v$ and $u_j=\E X_\tau^j/q$ for $j\ge2$, so $u_2=1$. For a given $y$ put
\[
 \mathcal U_y=\{j\in\{3,\ldots,p+1\}:\Psi^{(j-1)}(y)\ne0\},
 \qquad h_y=|\mathcal U_y|.
\]
Taylor expansion in \eqref{remaining} gives
\begin{equation}\label{statevalue}
 H^*(s,y)=\Psi'(y)+\sum_{j\in \mathcal U_y}
                    \frac{\Psi^{(j-1)}(y)}{(j-1)!}\,u_j .
\end{equation}

\par\ifdim\dimexpr\pagegoal-\pagetotal\relax<8\baselineskip\newpage\fi
\begin{theorem}[One state and the whole polynomial]\label{statecost}
Fix $\Psi$ of degree $p\ge2$ and $0<s<T$. The minimum number of observations in the worst case is $p$ for the polynomial $H^*(s,\cdot)$. It is also $p$ for the single value $H^*(s,y)$ at any prescribed state $y$ outside the finite zero set of $\prod_{r=2}^p \Psi^{(r)}$. At every state the minimum for the single value lies between $h_y+1$ and $p$, inclusive. These bounds hold for adaptive choices anywhere in the table.
\end{theorem}

Why does a single number usually cost as much as the entire polynomial? Under $X\mapsto cX$ each covariance $G_{ab}$ scales by $c^{a+b}$, while the ratios $u_j$ in \eqref{statevalue} scale by distinct powers $c^{j-2}$. Appendix~\ref{stateproof} shows that at a law chosen so that all the relevant ranks are maximal, the differentials of the observed entries must therefore span the differential of each ratio occurring in \eqref{statevalue},
\[
 \dd u_j\in\operatorname{span}\{\dd G_{ab}:(a,b)\text{ is observed}\}
                        \qquad(j\in\mathcal U_y).
\]
This condition concerns the list of entries selected at that law and requires no differentiability of the rule that selects them. One further independent observation is needed because the entries also depend on the unknown variance $q$ when the ratios are held fixed. Proposition~\ref{attain} gives a finite test for equality at the lower bound.

If $v$ is supplied, the cost for the whole polynomial drops to $p-1$. The remaining first-row entries $G_{12},\ldots,G_{1p}$ suffice. Any further saving would contradict Theorem~\ref{statecost}, since one can always start by observing $G_{11}=v$.

\begin{example}[A quartic at the origin]\label{quarticcost}
For $\Psi(x)=x^4$ at the state $y=0$ only $u_5$ occurs. In terms of unit-time cumulants,
\[
 H^*(s,0)=u_5=\kappa_5/v+10\tau\kappa_3,\qquad
 G_{23}=\kappa_5+6v\kappa_3 .
\]
There are ten ways to split five labels into a pair and a triple. In \eqref{gram} both blocks must meet both colours. The pair must therefore contain one of the two labels of the first colour and one of the three of the second. All $2\cdot3=6$ choices leave a triple containing both colours.

For two observations to suffice, Proposition~\ref{attain} requires an entry of index sum five expressible in $q,u_5$ alone. Since $q=\tau v$ and $u_3=\kappa_3/v$, the two candidates are
\[
 G_{14}=\kappa_5=vu_5-10\tau v^2u_3,\qquad
 G_{23}=vu_5+(6-10\tau)v^2u_3 .
\]
For $\tau>0$ only the coefficient of $u_3$ in $G_{23}$ can vanish. It does so precisely at $\tau=3/5$. At that time two observations suffice and are necessary. At every other positive remaining time the minimum is three. The corresponding formulas are
\[
 H^*(s,0)=
 \begin{cases}
   G_{23}/G_{11}, &\tau=3/5,\\
   G_{14}/G_{11}+10\tau G_{12}, &\tau>0,\ \tau\ne3/5 .
 \end{cases}
\]
The second formula also holds at $\tau=3/5$, where the first saves one observation. Time here is measured in the units of the covariance table.
\end{example}

\noindent\emph{From stochastic integration to restricted averages.}
Proposition~\ref{comparison} uses the entire symbol to transfer an observable. We now fix the law at each parameter and ask what survives when parameters must vary together. Consider the increments in Corollary~\ref{pathpoly}.

Take two intervals of equal length and vary their means together. These averages cannot distinguish the difference of the increments from zero,
\[
 F=\xi_1-\xi_2,\qquad f(x_1,x_2)=x_1-x_2,\qquad f(t,t)=0 .
\]
The restricted symbol determines the sum of the partial derivatives along the diagonal. Although the derivatives cancel in this sum, the stochastic integral uses them separately,
\[
 \begin{gathered}
 \frac{\dd}{\dd t}f(t,t)=(\partial_1 f+\partial_2 f)(t,t)=0,\qquad
 (\partial_1 f,\partial_2 f)=(1,-1),\\
 F=\int_0^T H_s\,\dd X_s,\qquad H_s=\one_{I_1}(s)-\one_{I_2}(s).
 \end{gathered}
\]
Proposition~\ref{tangent} makes precise which derivatives are determined by restricted means. We first ask which observables these means can distinguish.

\section{Information retained by restricted averages}\label{kernel}

Fix $P$ in Definition~\ref{def} and retain only some values of $PF$. For two Gaussian variables subject to a common shift, the retained means have a simple interpretation in terms of conditioning.

\subsection{A common Gaussian shift}\label{diag}
Let $Z_1,Z_2$ be independent standard normal variables. For a polynomial $F$ and two shifts $u=(u_1,u_2)$, write $P_2F(u)=\E F(u_1+Z_1,u_2+Z_2)$. Use the Wick product defined by this full average. Now retain only
\[
                    QF(t)=P_2 F(t,t),\qquad t\in\R .
\]
The difference $R(y)=y_1-y_2$ has average $u_1-u_2$. As $P_2(R^2)=(u_1-u_2)^2+2$, its Wick square is $R^2-2$. Consequently
\begin{equation}\label{lost}
QR=0,\qquad Q(R\diamond F)=0\ \text{for every polynomial }F,\qquad Q(R^2)=2 .
\end{equation}
Indeed $Q(F\diamond G)=QF\,QG$ by restriction. Wick multiplication cannot distinguish $R$ from zero, whereas ordinary multiplication by $R$ can.

Call $K$ a \emph{multiplier} for $Q$ if $QF=QG$ implies $Q(KF)=Q(KG)$ for every $F,G$.

\par\ifdim\dimexpr\pagegoal-\pagetotal\relax<5\baselineskip\newpage\fi
\begin{proposition}\label{diagonal}
For a polynomial $F$, the common-shift averages determine precisely the conditional expectation of $F(Z_1,Z_2)$ given $Z_1+Z_2$. The ordinary polynomial multipliers are exactly the polynomials in $y_1+y_2$.
\end{proposition}
\begin{proof}
Set $s=(y_1+y_2)/\sqrt2$ and $d=(y_1-y_2)/\sqrt2$, and write $\widetilde F(s,d)=F(y_1,y_2)$. At the reference law the corresponding random variables $S,D_0$ are independent standard normals. A common shift changes $S$ to $S+\sqrt2\,t$ and leaves $D_0$ unchanged. Integrate out $D_0$ to obtain the one-variable observable $F_0(s)=\E\widetilde F(s,D_0)$. With $P$ the Gaussian average of Section~\ref{wick}, $QF(t)=(PF_0)(\sqrt2\,t)$. Inverting $P$ recovers $F_0$, and independence gives $F_0(S)=\E[F(Z_1,Z_2)\mid S]$.

Every polynomial in $s$ is a multiplier by conditioning. Conversely, for a multiplier $K$ put $K_0(s)=\E\widetilde K(s,D_0)$ and $H(y)=K(y)-K_0(s)$. Then $QH=0$ and, since $\E[H(Z_1,Z_2)\mid S]=0$,
\[
        0=Q(KH)(0)=\E[H(Z_1,Z_2)^2].
\]
The Gaussian density is positive everywhere, so the polynomial $H$ vanishes identically.
\end{proof}

Here we condition on a linear Gaussian coordinate. For Gaussian projection and its relation to Wick and ordinary multiplication see Lanconelli \cite[(2.2), Corollary~4.6 and Remark~4.7]{Lanconelli}.

\subsection{Equivalence classes and descent}
Even without a conditioning variable, we can describe exactly what a linear map $Q$ on $\OO$ retains. Put $\KK=\ker Q$ and write $F\sim G$ if $QF=QG$. The \emph{equivalence class} of $F$ is $F+\KK$. Thus $F+\KK\mapsto QF$ identifies the quotient space $\OO/\KK$ with the range of $Q$. Two linear maps on $\OO$ determine one another exactly when their kernels agree.

An operation \emph{descends} if changing representatives leaves the data for the result unchanged. For an operation $L$ on one observable this means
\[
             QF=QG\quad\Longrightarrow\quad Q(LF)=Q(LG).
\]
For an operation with a restricted domain we also require the data to determine admissibility. The domain must then be a union of classes of tuples. If admissibility is given separately, we compare only admissible representatives.

\par\ifdim\dimexpr\pagegoal-\pagetotal\relax<13\baselineskip\newpage\fi
\begin{lemma}[Descent]\label{descent}
A linear operator $L:\OO\to\OO$ descends if and only if $L\KK\subseteq\KK$. The ordinary multipliers for $Q$ form the unital algebra
\begin{equation}\label{M}
       \MM(Q)=\{F\in\OO:F\KK\subseteq\KK\}.
\end{equation}
Ordinary multiplication descends in both arguments if and only if $\KK$ is an ideal of $\OO$, that is, $F\KK\subseteq\KK$ for every $F\in\OO$. If $QF=(PF)|_U$ for $\varnothing\ne U\subseteq\Theta$, then $\diamond_P$ always descends. If some $K_x$, $x\in U$, satisfies $\int F^2\,\dd K_x>0$ for every nonzero $F\in\OO$, ordinary multiplication descends in both arguments only when $Q$ is injective.
\end{lemma}
\begin{proof}
Replacing $G$ by $G+H$ with $H\in\KK$ changes the retained values by
\[
 \begin{aligned}
 Q(L(G+H))-Q(LG)&=Q(LH),\\
 Q(F(G+H))-Q(FG)&=Q(FH).
 \end{aligned}
\]
Each difference must vanish for every $H\in\KK$, giving the first three criteria. Multipliers contain $1$ and are closed under sums, scalar multiples and products. For restricted averages $Q(F\diamond_P G)=(QF)(QG)$. Finally, if $\KK$ is an ideal, $H\in\KK$ implies $H^2\in\KK$, so strict positivity forces $H=0$.
\end{proof}

\subsubsection*{The defining rule for classes}
For $QF=(PF)|_U$ on a nonempty $U\subseteq\Theta$, let $I(U)=\{f\in\SSS:f|_U=0\}$. This is an ideal of $\SSS$, and $\KK=A I(U)$. Write $[F]$ and $[f]$ for the respective classes. Then
\begin{equation}\label{classP}
 \bar P:(\OO/\KK,\diamond_P)\longrightarrow(\SSS/I(U),\cdot),
 \qquad [F]\longmapsto[PF]
\end{equation}
is an algebra isomorphism. Indeed $P$ is bijective, $P\KK=I(U)$ and $P(F\diamond_P G)=(PF)(PG)$. If an operation $L$ on symbols induces $\bar L$ on their classes, \eqref{definingrule} becomes
\[
       \bar P\big([L_P(F_1,\ldots,F_k)]\big)
              =\bar L\big(\bar P[F_1],\ldots,\bar P[F_k]\big).
\]
The answer is unique as a class. Ordinary multiplication on these classes may be ill defined, as \eqref{lost} shows. If two models share the symbol space and retained set $U$, then $U_{21}=A_2P_1$ maps $A_1 I(U)$ onto $A_2 I(U)$. Hence
\[
          [F]\longmapsto[U_{21}F]
\]
is a bijection. By \eqref{classP} it preserves the transported product and intertwines the operations induced by common operations on symbol classes. This extends Proposition~\ref{comparison} to restricted data.

\begin{example}[A discarded direction]\label{hidden}
For independent standard Gaussian variables $Z_1,Z_2$ and polynomials $F(y_1,y_2)$, take $QF(x)=\E F(Z_1+x,Z_2)$. Then
\[
 Qy_2=0,\qquad Q(y_2^2)=1,\qquad Q(\partial_{y_2}y_2)=1 .
\]
Even conditioning can detect the discarded coordinate. Let $L$ be conditional expectation given $Z_1+Z_2$ under the original law, expressed as a polynomial in the two coordinates. This is well defined since $Z_1-Z_2$ is independent of $Z_1+Z_2$. Symmetry gives $Ly_2=(y_1+y_2)/2$, so $Q(Ly_2)(x)=x/2$. Differentiation in the first coordinate satisfies $Q\partial_{y_1}=\partial_x Q$. Now let the two shifts vary independently. If $F$ is a nonzero polynomial with leading homogeneous part $F_m$, then
\[
 \E F(u_1+Z_1,u_2+Z_2)=F_m(u_1,u_2)+\text{terms of lower degree}.
\]
Thus the full average cannot vanish identically, so it determines $F$.
\end{example}

\begin{example}[Intersections of events]\label{events}
Let $X_1,X_2$ be independent geometric counts with $\Prob_q(X_j\ge a)=q^{ja}$, $0<q<1$. The events $B=\{X_1\ge2\}$ and $C=\{X_2\ge1\}$ have equal probabilities for every $q$, but intersection with $B$ distinguishes them.
\[
 \Prob_q(B)=\Prob_q(C)=q^2,\qquad
 \Prob_q(B\cap B)=q^2\ne q^4=\Prob_q(C\cap B).
\]
Thus multiplication by $\one_B$ detects a difference that the entire curve of probabilities misses.
\end{example}

The algebraic part of Lemma~\ref{descent} applies to complex functions on a finite cyclic group. Use normalised counting measure for convolution and the Fourier transform. Retain the frequencies in a proper subset $\Lambda$ containing zero. Convolution descends because the Fourier coefficients multiply,
\[
       Qf=\widehat f|_\Lambda,\qquad Q(f*g)=(Qf)(Qg).
\]
Ordinary multiplication can bring a missing frequency back to zero. For $k\notin\Lambda$ the character $\chi_k$ satisfies
\[
             Q\chi_k=0,\qquad Q(\chi_k\chi_{-k})=Q1\ne0 .
\]

\subsection{Testing selected coordinates}\label{selectedcoords}
How can a test on just one coordinate recover information lost on a curve? In Example~\ref{events}, take $F=\one_C-\one_B$. Its symbol $f(u_1,u_2)=u_2-u_1^2$ vanishes at $(q,q^2)$. For each $a\in\N_0$ the indicator $\one_{\{X_1=a\}}$ is the difference of two successive tail indicators. Dividing the test value $\E_q[F\one_{\{X_1=a\}}]$ by $\Prob_q(X_1=a)$ gives the conditional mean at $a$. Averaging this function of $X_1$ at a new parameter $t\in(0,1)$ frees the first parameter,
\[
 \E_q[F\mid X_1]=q^2-\one_B,\qquad f(t,q^2)=q^2-t^2 .
\]
Theorem~\ref{main} makes this correspondence precise for any number of coordinates.

Write $[d]=\{1,\ldots,d\}$. For $i\in[d]$ let $P_i:\OO_i\to\R[u_i]$ be an averaging bijection as in Definition~\ref{def}, with parameter interval containing $(0,1)$. Write $B_{i,a}=P_i^{-1}u_i^a$ for $a\in\N_0$. Assume that for every $0<u_i<1$ the square of each nonzero observable has strictly positive mean. All three families in Section~\ref{examples} satisfy this assumption by full support and, in the Gaussian case, continuity.

Let $P$ average over independent $X_1,\ldots,X_d$ with parameters $u=(u_1,\ldots,u_d)$. For $\alpha\in\N_0^d$ put $u^\alpha=\prod_i u_i^{\alpha_i}$ and $|\alpha|=\sum_i\alpha_i$. Subscripts restrict vectors to coordinate sets, as in $X_S=(X_i)_{i\in S}$ for $S\subseteq[d]$. Finite sums of products of one-coordinate observables and their symbols have the expansions
\begin{equation}\label{tensor}
 F(y)=\sum_{\alpha\in\N_0^d} c_\alpha \prod_{i=1}^d B_{i,\alpha_i}(y_i),
 \qquad f(u)=(PF)(u)=\sum_{\alpha}c_\alpha u^\alpha .
\end{equation}
Independence of the coordinates gives the formula for $f$. The monomials form a basis, so $P$ is a bijection onto $\R[u_1,\ldots,u_d]$. Strict positivity passes to tensor products. Every finite index set lies in a finite rectangle, whose Gram matrix is a tensor product of positive definite matrices.

Fix positive integer weights $w=(w_1,\ldots,w_d)$. On the curve
\[
      u(q)=(q^{w_1},\ldots,q^{w_d}),\qquad 0<q<1,
\]
the monomial $u^\alpha$ becomes $q^{w\cdot\alpha}$, where $w\cdot\alpha=\sum_i w_i\alpha_i$ is its \emph{weight}. Thus we see only the coefficient sum at each weight. Write $\deg_w f=\max_{c_\alpha\ne0}w\cdot\alpha$ for the \emph{weighted degree}, with $\deg_w 0=-\infty$.

Write $\E_q$ for expectation at $u(q)$. Let $\OO_S$ consist of finite sums of products of observables on the coordinates in $S$, with $\OO_\varnothing$ the constants. For $0\le r\le d$ let $Q_rF$ denote the entire family of mixed averages
\begin{equation}\label{data}
    \E_q[F(X)G(X_S)],\qquad 0<q<1,\quad S\subseteq[d],\quad |S|=r,\quad G\in\OO_S .
\end{equation}
The test $G$ uses the same realisation as $F$ and may ignore some arguments. To free the parameters in $S$, keep those in $T=[d]\setminus S$ on the curve. For any $T\subseteq[d]$ put
\[
 Z_T=\{u\in(0,1)^d:\text{ for some }q\in(0,1),
                        \ u_i=q^{w_i}\text{ for all }i\in T\}.
\]
Coordinates outside $T$ vary freely. Set $k=d-r$ and let
\begin{equation}\label{ideal}
       \II_{w,r}=\{f\in\R[u_1,\ldots,u_d]: f|_{Z_T}=0
                                  \text{ whenever }|T|=k\}.
\end{equation}

This ideal records vanishing for every choice of $r$ free parameters. Write $Q_rF=0$ when every number in \eqref{data} vanishes.

\par\ifdim\dimexpr\pagegoal-\pagetotal\relax<16\baselineskip\newpage\fi
\begin{theorem}[Freeing parameters by multiplication]\label{main}
For $F$ and $f=PF$ as in \eqref{tensor}, the following conditions are equivalent.
\begin{enumerate}
\item $Q_rF=0$.
\item $\E_q[F(X)\mid X_S]=0$ almost surely for every $q$ and every $S$ of size $r$.
\item $f\in\II_{w,r}$.
\item For every $n\ge0$, $|S|=r$ and $\beta\in\N_0^S$,
\begin{equation}\label{margin}
         \sum_{\substack{w\cdot\alpha=n\\\alpha_S=\beta}}c_\alpha=0 .
\end{equation}
\end{enumerate}
The sums in \eqref{margin} depend only on the weights and the coefficients of the symbol. Thus if the tests distinguish two symbols for one admissible choice of coordinate laws, they distinguish them for every such choice.
\end{theorem}

\begin{proof}
Fix $q$ and $S$ and put $T=[d]\setminus S$. By independence a version of $\E_q[F(X)\mid X_S]$ is $F_{q,S}(X_S)$, where
\begin{equation}\label{condition}
    F_{q,S}(y_S)=\sum_\alpha c_\alpha q^{\sum_{i\in T}w_i\alpha_i}
                                      \prod_{i\in S}B_{i,\alpha_i}(y_i).
\end{equation}
The observable $F_{q,S}$ belongs to $\OO_S$. If all mixed averages vanish, take $G=F_{q,S}$ at this fixed $q$ and condition on $X_S$. This gives $\E_q[F_{q,S}(X_S)^2]=0$. Conversely, if the conditional mean vanishes almost surely, conditioning gives zero for every test. By strict positivity, almost sure vanishing is equivalent to $F_{q,S}=0$ in $\OO_S$.

Let $P_S$ average over the coordinates in $S$ with their parameters $t_i$ free, and write $q^{w_T}=(q^{w_i})_{i\in T}$. Applying $P_S$ to \eqref{condition} gives
\[
 (P_S F_{q,S})(t_S)=f(t_S,q^{w_T})
   =\sum_\beta t_S^\beta\sum_{\alpha_S=\beta}c_\alpha q^{w_T\cdot\alpha_T}.
\]
Since $P_S$ is injective, $F_{q,S}=0$ for all $q,S$ precisely when $f\in\II_{w,r}$. To read off the terms of weight $n$, write $[m]g$ for the coefficient of the monomial $m$ in a polynomial $g$. For $n\ge w_S\cdot\beta$ we obtain
\[
 [t_S^\beta q^{n-w_S\cdot\beta}]\,f(t_S,q^{w_T})
       =\sum_{\substack{w\cdot\alpha=n\\\alpha_S=\beta}}c_\alpha .
\]
For smaller $n$ the sum is empty. Vanishing on the open parameter set is equivalent to vanishing of every coefficient.
\end{proof}

\smallskip
\noindent\emph{Why partitions appear.}
Take $w_i=i$ and $d\ge n$. As in the introduction, draw a partition of $n$ independently of the geometric counts. Write $M=(M_1,\ldots,M_d)$ for its multiplicities, $p_\alpha=\Prob(M=\alpha)$ and $B=\{X_i\ge M_i\text{ for all }i\}$. Given the counts, the chance of success is the observable
\[
     F(y)=\Prob(M_i\le y_i\text{ for all }i)
         =\sum_{\sum_i i\alpha_i=n}p_\alpha\prod_i\one_{\{y_i\ge\alpha_i\}} .
\]
Its full symbol is $f(u)=\sum_\alpha p_\alpha u^\alpha$. On the curve $u_i=q^i$ every term has the same power $q^n$. For example, take $n=4$ and write $p(\lambda)$ for the probability of the partition $\lambda$ listed by its parts. Grouping terms in \eqref{margin} by the number of parts of size two gives the distribution of $M_2$,
\[
 \begin{aligned}
 \Prob(M_2=0)&=p(4)+p(3,1)+p(1,1,1,1),\\
 \Prob(M_2=1)&=p(2,1,1),\\
 \Prob(M_2=2)&=p(2,2).
 \end{aligned}
\]

Recording $X_S$ on successful trials gives mixed averages by independence,
\[
       \E_q[F(X)G(X_S)]=\E_q[\one_B G(X_S)]
                        =q^n\E_q[G(X_S)\mid B] .
\]
The tests include indicators of exact counts, since $\one_{\{y=a\}}=\one_{\{y\ge a\}}-\one_{\{y\ge a+1\}}$. Thus the conditional distribution of $X_S$ gives exactly the mixed averages for $S$. As $q$ varies, these averages determine precisely the joint distribution of $M_S$ by the proof of Theorem~\ref{main}.

In fact a single known $q\in(0,1)$ suffices. Since $\Prob_q(B\mid M=\alpha)=q^n$ for every partition of positive mass, conditioning on $B$ leaves the law of $M$ unchanged. Given $M=\alpha$ and $B$, the excesses $X_i-\alpha_i$ are independent with their original geometric laws by memorylessness. Thus for $0<z_i<1$,
\[
 \E_q\!\left[\prod_{i\in S}z_i^{X_i}\,\middle|\,B\right]
    =\E\!\left[\prod_{i\in S}z_i^{M_i}\right]
      \prod_{i\in S}\frac{1-q^i}{1-q^i z_i}.
\]
Dividing by the known positive factor recovers the generating polynomial of $M_S$. This argument uses the known weight and geometric laws. Section~\ref{part} uses the same marginal sums for general signed coefficients.

\smallskip
\noindent\emph{Why the hypotheses of Theorem~\ref{main} matter.} Take two equal weights and $F(y)=y_1-y_2$. For point masses $X_i=u_i$ the one-coordinate averages are the identity on polynomials, but strict positivity fails. For $X_i=u_i+Z$ with the same standard Gaussian $Z$ in both coordinates, strict positivity holds in each coordinate, but independence fails. In both models $F(X)=0$ almost surely on the diagonal, so every one-coordinate test gives zero. Yet the symbol is nonzero off the diagonal,
\[
                 Q_1F=0,\qquad (PF)(u_1,u_2)=u_1-u_2 .
\]
Freeing either parameter distinguishes $F$ from zero. Thus in each example condition~(1) of Theorem~\ref{main} no longer implies condition~(3).

\par\ifdim\dimexpr\pagegoal-\pagetotal\relax<6\baselineskip\newpage\fi
\subsection{Recovery on a finite set of degrees}
Suppose the indices in \eqref{tensor} lie in a known finite rectangle. Put $B^S_\beta=\prod_{i\in S}B_{i,\beta_i}$ and expand $F_{q,S}=\sum_\beta b_\beta(q)B^S_\beta$. Testing against this basis gives a finite system for $b(q)=(b_\beta(q))_\beta$,
\[
   \big(\E_q[FB^S_\gamma]\big)_\gamma =
   \big(\E_q[B^S_\gamma B^S_\beta]\big)_{\gamma,\beta}\, b(q).
\]
The positive definite Gram matrix determines $b(q)$ from the test values. If $\deg_w f\le n$, each $b_\beta$ has degree at most $n$ in $q$, so interpolation at $n+1$ distinct values recovers the sums in \eqref{margin}. Equal kernels in symbol coordinates can give different Gram matrices. We obtain no uniform stability bound.

\par\ifdim\dimexpr\pagegoal-\pagetotal\relax<8\baselineskip\newpage\fi
\begin{corollary}\label{transportdesc}
The data $Q_rF$ and the class of $PF$ modulo $\II_{w,r}$ determine each other,
\[
       Q_rF=Q_rG\quad\Longleftrightarrow\quad PF-PG\in\II_{w,r}.
\]
The transported product descends for every $r$. All observables are determined when $r\ge d-1$. For $r\le d-2$ the kernel is nonzero and ordinary multiplication does not descend in both arguments.
\end{corollary}
\begin{proof}
The first two claims follow from Theorem~\ref{main} and the ideal property of \eqref{ideal}. For $|T|\le1$ the set $Z_T$ is the entire open cube. When $|T|\ge2$ the nonzero polynomial
$\prod_{i<j}(u_i^{w_j}-u_j^{w_i})$ vanishes on every $Z_T$. If ordinary multiplication descended, the square of any nonzero kernel element would have zero mean for every $q$, contradicting strict positivity.
\end{proof}

To calculate a transported product, multiply classes of symbols as in \eqref{classP}. Individual test values need not multiply. For a Poisson coordinate $i\in S$, test the unit and its transported square against $X_i$,
\[
 \E_q[(1\diamond_P 1)X_i]=q^{w_i}\ne q^{2w_i}=(\E_q X_i)^2 .
\]

For fixed $q$ let $E_i^q$ integrate out coordinate $i$ and let $R_i^q$ substitute $u_i=q^{w_i}$. On elementary tensors,
\[
                    P E_i^q=R_i^qP .
\]
These are the integration and evaluation projections underlying the ANOVA and anchored decompositions in \cite[Theorem~2.1 and Examples~2.2--2.3]{Kuo}. For related arguments using conditional expectations see \cite[\S2]{KMM}. For Gaussian martingales, Bender and Viitasaari \cite[Definition~3.6 and Theorem~4.5]{BV} identify a shifted quasi-conditional expectation with ordinary conditional expectation under a change of measure. The coefficient step of Theorem~\ref{main} is the usual grouping of monomials with equal images under $\alpha\mapsto(\alpha_S,w_T\cdot\alpha_T)$ \cite[Lemma~4.1]{Sturmfels}. Varying $q$ and intersecting over $S$ give the common ideal \eqref{ideal}.

Section~\ref{multipliers} studies which operations survive and how they depend on the law. For recovery under a degree bound, Section~\ref{recovery} continues directly from \eqref{margin} and returns to random partitions.

\section{Differentiation and multiplication after restriction}\label{multipliers}

As in Section~\ref{kernel}, put $Q_U G=(PG)|_U$ for a nonempty parameter set $U$. Knowing $g=PG$ on $U$ leaves us free to add any $h\in I(U)$. By \eqref{classP}, the result of a calculation must be independent of that choice on $U$. For a linear operator $L$ defined on the full symbol space and a fixed observable $F$ with $f=PF$, the three tests are
\[
\begin{array}{ll}
 \text{apply }L_P                         & L I(U)\subseteq I(U),\\
 \text{multiply by }F\text{ using }\diamond_P & f I(U)\subseteq I(U),\\
 \text{multiply by }F\text{ pointwise}      & C_P(f,I(U))\subseteq I(U) .
\end{array}
\]
The second test always holds because $I(U)$ is an ideal,
\[
                h|_U=0\quad\Longrightarrow\quad (fh)|_U=0.
\]
The third test has a statistical interpretation. For square-integrable observables $F,G$ with $Q_U G=0$, adding $tG$ to $F$ leaves its retained means unchanged. The change in variance is
\[
 \Var_u(F+tG)-\Var_u F=2t\E_u[FG]+t^2\Var_u G\qquad(u\in U).
\]
This is nonnegative for every real $t$ exactly when $\E_u[FG]=0$. Requiring this for all $u\in U$ and $G\in\ker Q_U$ gives the multiplier criterion. Thus multipliers have minimum variance within their mean classes. Section~\ref{comparisonprior} examines the effect of enlarging the class of competitors.

\subsection{Differentiating after restriction}
Write $\partial_i=\partial/\partial u_i$. On the diagonal the restricted mean determines the sum of the two partial derivatives,
\[
  \frac{\dd}{\dd t}f(t,t)=(\partial_1 f+\partial_2 f)(t,t).
\]
The example $f=u_1-u_2$ shows why we cannot in general separate them. On $Z_T$ the free parameters vary independently and the others follow a common $q$. To exclude other directions we need relations vanishing on the whole union that detect a departure from just one piece.

\begin{lemma}\label{separate}
Let $k=d-r\ge2$ and $|T|=k$. Take $a\in Z_T$ such that the numbers $a_i^{1/w_i}$ outside $T$ are distinct and different from the common value on $T$. For each $i,j\in T$, $i\ne j$, there exists $f\in\II_{w,r}$ with
\[
        \nabla f(a)=\frac{e_i}{w_i a_i}-\frac{e_j}{w_j a_j},
\]
where $e_i$ is the $i$th coordinate vector.
\end{lemma}
\begin{proof}
For every $k$-set $T'\ne T$ choose $b,c\in T'$ with $a_b^{1/w_b}\ne a_c^{1/w_c}$. The product $g$ of the corresponding binomials $u_b^{w_c}-u_c^{w_b}$ is nonzero at $a$ and vanishes on each such $Z_{T'}$. The empty product is one. Multiply $g$ by $u_i^{w_j}-u_j^{w_i}$. At $a$ the gradient of this product is the stated vector times $g(a)w_iw_j a_i^{w_j}\ne0$. Divide by that constant.
\end{proof}

\par\ifdim\dimexpr\pagegoal-\pagetotal\relax<7\baselineskip\newpage\fi
\begin{proposition}[Derivatives on the retained parameters]\label{tangent}
Let $0\le r\le d-2$ and $L=\sum_i b_i(u)\partial_i$ with polynomial coefficients. The transported operator $L_P=ALP$ descends through $Q_r$ if and only if on each $Z_T$ with $|T|=d-r$,
\begin{equation}\label{tan}
           \frac{b_i(u)}{w_i u_i}=\frac{b_j(u)}{w_j u_j},
                    \qquad i,j\in T .
\end{equation}
In particular, for $L=\sum_i c_i u_i\partial_i$ with constant $c_i$, the operator $L_P$ descends precisely when $(c_i)$ is proportional to $w$.
\end{proposition}
\begin{proof}
By Lemma~\ref{descent} and Theorem~\ref{main} we need $L\II_{w,r}\subseteq\II_{w,r}$. Apply $L$ to the functions in Lemma~\ref{separate}. The points used there are dense in $Z_T$, since the free coordinates can be perturbed independently. Continuity gives \eqref{tan} everywhere on $Z_T$. Conversely, let $f\in\II_{w,r}$. On $Z_T$ its derivatives in the free coordinates vanish. By \eqref{tan} the remaining terms of $Lf$ are a multiple of the derivative along the curve. Hold the free coordinates fixed and put $u_i(q)=q^{w_i}$ for $i\in T$. Then
\[
  \sum_{i\in T}w_i u_i(q)\,\partial_i f(u(q))
     =q\frac{\dd}{\dd q}f(u(q))=0 .
\]
Thus $Lf$ vanishes on each $Z_T$. Every pair occurs in some $T$, giving the last claim.
\end{proof}

\subsection{Smooth multipliers for Laplace averages}\label{lapres}
We turn to ordinary multiplication. For the Laplace average $P_L$ of Section~\ref{lapinv}, both observables and symbols belong to the same smooth algebra $\mathcal A$. Retain its values on any nonempty $U\subseteq\R$, and write
\[
        S=\overline U,\qquad Q_UG=(P_LG)|_U,\qquad
        \KK=\{G\in\mathcal A:P_LG=0\ \text{on }S\}.
\]
Continuity gives $\KK=\ker Q_U$. Any interval disjoint from $S$ can hide a smooth symbol supported inside it. A multiplier must preserve all these cancellations.

Write $M_Fh=Fh$ and $A_L=I-\partial^2$. As in Section~\ref{creationmoments}, the commutator $[A_L,M_F]=A_LM_F-M_FA_L$ measures the effect of reversing the order of two operations. Commuting once more with $M_F$ removes derivatives of the test function and produces a square.

\par\ifdim\dimexpr\pagegoal-\pagetotal\relax<9\baselineskip\newpage\fi
\begin{theorem}[Smooth Laplace multipliers]\label{lapmult}
For every nonempty $U\subseteq\R$,
\begin{equation}\label{smooth}
        \MM(Q_U)=\{F\in\mathcal A:F'=0\ \text{on }\R\setminus\overline U\}.
\end{equation}
For such an $F$ and every $G\in\ker Q_U$ we have $P_L(FG)=F\,P_LG$ on the whole line.
\end{theorem}

\begin{proof}
Suppose $F$ is a multiplier. Choose a nonnegative smooth symbol $h$ of compact support in $S^c=\R\setminus S$. The functions $h,Fh,F^2h$ vanish on $U$. Since $P_LA_L=I$, their images under $A_L$ belong to $\KK$. Multiplication by $F$ preserves $\KK$, so
\begin{equation}\label{lapcomm}
\begin{aligned}
    {}[[A_L,M_F],M_F]h
    &= A_L(F^2h)-2F A_L(Fh)+F^2 A_Lh\\
    &=-2(F')^2h\in\KK .
\end{aligned}
\end{equation}
Fix just one $x_0\in U$. The average of $(F')^2h$ at $x_0$ is zero. Its integrand is nonnegative and the Laplace density is strictly positive everywhere. Choosing $h$ positive near any prescribed point of $S^c$ gives $F'=0$ there.

Conversely suppose $F'=0$ on $S^c$ and let $g=P_LG$ for $G\in\KK$. We have $g=0$ on $S$. The first commutator is
\[
        A_L(Fg)-F A_Lg=-2F'g'-F''g.
\]
It vanishes on the interior of $S$ because $g$ vanishes there, and on $S^c$ because $F'$ vanishes there. These two open sets have dense union. Continuity proves the identity on the boundary as well, without requiring $g'$ to vanish at isolated points of $S$. Thus $FG=A_L(Fg)$. Applying $P_L$ gives $P_L(FG)=Fg$ everywhere, and restriction gives $FG\in\KK$.
\end{proof}

The condition $G\in\ker Q_U$ matters. For $U=\R$ all factors are multipliers, yet $F(y)=G(y)=y$ gives $P_L(FG)(x)=x^2+2$ and $F(x)(P_LG)(x)=x^2$. The commutator calculation is classical \cite[\S IV, following (4.2)]{FMT}. Here we use that each of the three terms in \eqref{lapcomm} belongs to $\KK$. Bondesson \cite{Bond} relates multipliers for the full location problem to zeros of the characteristic function. The Laplace characteristic function $(1+\xi^2)^{-1}$ never vanishes.

\par\ifdim\dimexpr\pagegoal-\pagetotal\relax<8\baselineskip\newpage\fi
\begin{corollary}\label{lapgeom}
The restricted average on $\mathcal A$ is injective exactly when $U$ is dense. Equivalently,
\[
         \ker Q_U\ne\{0\}\quad\Longleftrightarrow\quad
         \overline U\ne\R.
\]
Its only smooth multipliers are constants exactly when $\operatorname{int} S=\varnothing$.
\end{corollary}
\begin{proof}
Use continuity and inversion if $S=\R$. Otherwise take $G=A_Lh$ for a nonzero smooth bump $h$ supported in $S^c$. For the second assertion the open set where $F'\ne0$ must lie in $\operatorname{int} S$, and any nonempty interior contains the support of a nonconstant smooth bump.
\end{proof}

\begin{example}[An extra average that changes no multiplier]\label{lapexample}
Let $U_0=\Q\cap[0,1]$ and $U_1=U_0\cup\{2\}$. Take a smooth bump $h$ supported in $(3/2,5/2)$ with $h(2)=1$. The extra average detects $A_Lh$ but leaves the multiplier class unchanged,
\[
 Q_{U_0}(A_Lh)=0,\qquad (Q_{U_1}(A_Lh))(2)=1,\qquad
 \MM(Q_{U_0})=\MM(Q_{U_1}).
\]
Indeed, in both cases a multiplier must be constant on each of $(-\infty,0)$ and $(1,\infty)$. The two constants may differ. For example, integrating a smooth probability density $\rho$ supported in $(0,1)$ gives a multiplier joining zero to one,
\[
 F(y)=\int_{-\infty}^y\rho(v)\,\dd v,\qquad
 F|_{(-\infty,0]}=0,\qquad F|_{[1,\infty)}=1 .
\]
\end{example}

For any two distinct closed sets we can choose a smooth bump vanishing on just one of them. Thus the kernel determines $\overline U$, while the multipliers depend only on its interior, which must contain the open set where $F'\ne0$.

\subsection{Ordinary multiplication in polynomial coordinates}
Partition $[d]$ into Gaussian and Poisson indices $\mathcal G,\mathcal P$. Take independent $Y_i$ with $Y_i\sim N(u_i,1)$ for $i\in\mathcal G$ and $Y_i\sim\Pois(u_i)$ for $i\in\mathcal P$. On polynomials set $PF(u)=\E_u F(Y)$ and $A=P^{-1}$. Retain any nonempty set
\[
          U\subseteq \R^{\mathcal G}\times(0,\infty)^{\mathcal P}.
\]
The polynomial relations among these means form the ideal
\[
 I=I(U)=\{h\in\R[u_1,\ldots,u_d]:h|_U=0\}.
\]
Then $\ker Q_U=A(I)$, and $F$ with symbol $f=PF$ belongs to $\MM_U=\MM(Q_U)$ precisely when $h\mapsto C_P(f,h)=P[F(Ah)]$ preserves $I$.

For $g=PG\in I$ the product $fg$ vanishes on $U$, but the derivatives of $g$ in the remaining terms of $C_P(f,g)$ need not vanish there. Write $\alpha!=\prod_i\alpha_i!$ and $\partial^\alpha=\prod_i\partial_i^{\alpha_i}$, with $\partial_y^\alpha$ for derivatives in $y$.

\begin{lemma}[Product formula]\label{bidiff}
Let $v(u)$ be the vector of variances, with $v_i(u)=1$ for $i\in\mathcal G$ and $v_i(u)=u_i$ for $i\in\mathcal P$. Then
\begin{equation}\label{formulaC}
     C_P(f,g)=\sum_{\alpha\in\N_0^d}
                  \frac{v(u)^\alpha}{\alpha!}
                         (\partial^\alpha f)(\partial^\alpha g).
\end{equation}
The sum is finite for polynomials.
\end{lemma}
\begin{proof}
In one coordinate, applying $A$ coefficient by coefficient to $e^{su}$ gives $e^{sy-s^2/2}$ for a Gaussian variable and $(1+s)^y$ for a Poisson count. The mean of the product at $s,t$ is $e^{(s+t)u+v(u)st}$ in both cases. The right side of \eqref{formulaC} gives the same series. Compare coefficients and use independence in different coordinates.
\end{proof}

The formula also follows by tensorising the Gaussian and Poisson covariance expansions in \cite[Theorem~5.2]{APP} and adding the product of the means. For the Poisson case see also \cite[Theorem~1.1]{LP}.

\subsection{Reduction to linear multipliers}
Since $Py_i=u_i$, taking one factor to be the symbol $u_i$ in \eqref{formulaC} gives
\[
 M_i h:=P[y_i(Ah)]=u_ih+v_i\partial_i h.
\]
Here $M_i$ acts on symbols and represents ordinary multiplication by the state coordinate $y_i$. Creation $M_P$ in Section~\ref{calculus} acts in the opposite direction, representing multiplication by the parameter on observables. The $M_i$ commute because the original multiplications do.

For $\ell_a(y)=a\cdot y$, $a\in\R^d$, we have $\sum_i a_i M_i h=(a\cdot u)h+D_a h$. If $h\in I$, the first term lies in $I$, so $\ell_a$ is a multiplier exactly when $a\in L_U$, where
\begin{equation}\label{spaceL}
 D_a=\sum_{i\in\mathcal G}a_i\partial_i+
            \sum_{i\in\mathcal P}a_i u_i\partial_i,\qquad
 L_U=\{a\in\R^d:D_aI\subseteq I\}.
\end{equation}
On the Gaussian diagonal of Section~\ref{diag}, $I$ is generated by $u_1-u_2$. Since $D_a(u_1-u_2)=a_1-a_2$, the linear multipliers are precisely the multiples of $y_1+y_2$.

Under what conditions can a polynomial estimator have minimum variance among all polynomials with the same retained means? The variance calculation at the start of this section identifies such estimators with multipliers. By lowering the degree with commutators, we show that the linear ones generate all the others.

\par\ifdim\dimexpr\pagegoal-\pagetotal\relax<7\baselineskip\newpage\fi
\begin{theorem}[Polynomial multipliers]\label{general}
For any nonempty set $U$ of admissible Gaussian and Poisson means,
\begin{equation}\label{genclass}
                  \MM_U=\R[\ell_a:a\in L_U].
\end{equation}
Equivalently, a basis of $L_U$ gives a system of linear forms in which every multiplier is a polynomial. When $L_U=\{0\}$ only constants are allowed.
\end{theorem}
\begin{proof}
Write $M=(M_1,\ldots,M_d)$. Substituting the commuting operators $M_i$ for the variables $y_i$ in $F$ gives $F(M)h=P[F(Ah)]$. Thus $F$ is a multiplier precisely when $F(M)I\subseteq I$. This holds for all polynomials in the indicated linear forms by Lemma~\ref{descent}.

Conversely, if $F(M)$ preserves $I$, so does its commutator with multiplication by $u_i$, since both compositions preserve $I$. With $e_i$ the $i$th coordinate vector, put $\Delta_i F(y)=F(y+e_i)-F(y)$. Writing $u_i$ also for multiplication by this coordinate, we obtain
\begin{equation}\label{comm}
 [F(M),u_i]=
 \begin{cases}
  (\partial_{y_i}F)(M),&i\in\mathcal G,\\
  u_i(\Delta_iF)(M),&i\in\mathcal P .
 \end{cases}
\end{equation}
Indeed $[M_i,u_i]=1$ in the Gaussian case and $M_i u_i=u_i(M_i+1)$ in the Poisson case. All other $M_j$ commute with $u_i$. For $i\in\mathcal P$, $u_i h\in I$ implies $h\in I$ since $u_i>0$ on $U$. Thus the corresponding partial derivative or forward difference takes multipliers to multipliers.

Now let $F_m$ be the highest homogeneous part of a multiplier of degree $m\ge1$. For each multi-index $\alpha$ with $|\alpha|=m-1$, apply the corresponding derivative or difference $\alpha_i$ times in coordinate $i$. The result is a multiplier of degree at most one, with linear part $\partial_y^\alpha F_m$, since a forward difference has the same leading action as a derivative. The coefficient vector of $\partial_y^\alpha F_m$ belongs to $L_U$. For $b\perp L_U$ this gives
\[
 \partial_y^\alpha(b\cdot\nabla F_m)
   =b\cdot\nabla(\partial_y^\alpha F_m)=0
           \qquad (|\alpha|=m-1).
\]
Since $b\cdot\nabla F_m$ is homogeneous of degree $m-1$, it vanishes identically. In orthogonal coordinates adapted to $L_U$, $F_m$ therefore depends only on the coordinates along $L_U$. It lies in the algebra generated by the linear multipliers. Subtract $F_m$ and induct on the degree.
\end{proof}

The restriction to positive Poisson means is material. Allow, for example, $U=\{(0,1),(1,0)\}$ for two Poisson counts, with $P$ still defined by the full polynomial family. Then $y_1y_2$ vanishes almost surely at both means and is a multiplier. No nonconstant linear form is a multiplier. Indeed $h=u_1+u_2-1$ belongs to $I$, and $D_a h$ at the two points gives $a_2$ and $a_1$.

\subsection{Translations and dilations}
Write $u=(x,z)$ in Gaussian and Poisson coordinates and let $a_{\mathcal G}$ and $a_{\mathcal P}$ be the corresponding subvectors of $a$. Following $D_a$ for time $t$ translates the Gaussian means and rescales the Poisson means. The resulting point may lie outside $U$, but for $a\in L_U$ it still satisfies every polynomial relation of $U$. Indeed, put
\[
 \phi_t(x,z)=\big(x+ta_{\mathcal G},(e^{ta_i}z_i)_{i\in\mathcal P}\big).
\]
For $(x,z)\in U$ and $h\in I$ the function $t\mapsto h(\phi_t(x,z))$ is entire. Since $D_a I\subseteq I$, all its derivatives at zero, including the value, vanish. Thus
\[
 h(\phi_t(x,z))=\sum_{j\ge0}\frac{t^j}{j!}(D_a^j h)(x,z)=0
             \qquad(t\in\R).
\]

Along this curve each $z^\beta$ acquires a factor $e^{\lambda t}$ with $\lambda=a_{\mathcal P}\cdot\beta$. Grouping terms by weight $\lambda$ separates the two motions by the independence of distinct real exponentials over $\R[t]$,
\[
 \sum_\lambda p_\lambda(t)e^{\lambda t}=0\quad(t\in\R)
 \quad\Longrightarrow\quad p_\lambda\equiv0\ \text{for every }\lambda .
\]

\par\ifdim\dimexpr\pagegoal-\pagetotal\relax<10\baselineskip\newpage\fi
\begin{corollary}\label{split}
Extend $a_{\mathcal G}$ and $a_{\mathcal P}$ by zeros in the other coordinates to obtain $a^{\mathcal G},a^{\mathcal P}\in\R^d$, so that $a=a^{\mathcal G}+a^{\mathcal P}$. Then
\[
 a\in L_U\quad\Longleftrightarrow\quad
 a^{\mathcal G}\in L_U\ \text{and}\ a^{\mathcal P}\in L_U .
\]
More explicitly, let $a\in L_U$ and write $h\in I$ as $h(x,z)=\sum_\beta h_\beta(x)z^\beta$. For each weight $\lambda$ the polynomial
\begin{equation}\label{weightsplit}
          \sum_{\beta:\,a_{\mathcal P}\cdot\beta=\lambda}
                  h_\beta(x+t a_{\mathcal G})z^\beta
\end{equation}
belongs to $I$ for every real $t$.
\end{corollary}
\begin{proof}
For $(x,z)\in U$ expand the identity $h(\phi_t(x,z))=0$ as a finite sum of $e^{\lambda t}$ times the expressions in \eqref{weightsplit}. Each coefficient polynomial in $t$ is zero. Indeed, dividing by the largest exponential shows that its polynomial coefficient tends to zero as $t\to+\infty$. That polynomial vanishes identically. Continue in decreasing order. Summing the coefficient polynomials and differentiating at zero gives $D_{a^{\mathcal G}}h\in I$. Subtraction gives the Poisson assertion. The converse follows by addition.
\end{proof}

Thus the Gaussian directions are translations preserving the polynomial identities of $U$. The Poisson directions specify weights for which every weighted component of each identity remains an identity. Extending these weights by zero on the Gaussian coordinates gives the corresponding subspace of the usual homogeneity space of an ideal \cite[\S5.8]{Jensen}. Both tests use the full ideal, including any relations coupling the two groups.

\subsection{The weighted curve}
Testing more coordinates in \eqref{data} can shrink the kernel, yet the multipliers stay the same until full recovery. Indeed, Theorem~\ref{main} gives $\ker Q_r=\ker Q_U$ with $U=\bigcup_{|T|=d-r}Z_T$, so Lemma~\ref{descent} gives the same multipliers for $Q_r$ and $Q_U$.

\par\ifdim\dimexpr\pagegoal-\pagetotal\relax<8\baselineskip\newpage\fi
\begin{corollary}[Multipliers for mixed averages]\label{mult}
Suppose each coordinate is Gaussian or Poisson. For $0\le r\le d-2$,
\begin{equation}\label{class}
 \MM(Q_r)=
 \begin{cases}
 \R[\sum_i w_i y_i],&\text{all coordinates Poisson},\\
 \R[\sum_i y_i],&\text{all coordinates Gaussian and all weights equal},\\
 \R,&\text{otherwise}.
 \end{cases}
\end{equation}
For $r\ge d-1$ every polynomial is a multiplier.
\end{corollary}
\begin{proof}
If $r\le d-2$, each pair of indices lies in some $T$. By Proposition~\ref{tangent}, $a$ belongs to $L_U$ precisely when the following expression is independent of $i$ for each $0<q<1$.
\[
 \frac{a_i v_i(q^{w_i})}{w_i q^{w_i}}
   =
 \begin{cases}
 a_i/(w_i q^{w_i}),&i\in\mathcal G,\\
 a_i/w_i,&i\in\mathcal P.
 \end{cases}
\]
Here $v_i$ is viewed as a function of its own coordinate. This gives the line spanned by $w$ for Poisson coordinates and by $(1,\ldots,1)$ for equal-weight Gaussian coordinates. A mixed pair or two Gaussian coordinates of unequal weight force the common value to vanish identically. Theorem~\ref{general} now gives \eqref{class}. For $r\ge d-1$ apply Corollary~\ref{transportdesc}.
\end{proof}

\begin{remark}\label{diff}
Formula \eqref{class} describes observables for $0\le r\le d-2$. For unequal Poisson weights the symbols of the multipliers need not be polynomials in the weighted sum of means $f(u)=\sum_i w_i u_i$. For example,
\[
       P\left[\left(\sum_i w_i y_i\right)^2\right]
                          =f(u)^2+\sum_i w_i^2u_i .
\]
If $A(f^2)$ were a multiplier, subtracting it from $(\sum_i w_i y_i)^2$ would give a linear multiplier with coefficients $(w_i^2)$. For unequal positive weights these coefficients cannot be proportional to $w$. Thus one must apply the classification to the observable itself. The same multipliers work for every $r$ before full recovery, even as the kernels shrink.
\end{remark}

\begin{example}\label{modelcontrast}
With weights $(1,2)$ the symbol $h=u_2-u_1^2$ vanishes on the curve $(q,q^2)$. Let $F$ be the observable with symbol $h$ in each model. It is $y_2-y_1(y_1-1)$ for Poisson counts and $y_2-y_1^2+1$ for Gaussian variables. Multiplication by $y_1+2y_2$ adds a derivative term to the ordinary symbol product $(u_1+2u_2)h$. For Poisson counts the extra term is $(u_1\partial_1+2u_2\partial_2)h=2h$. For Gaussian variables it is $(\partial_1+2\partial_2)h=2-2u_1$. Thus multiplication preserves zero mean along the curve only in the Poisson model,
\[
 P[(y_1+2y_2)F](q,q^2)=
 \begin{cases}
  0 & \text{for Poisson counts},\\
  2-2q & \text{for Gaussian variables}.
 \end{cases}
\]
\end{example}

Appendix~\ref{localproof} gives a proof of linear generation that extends to gamma and negative binomial coordinates.

\subsection{Enlargement by one exponential}\label{twoalgebras}
In Example~\ref{twoaverages} the family varied. Now fix independent $X\sim N(u,1)$ and $Y\sim\Pois(v)$ and enlarge the class of observables $F(x,y)$. Put $PF(u,v)=\E_{u,v}F(X,Y)$ and retain
\[
                QF(t)=PF(t,e^t),\qquad \E_t=\E_{t,e^t},\qquad t\in\R .
\]
For polynomials $QF$ determines $F$ and hence $Q(xF)$. Indeed, if $PF(u,v)=\sum_j p_j(u)v^j$ vanishes on the curve, then $\sum_j p_j(t)e^{jt}=0$. By Section~\ref{beyond} every $p_j$ vanishes, so $F=0$ by invertibility of $P$. As every polynomial in $t,e^t$ arises by restriction, $Q$ is an averaging bijection onto $\R[t,e^t]$ in Definition~\ref{def}, with $Q^{-1}(e^t)=y$.

Now admit the single function $E_1(x)=e^{x-1/2}$ and close the algebra under sums and products. By \eqref{exptilt},
\[
  \E_t Y=\E_t E_1(X)=e^t,\qquad
  \E_t[XY]=t e^t,\qquad \E_t[XE_1(X)]=(t+1)e^t.
\]
Thus multiplication by $x$ can now detect a difference that the restricted means miss,
\[
 Q(y-E_1(x))(t)=0,\qquad Q\big(x(y-E_1(x))\big)(t)=-e^t .
\]
Consider $\mathcal B_1=\R[x,y,E_1(x)]$ and $\mathcal B=\mathcal E_x[y]$, allowing all real exponents in $x$ in the latter. For $\mathcal B_1$ the range of $Q$ is still $\R[t,e^t]$ by \eqref{exptilt} and the Poisson moment polynomials, since the polynomial observables already fill it. Yet $e^t$ now determines only the class $[y]=[E_1]$ modulo $\ker Q$. Both enlargements yield the same multipliers.

\par\ifdim\dimexpr\pagegoal-\pagetotal\relax<9\baselineskip\newpage\fi
\begin{proposition}[Adjoining a single exponential]
For the restricted average $Q$ on the curve $(t,e^t)$,
\begin{equation}\label{tworings}
 \MM\big(Q|_{\R[x,y]}\big)=\R[x,y],\qquad
 \MM\big(Q|_{\mathcal B_1}\big)=\MM\big(Q|_{\mathcal B}\big)=\R[x+y].
\end{equation}
\end{proposition}
\begin{proof}
The polynomial case follows from the injectivity proved above. Write $\mathcal C$ for either enlarged algebra. For independent means $u,v$ the Gaussian calculation in Section~\ref{beyond} and the Poisson factorial moments give bijections
\[
 P:\mathcal B_1\longrightarrow\R[u,v,e^u],\qquad
 P:\mathcal B\longrightarrow\mathcal E_u[v].
\]
Indeed the Gaussian calculation preserves each exponent, so it applies also to the nonnegative integer exponents alone. In either symbol algebra the polynomials in $v$ that vanish on the curve form the ideal generated by $v-e^u$. Division by this monic polynomial leaves the remainder obtained by setting $v=e^u$.

To recover the kernel on observables, take $H\in\mathcal C$ and set
\[
   G_H(x,y)=yH(x,y-1)-E_1(x)H(x-1,y),
\]
where the first term is zero at $y=0$. A shift of the Poisson summation index in the first term and \eqref{exptilt} in the second give
\[
              PG_H(u,v)=(v-e^u)PH(u,v).
\]
By bijectivity and the ideal calculation, $\ker(Q|_{\mathcal C})$ consists precisely of the $G_H$. In particular $G_1(x,y)=y-E_1(x)$ is the ambiguity above.

With a factor $F\in\mathcal C$ present, the same two shifts give
\[
 \E_t[FG_H]=e^t\,\E_t\!\left[
    \big(F(X,Y+1)-F(X+1,Y)\big)H(X,Y)\right].
\]
If $F$ is a multiplier, the left side vanishes for all $H$. The difference in parentheses belongs to $\mathcal C$, so we may take it for $H$. Its mean square vanishes. By continuity in $x$ and full support, this is equivalent to
\[
                  F(x,n+1)=F(x+1,n)\qquad(x\in\R,\ n\in\N_0).
\]
Iteration gives $F(x,n)=F(x+n,0)$. Now $p(y)=F(0,y)$ is a polynomial and $F(n,0)=p(n)$ for every $n\in\N_0$. Uniqueness on $\N_0$ from Section~\ref{beyond} gives $F(x,0)=p(x)$ for every real $x$. Hence $F(x,n)=p(x+n)$ for all $n\in\N_0$. For each fixed $x$ the two polynomials in $y$ therefore agree identically. Conversely every such polynomial satisfies the shift identity, proving \eqref{tworings}.
\end{proof}

In the shift identity, adding one to the count has the same effect on the multiplier as adding one to the Gaussian coordinate. This explains the appearance of the sum.

\subsection{Comparison with minimum variance estimation}\label{comparisonprior}
By the variance expansion at the start of Section~\ref{multipliers}, the multipliers of Theorem~\ref{general} are exactly the polynomial estimators satisfying
\begin{equation}\label{variance}
 \Var_u(F+tG)\ge\Var_u F
     \qquad(u\in U,\ G\in\ker Q_U,\ t\in\R).
\end{equation}
Equivalently, $\E_u[FG]=0$ for all these $u,G$. The orthogonality criterion for all square-integrable competitors is classical \cite[Lemma~1]{KPD}. For dependence of likelihood columns on a finite sample space see \cite{KMstructure} and Pinelis \cite[Theorem~1]{Pinelis}.

\smallskip\noindent\emph{Directions in natural parameters.}
A cylindrical direction of a set is a direction along which the whole line through every point remains in the set.
Kagan and Palamodov \cite[\S4, Theorem~2]{KP} relate compatible constant-coefficient operators to the cylindrical directions of an algebraic set of natural parameters. Their examples include a power curve \cite[(11)--(12)]{KP}. Their second paper \cite{KPD} treats more general estimators under density hypotheses. Unni \cite[Theorem~2.10 and Remark~2.12]{Unni} records the necessity argument for arbitrary sets of canonical parameters in that setting. See also Kagan and Malinovsky \cite[\S5, Lemma~2]{KM}.

The connection can be seen directly. Put $\theta_i=u_i$ for $i\in\mathcal G$ and $\theta_i=\log u_i$ for $i\in\mathcal P$ and write
\[
 \psi(\theta)=\tfrac12\sum_{i\in\mathcal G}\theta_i^2+
                        \sum_{i\in\mathcal P}e^{\theta_i}.
\]
Write $u(\theta)$ for the resulting mean vector. In these coordinates $M_i$ acts as $e^{-\psi}\partial_{\theta_i}e^\psi$. Thus, writing $F(\partial_\theta)$ for the operator obtained by replacing each $y_i$ in $F$ by $\partial_{\theta_i}$, we have
\[
  (F(M)h)(u(\theta))=e^{-\psi(\theta)}F(\partial_\theta)
                       \big(e^{\psi(\theta)}h(u(\theta))\big).
\]
The Gaussian part of \eqref{spaceL} is the translation condition. For Poisson laws the power curve becomes part of a straight line in log means. Now take a Gaussian coordinate $i$ and a Poisson coordinate $j$ on the weighted curve. Eliminating $q$ from the two means gives
\[
 u_i=q^{w_i},\qquad u_j=q^{w_j}
 \qquad\Longrightarrow\qquad
 \theta_i=\exp(w_i\theta_j/w_j).
\]
The argument of Corollary~\ref{split} shows that this graph satisfies no nonzero polynomial identity in its two natural coordinates.

\smallskip\noindent\emph{The class of competitors.}
Return to the different curve of means $(t,e^t)$ in Section~\ref{twoalgebras}. In natural parameters this is the diagonal $(t,t)$, and $X+Y$ in \eqref{tworings} multiplies $t$ in the log likelihood. In mean coordinates $I(U)=0$, so $X$ satisfies \eqref{variance} against polynomial competitors. The square-integrable adjustment $G_1=Y-e^{X-1/2}$ from Section~\ref{twoalgebras} satisfies
\[
          \E_t G_1=0,\qquad \E_t[XG_1]=-e^t .
\]
Thus $X+cG_1$ has the same mean as $X$ for every real $c$, with
\[
 \Var_t(X+cG_1)-\Var_t X=-2ce^t+c^2\Var_t G_1 .
\]
For each fixed $t$ this difference is negative for all sufficiently small $c>0$. Hence $X$ fails \eqref{variance} in the larger class of square-integrable estimators.

Let $X_U$ consist of the admissible means satisfying all polynomial relations in $I(U)$. To extend \eqref{variance} to all square-integrable competitors, it suffices that $U$ contain a neighbourhood of each of its points relative to $X_U$.

\par\ifdim\dimexpr\pagegoal-\pagetotal\relax<6\baselineskip\newpage\fi
\begin{proposition}\label{tilt}
If $U$ is relatively open in $X_U$, the polynomial multipliers of Theorem~\ref{general} are precisely the polynomials satisfying \eqref{variance} against every measurable $G$ with $\E_uG=0$ and $\E_uG^2<\infty$ for every $u\in U$.
\end{proposition}
\begin{proof}
The larger class includes the polynomial competitors. Conversely let $a\in L_U$ and $u=(x,z)\in U$. The flow
\[
 u(s)=(x+sa_{\mathcal G},(e^{sa_i}z_i)_{i\in\mathcal P})
\]
stays in $X_U$ by the Taylor expansion of $h(u(s))$ for $h\in I(U)$ preceding Corollary~\ref{split}. Relative openness gives $u(s)\in U$ for $s$ near zero. Exponential tilting yields
\[
 \E_u[G(Y)e^{s a\cdot Y}]=\E_u[e^{s a\cdot Y}]\E_{u(s)}[G(Y)]=0 .
\]
Cauchy--Schwarz and exponential moments justify differentiation of every order at zero. Hence $\E_u[G(Y)(a\cdot Y)^j]=0$ for every $j\ge0$. For $j\ge1$ replace $a$ by $\sum_{k=1}^j t_k a_k$ with $a_k\in L_U$. Taking the coefficient of $t_1\cdots t_j$ and dividing by $j!$ gives
\[
 \E_u\!\left[G(Y)\prod_{k=1}^j(a_k\cdot Y)\right]=0
           \qquad(a_1,\ldots,a_j\in L_U).
\]
Theorem~\ref{general} completes the proof.
\end{proof}

\smallskip\noindent\emph{Scope of the classification.}
Theorem~\ref{general} tests the polynomial relations among the means. It allows arbitrary sets of means and products of continuous and discrete laws. The example in \eqref{tworings} shows why the restriction to polynomial competitors matters.

Two of the algebraic steps are familiar. Singh \cite[Proposition~2.10]{Singh} and Holm \cite[Lemma~3.1 in the research report]{Holm} use commutators with coordinates to test preservation of an ideal. Here \eqref{comm} identifies those commutators with the appropriate lowerings on observables. Linear generation after this step also follows from a general result. Indeed $\partial_{y_i}=\log(1+\Delta_i)$ terminates on polynomials. Closure under all derivatives means that every coefficient of $F(y+z)$ in powers of $z$ belongs to $\MM_U$, by Taylor expansion. Equivalently $F(y+z)\in\MM_U\otimes\R[z]$. After complexification this is the coideal property in the enveloping algebra of an abelian Lie algebra. Letzter \cite[Theorem~4.1]{Letzter} gives generation by the linear members, and taking real parts returns the real assertion. The direct proof of Theorem~\ref{general} uses only polynomials.

\section{Recovery from joint tests and integer partitions}\label{recovery}

Ordinary multiplication distinguishes the Gaussian and Poisson models in Example~\ref{modelcontrast}. Yet Theorem~\ref{main} gives the same recovery criterion in both. More tests can shrink the kernel without changing the multipliers (Corollary~\ref{mult}). We now ask when the class in \eqref{classP} contains just one observable under a degree bound.

Section~\ref{probability} counted individual covariances. Here we count how many coordinates to test \emph{together} in \eqref{data}. A partition of $n$ is an unordered collection of positive integers with sum $n$, allowing repetitions. For geometric counts with $w_i=i$ and $d\ge n$, assigning probabilities to the monomials of weight $n$ gives the partition experiment of Section~\ref{intro}. Tests of order $r$ reveal the joint distributions of the multiplicities of any $r$ part sizes. We start with $r=1$.

\begin{example}[Two laws on partitions of seven]\label{seven}
Write $\alpha_i$ for the number of parts of size $i$. Consider the laws $\Prob_1,\Prob_2$ on partitions of seven, uniform on the respective pairs
\[
       \{(4,3),(2,2,1,1,1)\}
       \qquad\text{and}\qquad
       \{(3,2,2),(4,1,1,1)\}.
\]
Under either law the multiplicity of $1$ is zero or three with equal probabilities. The corresponding alternatives are zero or two for $2$, and zero or one for each of $3$ and $4$. All larger sizes are absent. The individual multiplicities have the same distributions, but the probability of seeing both a $3$ and a $4$ differs,
\[
 \begin{aligned}
 \Prob_1(\alpha_i=a)&=\Prob_2(\alpha_i=a)
      &&(i\ge1,\ a\in\N_0),\\
 \Prob_1(\alpha_3=\alpha_4=1)&=\tfrac12,
      &&\Prob_2(\alpha_3=\alpha_4=1)=0 .
 \end{aligned}
\]

As in \eqref{tensor}, encode the multiplicity vector $\alpha$ by $u^\alpha=\prod_i u_i^{\alpha_i}$. Adding the two monomials in the first pair and subtracting those in the second gives
\[
 u_3u_4+u_1^3u_2^2-u_3u_2^2-u_1^3u_4
        =(u_1^3-u_3)(u_2^2-u_4).
\]
Each factor records an exchange of parts of the same total weight. Along $u_i=q^i$ both factors vanish. Even if we let any one parameter vary freely, one factor still vanishes. By Theorem~\ref{main}, no mixed average using a single coordinate detects the observable with this symbol. For independent geometric counts that observable is
\[
 (\one_{\{X_1\ge3\}}-\one_{\{X_3\ge1\}})
 (\one_{\{X_2\ge2\}}-\one_{\{X_4\ge1\}}).
\]
For independent Gaussian coordinates of variance one it is
\[
        (H_3(X_1)-X_3)(H_2(X_2)-X_4).
\]
For independent Poisson counts it is
\[
 \big(X_1(X_1-1)(X_1-2)-X_3\big)
 \big(X_2(X_2-1)-X_4\big).
\]
In all three models, tests on a set of coordinates can detect the observable precisely when the set meets both $\{1,3\}$ and $\{2,4\}$. Indeed, this is exactly when the polynomial survives after freeing those parameters.
\end{example}

\subsection{The first undetected degree}\label{deg}
Return to $d$ coordinates and arbitrary positive integer weights $w_i$. Measure the degree of $F$ by $\deg_w(PF)$ as in Section~\ref{selectedcoords}. For $0\le r\le d-2$ the first undetected degree is
\[
 \delta(w,r)=\min\{\deg_w f:0\ne f\in\II_{w,r}\}.
\]
The minimum exists by Corollary~\ref{transportdesc}. A weighted homogeneous symbol attains it, since \eqref{margin} tests each weight separately. Two observables give the same data precisely when their difference belongs to the kernel. Thus $Q_r$ determines every observable of weighted degree at most $N$ if and only if $N<\delta(w,r)$.

\subsubsection*{Equal weights}
Set $k=d-r$ and $b=k-1$. When every $w_i=1$, the $k$ parameters tied to $q$ are equal. The ideal \eqref{ideal} consists of the polynomials vanishing wherever some $k$ coordinates agree in $(0,1)^d$. Vanishing on the positive part is equivalent to polynomial vanishing on each full diagonal. The theorem of Li and Li \cite{Li}, in the form stated in \cite[Theorem~1.1]{Sidman}, describes the whole ideal by products of Vandermonde polynomials. We give a direct proof of the degree we need.

\par\ifdim\dimexpr\pagegoal-\pagetotal\relax<8\baselineskip\newpage\fi
\begin{proposition}\label{equal}
If $d=ab+s$ with $0\le s<b$, then
\begin{equation}\label{D}
 \delta((1,\ldots,1),r)
   =D(d,k):=\sum_{j\ge1}(d-jb)_+
   =(b-s)\binom a2+s\binom{a+1}2 ,
\end{equation}
where $x_+=\max(x,0)$.
\end{proposition}
\begin{proof}
Divide the indices into $b$ blocks whose sizes differ by at most one. In each block take the product of the differences $u_i-u_j$ over its pairs $i<j$. The product of these Vandermonde polynomials vanishes whenever $k$ coordinates agree, since two of them belong to one block. Its degree is the right side of \eqref{D}, equal to the sum by elementary summation.

For the lower bound put $D(d,k)=0$ if $d<k$. Use induction on $d+k$ for $k\ge2$. Let $f$ be a nonzero polynomial vanishing whenever $k$ coordinates agree, $d\ge k$. If it also vanishes whenever $k-1$ coordinates agree, then $k>2$ and induction gives the stronger bound $D(d,k-1)\ge D(d,k)$. Otherwise specialise $b$ coordinates to a common variable $t$ so that the resulting polynomial is nonzero. For $k=2$ this just renames one variable.

Renumber the coordinates so that the first $b$ are equal to $t$. Setting any further $u_i=t$ gives zero. Hence the product of the $d-b$ distinct factors $u_i-t$ divides the specialised polynomial,
\[
 f(\underbrace{t,\ldots,t}_{b},u_{b+1},\ldots,u_d)
   =\left(\prod_{i>b}(u_i-t)\right)g(t,u_{b+1},\ldots,u_d).
\]
On any diagonal of $k$ remaining coordinates that product is a nonzero polynomial, so the quotient still vanishes there. Any nonzero coefficient of the quotient in $t$ therefore has degree at least $D(d-b,k)$ in the remaining variables. Specialisation did not increase total degree. The result follows from $D(d,k)=d-b+D(d-b,k)$.
\end{proof}

\subsubsection*{Unequal weights}
For $i<j$ raise $u_i$ and $u_j$ to the smallest positive powers that agree along the curve. Their common exponent in $q$ is $\LC(w_i,w_j)$, the least common multiple of the weights. With $g_{ij}=\gcd(w_i,w_j)$ the resulting difference is
\[
      p_{ij}=u_i^{w_j/g_{ij}}-u_j^{w_i/g_{ij}}.
\]
A block of equal roots $u_i^{1/w_i}$ makes all the corresponding $p_{ij}$ vanish.

\par\ifdim\dimexpr\pagegoal-\pagetotal\relax<10\baselineskip\newpage\fi
\begin{theorem}\label{weights}
For arbitrary positive integer weights,
\begin{equation}\label{weightedbound}
 D(d,k)\ \le\ \delta(w,r)\ \le\
       \min_{\mathcal B}\sum_{B\in\mathcal B}
                       \sum_{\substack{i<j\\i,j\in B}} \LC(w_i,w_j),
\end{equation}
where $\mathcal B$ ranges over the partitions of $[d]$ into $k-1$ nonempty blocks. When $r=d-2$, the ideal $\II_{w,r}$ consists of all multiples of $\prod_{i<j}p_{ij}$ and the upper bound is exact.
\end{theorem}
\begin{proof}
The substitution $u_i=z_i^{w_i}$ is injective on polynomials and takes weighted degree to ordinary degree. It carries the ideal into the equal-weight ideal, proving the lower bound. For the upper bound use the product of the $p_{ij}$ within the blocks, as in Proposition~\ref{equal}. Each factor has weight $\LC(w_i,w_j)$.

For $k=2$ fix a pair $i<j$. The substitution $u_i=q^{w_i},u_j=q^{w_j}$ with all other variables free has kernel $(p_{ij})$. To see this divide by $p_{ij}$ in $u_i$. In the remainder, different powers $u_i^a$, $0\le a<w_j/g_{ij}$, give distinct residues $aw_i$ modulo $w_j$. No cancellation between them is possible after substitution. The coefficients in $u_j$ must then all vanish. This also shows that $(p_{ij})$ is prime, since the target polynomial ring is an integral domain. Distinct unordered pairs give nonassociate prime factors. Their simultaneous divisibility is equivalent to divisibility by their product.
\end{proof}

The case $k=2$ is also a direct application of the theorem on zero line sums of Hajdu and Tijdeman \cite[Theorem~3.1]{HT}. On a fixed weighted level, fixing the other $d-2$ coordinates leaves a lattice line in the primitive direction $(w_j e_i-w_i e_j)/g_{ij}$. Their switching polynomial is, up to sign, the product of the $p_{ij}$. Every variable has minimum exponent zero in this product. Any translation keeping the support in the nonnegative orthant must therefore use a nonnegative vector. Thus when $r=d-2$ the least weight of a nonzero symbol undetected by all tests of order $r$ is
\[
                 \delta(w,d-2)=\sum_{i<j}\LC(w_i,w_j).
\]
For $k=|T|>2$, fixing the coordinates outside $T$ leaves $k-1$ real directions along a level of the weight,
\[
         \dim\left\{v\in\R^T:\sum_{i\in T} w_i v_i=0\right\}=k-1 .
\]
The fibre of nonnegative integer solutions is finite and can consist of a single point.

For $r=1$ and three unit weights, the first obstruction is the Vandermonde of degree three. With weights $(1,2,3)$ it becomes, up to a constant,
\[
       (u_1^2-u_2)(u_1^3-u_3)(u_2^3-u_3^2).
\]
Hence $\delta((1,2,3),1)=2+3+6=11$. With a fourth size, the disjoint pairs in Example~\ref{seven} give an undetected symbol of weight seven,
\[
 (u_1^3-u_3)(u_2^2-u_4),\qquad \delta((1,2,3,4),1)\le7.
\]
Proposition~\ref{growth} proves the matching lower bound even when all part sizes are allowed.

\subsection{Two uses of the same marginal matrix}\label{part}
For the independent geometric counts of Section~\ref{selectedcoords} let $\chi_\alpha$ indicate that $X_i\ge\alpha_i$ for all $i$. On the span of these indicators, $P$ and $\diamond_P$ are finite-variable versions of van Ittersum's $u$-bracket and induced product \cite[\S3.2]{Ittersum}. We have
\begin{equation}\label{bracket}
 P\chi_\alpha=u^\alpha,\qquad
 \chi_\alpha\diamond_P \chi_\beta=\chi_{\alpha+\beta},\qquad
 \chi_\alpha \chi_\beta=\chi_{\max(\alpha,\beta)},
\end{equation}
with maximum taken coordinate by coordinate. Now take $w_i=i$ and $u_i=q^i$ for $1\le i\le d$. A vector $\alpha$ of weight $n$ represents a partition of $n$ into parts of size at most $d$. Since
\[
 \Prob_q(X=\alpha)=q^{\sum_i i\alpha_i}\prod_{i=1}^d(1-q^i),
\]
the conditional distribution given $\sum_i iX_i=n$ is uniform on these partitions. This is the finite version of the conditioning device for partitions \cite{Fristedt}. For the algebra of functions on partitions and its $q$-bracket see also \cite{BVI}.

In contrast, the independent partition in Section~\ref{selectedcoords} has an arbitrary law. One matrix gives all its marginal distributions.

Return to arbitrary weights $w_i$ and put $u_i=q^{w_i}$. Let $\Lambda_{w,n}=\{\alpha\in\N_0^d:w\cdot\alpha=n\}$. Give $M_{w,n,r}$ a column for each $\alpha\in\Lambda_{w,n}$ and a row for each set $S$ of $r$ coordinates and attainable assignment $\beta$ on $S$. Its entries are
\begin{equation}\label{matrix}
     (M_{w,n,r})_{(S,\beta),\alpha}=\one_{\{\alpha_S=\beta\}} .
\end{equation}
Summing over any of the assigned multiplicities gives a row for a smaller set of coordinates. This is the usual marginal matrix of a hierarchical model restricted to columns of fixed weight \cite[\S4]{Santos}, \cite[(3) and (5)]{Kahle}. For a random vector $M$ with probabilities $p_\alpha=\Prob(M=\alpha)$ on $\Lambda_{w,n}$, each row sums the masses with the specified multiplicities,
\[
 (M_{w,n,r}p)_{S,\beta}
    =\sum_{\substack{\alpha\in\Lambda_{w,n}\\\alpha_S=\beta}}p_\alpha
    =\Prob(M_S=\beta).
\]
Replacing $p_\alpha$ by the symbol coefficients $c_\alpha$ gives the sums in \eqref{margin}.

In Section~\ref{selectedcoords}, $c_\alpha=p_\alpha$ and $F$ is the probability of success given the counts. A nonzero signed relation among the columns describes a change of coefficients invisible to all tests. It also produces two distinct probability laws.

\par\ifdim\dimexpr\pagegoal-\pagetotal\relax<13\baselineskip\newpage\fi
\begin{proposition}\label{laws}
For $0\le r\le d$ and any nonempty $\Lambda_{w,n}$ the following are equivalent.
\begin{enumerate}
\item There is a nonzero weighted homogeneous polynomial of weight $n$ in $\II_{w,r}$.
\item There are two different probability laws on $\Lambda_{w,n}$ agreeing on every marginal involving at most $r$ coordinates.
\end{enumerate}
For geometric counts the same matrices also test the \emph{values} of an observable $F$ in the span of the $\chi_\alpha$ across all weights. We have $Q_rF=0$ if and only if
\[
 M_{w,n,r}\big(F(\alpha)\big)_{\alpha\in\Lambda_{w,n}}=0
       \quad\text{for every }n\text{ with }\Lambda_{w,n}\ne\varnothing .
\]
\end{proposition}
\begin{proof}
By \eqref{margin}, the first condition means $M_{w,n,r}c=0$ for a nonzero coefficient vector $c$. Summing the equations for a fixed $S$ over its assignments gives $\sum_\alpha c_\alpha=0$. Write $c=c^+-c^-$ with $c^\pm_\alpha=\max(\pm c_\alpha,0)$. The two arrays have the same marginals through order $r$ and the same strictly positive total mass. Dividing each by this mass gives two distinct laws with equal marginals. Conversely, the difference of any two such laws gives a nonzero $c$ in the kernel.

For the last claim, the indicator of $X_S=\beta$ is an allowed test since $\one_{\{X_i=a\}}=\one_{\{X_i\ge a\}}-\one_{\{X_i\ge a+1\}}$. We obtain
\[
 \frac{\E_q[F(X)\one_{\{X_S=\beta\}}]}{\prod_i(1-q^{w_i})}
    =\sum_{n\ge0}q^n
       \sum_{\substack{\alpha\in\Lambda_{w,n}\\\alpha_S=\beta}}F(\alpha).
\]
The series converges absolutely for $|q|<1$ since $F$ is bounded. Uniqueness of coefficients proves necessity. Conversely, at each weight multiply the marginal sums by the test values $G(\beta)$ and sum over $\beta$. Summing over $n$ then gives $\E_q[F(X)G(X_S)]=0$ for every test in \eqref{data}.
\end{proof}

The coefficients $c_\alpha$ in \eqref{tensor} and the values $F(\alpha)$ are different arrays. For instance, if $f(u)=u^\gamma$, the first array is supported at $\gamma$, while $F(\alpha)=\one_{\{\alpha\ge\gamma\}}$ on the entire coordinatewise upper set.

\subsection{How many part sizes must we observe together?}\label{sizes}
Write $\mathcal P_n$ for the set of all partitions of $n$, including the empty partition for $n=0$. Let $M_i$ be the multiplicity of size $i$. At order $r$ the data consist of the joint distributions of $(M_i)_{i\in S}$ for every set $S$ of at most $r$ sizes. Since $M_i=0$ for $i>n$, we can use the matrix \eqref{matrix} with $w_i=i$ and $d\ge\max\{1,n,r\}$.

Let $\nu_r$ be the first weight at which two distinct laws agree on all data of order $r$. The construction below proves existence. If two distinct laws have the same data, appending $k$ ones preserves this ambiguity at the higher weight. Indeed the map is injective and shifts only the first multiplicity,
\[
   (M_1,M_2,\ldots)\longmapsto(M_1+k,M_2,\ldots).
\]
Thus the data determine every law on $\mathcal P_n$ precisely when $n<\nu_r$.

\par\ifdim\dimexpr\pagegoal-\pagetotal\relax<8\baselineskip\newpage\fi
\begin{proposition}[Recovery from multiplicities]\label{growth}
We have $\nu_0=2$, $\nu_1=7$ and, for every $r\ge0$,
\[
             \frac{(r+1)(r+4)}{2}\le \nu_r\le 2(r+1)^2 .
\]
Consequently the smallest $r$ that guarantees recovery of every law on $\mathcal P_n$ is of order $\sqrt n$ as $n\to\infty$.
\end{proposition}
\begin{proof}
At order zero we know only the total mass. The first weight with two partitions is two.

\smallskip
\noindent\emph{One size at a time.}
At weight six each of the events
\[
        M_6=1,\quad M_5=1,\quad M_3=2,\quad M_2=3,\quad M_2=2
\]
identifies a single partition, respectively
\[
       (6),\quad (5,1),\quad (3,3),\quad (2,2,2),\quad (2,2,1,1).
\]
Subtract the contributions of these five partitions from the distribution of $M_1$. Write $p(\lambda)$ for the mass of a partition listed by its parts. For example, the partitions with no ones give
\[
 p(4,2)=\Prob(M_1=0)-p(6)-p(3,3)-p(2,2,2).
\]
The six partitions outside the original list have distinct numbers of ones, namely $0,1,2,3,4,6$. Thus the same subtraction recovers every mass at weight six.

Appending $6-n$ ones gives uniqueness also at every $n<6$. Example~\ref{seven} therefore gives $\nu_1=7$.

\smallskip
\noindent\emph{An undetected symbol.}
For each odd $j$ from $1$ to $2r+1$, choose between two parts of size $j$ and one part of size $2j$. The pairs of sizes are disjoint, so the choices give distinct monomials in
\[
           \prod_{\ell=1}^{r+1}
             \big(u_{2\ell-1}^2-u_{4\ell-2}\big),
\]
all of weight $2\sum_{\ell=1}^{r+1}(2\ell-1)=2(r+1)^2$. Freeing any $r$ parameters leaves at least one pair on the curve $u_i=q^i$, so the corresponding factor vanishes. Proposition~\ref{laws} gives the upper bound.

\smallskip
\noindent\emph{Fixing one multiplicity.}
Let $r\ge1$ and take the nonzero difference $c$ of two laws with the same data of order $r$ at weight $n=\nu_r$. At least $r+2$ sizes occur among the partitions in the support of $c$. Otherwise the counts of at most $r$ sizes and the total weight would determine every remaining count on that support, forcing $c=0$.

Let $i$ be the largest size that occurs, so $i\ge r+2$. Fix a positive value $a$ of $M_i$ attained on the support. Restrict $c$ to this slice and delete the $a$ parts of size $i$ from each partition. With $e_i$ the $i$th unit vector, the resulting signed array on $\mathcal P_{n-ia}$ is
\[
 c'_\gamma=
 \begin{cases}
   c_{\gamma+ae_i},&\gamma_i=0,\\
   0,&\gamma_i\ne0 .
 \end{cases}
\]
It is nonzero because deletion is injective on this slice. A test on at most $r-1$ remaining sizes can be combined with $M_i=a$ in the original array. Thus, for $i\notin S$ and $|S|\le r-1$,
\[
 \sum_{\gamma_S=\beta}c'_\gamma
     =\sum_{\substack{\alpha_i=a\\\alpha_S=\beta}}c_\alpha=0 .
\]
Since the new count of size $i$ is zero, any test including $i$ either gives zero directly or reduces to one of these sums. Normalising the positive and negative parts as in Proposition~\ref{laws} gives
\[
             \nu_{r-1}\le n-ia,\qquad
             \nu_r\ge\nu_{r-1}+r+2 .
\]
Summing from $\nu_0=2$ proves the lower bound. The two bounds and the criterion $n<\nu_r$ give the asserted growth.
\end{proof}

\noindent\emph{Returning to the calculus.}
Take $w_i=i$ and $d\ge\max\{1,n,r\}$. The threshold for recovering a partition law also governs recovery of observables. By Theorem~\ref{main},
\[
 Q_r\text{ is injective on }\{F:\deg_w(PF)\le n\}
              \quad\Longleftrightarrow\quad n<\nu_r .
\]
Indeed, \eqref{margin} separates the weights, and Proposition~\ref{laws} converts a nonzero kernel at any one weight into two indistinguishable laws there. Thus the same recovery criterion holds for Gaussian shifts, Poisson counts and geometric counts. Example~\ref{seven} exhibits the three observables at the first failure for $r=1$. Online Resource~1 checks the examples at weights six and seven.

\section{Conclusions and further questions}\label{end}

The three representatives of $x^2$ in the introduction agree in mean. Their laws differ. The six questions in Section~\ref{intro} ask how far this agreement takes us.

\begin{enumerate}
\item \emph{Construction.} When every symbol has a unique representative, we can work on the symbols and return to observables. For $N\sim\Pois(m)$ and $Y=N-m$, translating $Y$ gives the square $Y^2-m$. Varying the intensity gives $Y^2-N$ (Section~\ref{poissonintro}).

\item \emph{Transport.} Matching symbols carries each specified operation together with its domain. For a unary operation $L$, Proposition~\ref{comparison} gives
\[
        U_{21}=A_2P_1,\qquad U_{21}L_{P_1}=L_{P_2}U_{21}.
\]
On $\R[t]$, creation and the unit determine the transport. On $\R[t,e^t]$, creation can leave an interval of choices, whereas the primitive based at zero and the unit still determine it. Example~\ref{flat} shows how the latter conclusion can fail for smooth functions.

\item \emph{Stochastic integration.} For Brownian shifts and Poisson intensity changes, the same polynomial $f$ specifies both terminal observables, and $f'$ specifies both predictable integrands (Theorem~\ref{charint}),
\[
    (A_T^X f)(X_T)-f(0)=\int_0^T(A_s^X f')(X_{s-})\,\dd X_s .
\]
For a centred L\'evy process of positive variance with all moments, the square-payoff test extends to each fixed polynomial of degree $p\ge2$ at one positive maturity (Theorem~\ref{single}). Only scaled Brownian motion and scaled compensated Poisson processes admit an exact representation. With individual unit-time Appell covariances, Theorem~\ref{decisioncost} gives sharp worst-case counts of one for testing the derivative and three for deciding existence. Theorem~\ref{statecost} shows that recovering the optimal integrand requires $p$ entries even at one prescribed state outside a finite exceptional set.

\item \emph{Restricted information.} A restricted mean determines an equivalence class. For independent standard Gaussians $Z_1,Z_2$ and a polynomial $F$, Proposition~\ref{diagonal} identifies what remains when the two means vary together,
\[
 \bigl(\E F(t+Z_1,t+Z_2)\bigr)_{t\in\R}
 \quad\longleftrightarrow\quad
 \E[F(Z_1,Z_2)\mid Z_1+Z_2] .
\]

\item \emph{Operations.} Transported multiplication always preserves equality of restricted means. For ordinary multiplication the admissible factors are the multipliers. In Gaussian and Poisson polynomial models with positive Poisson means, they are generated by linear forms and minimise variance among polynomials with the same restricted means (Theorem~\ref{general} and Section~\ref{comparisonprior}).

\item \emph{Recovery.} Testing selected coordinates gives as much information as varying their parameters freely (Theorem~\ref{main}). For random partitions of $n$, the least $r$ for which the joint distributions of the multiplicities of every choice of $r$ part sizes determine the partition law is of order $\sqrt n$ (Proposition~\ref{growth}).
\end{enumerate}

\subsection*{Further questions}
For Brownian motion and compensated Poisson processes, the isometry following \eqref{projectmulti} extends the representation to square-integrable functionals by approximation. Which deterministic perturbations suffice to recover the predictable integrand directly from the perturbed means, without first approximating the functional by polynomial cylinders? For a L\'evy process with jumps, suppose we can vary the intensity as a function of the jump size. Which finite collections of such perturbations recover all the integrands in the L\'evy--It\^o decomposition of a polynomial of given degree?

Corollary~\ref{logpgf} and Proposition~\ref{finitetests} leave a question about the parameter set. Can a family outside the two-jump model have polynomial logarithms of unbounded degree at infinitely many distinct parameters?

For an enlarged function space, which new relations among the retained parameters appear, and when is inversion continuous in the norms of interest? Even in Theorem~\ref{main}, stability under approximate data would require control of both the inverse Gram matrices and the interpolation in $q$. The analytic theory of such inverses and of the domains of the operations on completed spaces remains for separate work.

For geometric counts, ordinary multiplication of tail indicators takes the larger index, whereas the transported product adds the indices. In one coordinate,
\[
 \chi_a(y)=\one_{\{y\ge a\}},\qquad
 \chi_a\chi_b=\chi_{\max(a,b)},\qquad
 \chi_a\diamond_P\chi_b=\chi_{a+b}.
\]
Can one classify the corresponding multipliers on restricted parameter sets as explicitly as in Theorem~\ref{general}? The commutator identities \eqref{comm} depend on the choice of the probability law.

For $w_i=i$, let $\nu_r$ be the first weight at which tests of order $r$ fail to determine the partition law. Proposition~\ref{growth} gives
\[
 \frac{(r+1)(r+4)}{2r^2}\le\frac{\nu_r}{r^2}
       \le\frac{2(r+1)^2}{r^2}\qquad(r\ge1).
\]
Does $\nu_r/r^2$ have a limit? How does the growth change for other increasing sequences of weights?

\appendix

\section{An extension to other families of laws}\label{localproof}
The proof of Theorem~\ref{general} uses a specific derivative or difference for each coordinate. The more general argument below also covers gamma and negative binomial laws. In each case the key is to calculate the effect of multiplying an observable by a coordinate before averaging.

\subsection{A local test for commuting first-order operators}
What if multiplication by a coordinate still has a first-order differential expression, but the commutators in \eqref{comm} are no longer available? To isolate the terms of order $m$ at a point, we can test on a relation multiplied by $m-1$ linear factors vanishing there. Every derivative of lower order disappears. We need only enough points where the derivative coefficients form an invertible matrix to determine all polynomial relations on $U$.

\begin{theorem}
\leavevmode\label{localtheorem}Let $U\subseteq\R^d$ be nonempty and $I=I(U)\subseteq\R[u_1,\ldots,u_d]$. Consider commuting operators on this polynomial ring,
\[
 M_i=b_i(u)+\sum_{j=1}^d B_{ij}(u)\partial_{u_j},\qquad 1\le i\le d,
\]
with polynomial coefficients, where $b_i$ acts by multiplication. Write $M=(M_i)$, $b=(b_i)$ and $B=(B_{ij})$. Suppose that $U_*=\{u\in U:\det B(u)\ne0\}$ satisfies $I(U_*)=I$. Put
\[
 L=\{a\in\R^d:(a^\top B\nabla) I\subseteq I\}.
\]
Then
\begin{equation}\label{genoperator}
 \{F\in\R[y_1,\ldots,y_d]:F(M)I\subseteq I\}=\R[a\cdot y:a\in L].
\end{equation}
\end{theorem}
\begin{proof}
The set on the left is an algebra since the $M_i$ commute. Its linear forms are specified by $L$ because multiplication by $a\cdot b$ preserves $I$. Let $F$ belong to this algebra and have degree $m\ge1$, with leading homogeneous part $F_m$. Fix $u\in U_*$, $h\in I$ and $\xi\in\R^d$. Use $t$ for the variable on which the operators act and form
\[
               k(t)=h(t)\big(\xi\cdot(t-u)\big)^{m-1}.
\]
This polynomial belongs to $I$ and vanishes to order at least $m$ at $u$. In a product of $m$ of the $M_i$ only the terms with all $m$ derivatives falling on $k$ can survive at $u$. Thus
\begin{equation}\label{jet}
       0=(F(M)k)(u)
          =(m-1)!\,\nabla F_m(B(u)\xi)\cdot B(u)\nabla h(u).
\end{equation}
Indeed, for a monomial $y_{i_1}\cdots y_{i_m}$ exactly one derivative must hit $h$ and the other $m-1$ must hit distinct linear factors. There are $(m-1)!$ orders for these factors. Summing over the distinguished derivative gives \eqref{jet}.

Fix $z\in\R^d$. At each $u\in U_*$ take $\xi=B(u)^{-1}z$. The polynomial
$u\mapsto\nabla F_m(z)\cdot B(u)\nabla h(u)$ vanishes on $U_*$, hence on $U$. Thus $\nabla F_m(z)\in L$ for all $z$. It follows that $F_m$ is constant along $L^\perp$ and belongs to the right hand side of \eqref{genoperator}. Subtract $F_m$ and induct.
\end{proof}

For Theorem~\ref{general}, $B=\operatorname{diag}(v_1,\ldots,v_d)$ and $b_i=u_i$. Formula \eqref{jet} computes the principal part of a differential operator by testing it at a point. For the general symbol identities see Narv\'aez Macarro \cite[Proposition~2.1 and Theorem~2.2]{Narvaez}. No regularity of the zero set of $I$ is needed.

\subsection{When the variance is a quadratic function of the mean}
A useful source of such operators is a \emph{natural exponential family}. One starts with a fixed positive measure $\mu$, weights it by $e^{\theta y}$ and normalises to obtain a probability law. For a nondegenerate law its mean $u$ varies with $\theta$. We take $\theta$ in an open interval on which the normalising integral is finite. Expressing the variance as a function $V(u)$ of this mean gives exactly the coefficient of the derivative in the multiplication formula. A quadratic variance keeps the successive moments polynomial in $u$.

\begin{corollary}\label{qvf}
Suppose the coordinates are independent and each law belongs to a nondegenerate regular one-dimensional natural exponential family. On its open mean interval suppose its variance has the form $V_i(u)=\alpha_i u^2+\beta_i u+\gamma_i$ with $\alpha_i\ge0$. Then for every nonempty subset of the product of mean intervals the polynomial multipliers are given by \eqref{genoperator} with $B=\operatorname{diag}(V_i(u_i))$.
\end{corollary}
\begin{proof}
In one coordinate write the law as $e^{\theta y-\psi(\theta)}\mu(\dd y)$, where $\theta$ is in the interior of the domain of the log Laplace transform $\psi$. Then $u=\psi'(\theta)$ and $\dd u/\dd\theta=\psi''(\theta)=V(u)>0$. Differentiation under the integral, justified by exponential moments in a neighbourhood of $\theta$, gives
\[
            P(yF)=uPF+V(u)\partial_u PF .
\]
Taking $F(y)=y^h$ gives a recurrence for the moments $m_h(u)=P(y^h)(u)$,
\[
 m_0=1,\qquad m_{h+1}(u)=u\,m_h(u)+V(u)m_h'(u).
\]
When $V(u)=\alpha u^2+\beta u+\gamma$, each step raises the degree from $h$ to $h+1$ and multiplies the leading coefficient by $1+h\alpha>0$. This gives a polynomial bijection. Taking tensor products gives the required commuting operators, with $b_i=u_i$ and invertible $B$ throughout the domain. Apply Theorem~\ref{localtheorem}.
\end{proof}

For gamma laws of fixed shape $p>0$ the variance is $u^2/p$. For negative binomial laws of fixed shape $p>0$ it is $u+u^2/p$. Either kind may occur alongside the Gaussian and Poisson coordinates. For the classical theory of polynomial expansions in these families see Morris \cite[\S3]{Morris}. A binomial count with a fixed number of trials has finite support, and the full polynomial algebra of observables would have to be changed.

\section{A finite-dimensional extension of the count criterion}\label{germs}

The polynomial degree bound in Corollary~\ref{logpgf} places all the logarithms under consideration in one finite-dimensional space. The same proof works for a finite-dimensional space of analytic germs at $1$, once we use the factorisation \eqref{factorpgf}. A germ here means an analytic function near $1$, with two functions identified if they agree on a neighbourhood of $1$.

\begin{proposition}\label{finitegerms}
In Corollary~\ref{logpgf} replace the polynomial hypothesis by the following condition. For every $t$ in an infinite set $E\subset\R$, the real logarithm of $G_t$ just to the left of $1$ extends analytically to $1$, and the resulting germs span a finite-dimensional real vector space. Then the conclusion of the corollary holds.
\end{proposition}

\begin{proof}
Choose basis germs $g_1,\ldots,g_\ell$ from the family on $E$. They vanish at $1$. There are positive orders $k_1,\ldots,k_\ell$ for which the matrix $C=(g_j^{(k_i)}(1))_{i,j}$ is invertible. Otherwise the rows of all derivative orders would fail to span $\R^\ell$, giving a nontrivial linear combination of the germs with every Taylor coefficient zero.

Use the factorial cumulants $b_k$ of \eqref{factrec} to define, for \emph{every} $t\in\R$,
\[
 \alpha(t)=C^{-1}\big(b_{k_1}(t),\ldots,b_{k_\ell}(t)\big)^{\mathsf T},
 \qquad R_t(z)=\sum_{j=1}^{\ell}\alpha_j(t)g_j(z).
\]
On $E$ these are precisely the coordinates of the given logarithms. For every $k\ge1$, the function $b_k(t)-R_t^{(k)}(1)$ belongs to $\R[t,e^t]$ and vanishes on $E$. As in Corollary~\ref{logpgf} it vanishes everywhere.

Choose $0<\rho<1$ so that the basis germs are analytic on $|z-1|<\rho$. The recurrence \eqref{factrec} and the binomial argument in the corollary give
\[
              \E_t(1+s)^Y=\exp R_t(1+s),\qquad 0<s<\rho .
\]
Thus $G_t$ is analytic on $|z|<1+\rho$ and agrees with $\exp R_t$ on $|z-1|<\rho$. Fix $1-\rho<z<1$. Then $R_t(z)$ is real and belongs to $\R[t,e^t]$ as a function of $t$. Jensen's inequality and $G_t(z)\le1$ give
\[
      (2+2e^t)\log z\le R_t(z)=\log G_t(z)\le0 .
\]
As in Corollary~\ref{logpgf}, these bounds at both ends of the real line force the exponential polynomial to have the form
\[
                  R_t(z)=U(z)+e^t V(z).
\]
To recover \eqref{factorpgf}, put $u=e^t$, choose an integer $n>\max(1,u)$ and set $w=(n-u)/(n-1)$. Since $u+(n-1)w=n$, the affine dependence on $u$ gives, for $1-\rho<z<1$,
\[
 G_t(z)G_{\log w}(z)^{n-1}=G_0(z)^n
                   =\exp\{2n(z-1)+n(z^2-1)\}.
\]
Analyticity extends this identity to the unit disc.

The right side of \eqref{factorpgf} is the generating function of a sum of independent Poisson jumps of sizes $1,2$ with rates $2n,n$. By Cuppens's factor theorem \cite[Theorem~3]{Cuppens}, each factor has the same possible jump sizes up to translation. Both factors charge zero since the product has constant term $e^{-3n}$. As each is supported on $\N_0$, its minimum support point is zero and no translation occurs. Theorem~\ref{rateclassification} now applies.
\end{proof}

\section{Minimum numbers of Appell covariances}\label{countproofs}

\subsection{The placement of observations}
A fixed list is \emph{successful} if it determines all the centred moments through order $2n$ for every law with all moments. We call a sum compulsory for a class of lists if every list in that class contains a pair with that sum.

\begin{proposition}[Compulsory index sums]\label{compulsory}
Among successful fixed lists in the $n$ by $n$ square the compulsory sums are $2n-3,\ldots,2n$ for $n\ge3$, and all available sums for $n=1,2$. With unrestricted indices, among successful fixed lists of minimum length $2n-1$ the compulsory sums are $2n-1,2n$ for $n\ge2$ and just $2$ for $n=1$. In either setting each other sum can be omitted individually by a list of minimum length.
\end{proposition}

\begin{proof}
On the open family of Theorem~\ref{mom}, triangular inversion from moments to cumulants makes $\kappa_2,\ldots,\kappa_{2n}$ local coordinates. In the square suppose that a sum $m\ge 2n-3$ is missing. Vary $\kappa_m$ slightly. All entries of smaller sum stay fixed, and so do those of sum $m+1$ by the gap in \eqref{gram}. The only possible sums from $m+2$ onwards are $2n-1$ and $2n$, each with just one unordered pair. In increasing order adjust their leading cumulants to keep their entries fixed. All changes are small and remain in the open family. Thus two different moment vectors would give the same observations. This argument covers $n=1,2$ as well.

Fix $2\le m\le2n-4$. Choose one entry $G_{jk}$ for each index sum except $m$, so that
\[
      1\le j\le k\le n,\qquad j+k=r,\qquad
      r\in\{2,\ldots,2n\}\setminus\{m\}.
\]
At $r=m+2$ choose a second entry with a different unordered pair of indices. There are at least two such pairs in the square.

We can recover $\kappa_{m+1}$ while $\kappa_m$ is still unknown. Indeed, for $j+k=m+1$, \eqref{gram} gives
\[
      G_{jk}=\kappa_{m+1}+Q_{jk}(\kappa_2,\ldots,\kappa_{m-1}),
\]
where $Q_{jk}$ is a polynomial, zero for $m=2$. To recover $\kappa_m$ we use the two entries of sum $m+2$. For $m=2$ use $G_{22}-G_{13}=2\kappa_2^2$. For $m\ge3$ and $j+k=m+2$, expansion of \eqref{gram} gives
\[
 G_{jk}=\kappa_{m+2}
   +jk\,\one_{\{\min(j,k)\ge2\}}\kappa_2\kappa_m
   +R_{jk}(\kappa_2,\ldots,\kappa_{m-1}).
\]
Indeed, a block of size two chooses one label on each side, and the complementary block must also meet both sides. For $j\le k$ the displayed multiplier of $\kappa_2\kappa_m$ increases strictly with $j$. Subtraction therefore recovers $\kappa_m$ when $\kappa_2>0$. The usual recursion then resumes with $\kappa_{m+2}$. At zero variance all centred moments vanish.

Now allow unrestricted indices. A successful list of length $2n-1$ cannot have largest sum $M>2n$. Indeed, take $M+1$ distinct nodes symmetric about zero with positive weights of total mass one and mean zero. As before we have open cumulant coordinates through $M$. Fix $\kappa_{2n+1},\ldots,\kappa_{M-1}$ and keep one answer of sum $M$ constant by solving for $\kappa_M$. The target coordinates still range over an open set of dimension $2n-1$. The remaining $2n-2$ answers cannot distinguish its points by the level set argument of Theorem~\ref{mom}.

Consequently neither of the last two sums can be missing when $n\ge2$, since its leading cumulant could be varied without changing any answer. Every earlier $m\le2n-2$ can be omitted by using $(1,m+1)$ and $(2,m)$ at sum $m+2$ in the preceding construction. For $n=1$ the only possible sum is two.
\end{proof}

Proposition~\ref{compulsory} concerns lists fixed in advance. On particular inputs an adaptive rule may stop sooner. For instance $G_{11}=0$ alone identifies the centred moments of a point mass.

\subsection{Why two observations cannot decide existence}\label{decisionproof}

\begin{proof}[Proof of Theorem~\ref{decisioncost}]
Corollary~\ref{rowtest} gives both upper bounds. Brownian motion and a compensated Poisson process give different answers to \eqref{rowexactD}, so at least one observation is needed. For \eqref{rowexactH} we construct one law at which any choice of two entries admits a second law giving the opposite decision.

Let $X_t=c(N_t-\lambda t)$, where $N$ is Poisson of rate $\lambda>0$ and $c>0$. The mark measure is concentrated at $c$, so an exact integrand exists. At time one the exponent in \eqref{gram} is $\lambda(e^{cs}-1)(e^{ct}-1)$. Expanding the exponential gives, with $m=j+k$,
\[
 G_{jk}=c^m P_{jk}(\lambda),\qquad
 P_{jk}(\lambda)=\sum_{r=1}^{\min(j,k)}
               r!\,S(j,r)S(k,r)\lambda^r ,
\]
where $S(j,r)$ are Stirling numbers of the second kind. This is also the expansion obtained from the Poisson polynomial transform in Privault \cite[Proposition~4.1]{PrivBell} and Charlier orthogonality \cite[(3.3), (3.5) in the preprint]{LP}. In particular
\[
 P_{jk}(\lambda)=\lambda+A_{jk}\lambda^2+O(\lambda^3),
 \qquad A_{jk}=(2^j-2)(2^k-2)/2 .
\]

Take two distinct unordered pairs with sums $m,n$ and polynomials $P,Q$. Their Jacobian determinant in $(c,\lambda)$ is
\[
             c^{m+n-1}(mPQ'-nP'Q).
\]
For $m\ne n$ the leading term in brackets is $(m-n)\lambda$. For $m=n$ it is $m(A_Q-A_P)\lambda^2$, where $A_P,A_Q$ denote the quadratic coefficients. They are distinct because $2^j+2^{m-j}$ decreases strictly up to $\lfloor m/2\rfloor$. Thus at $c=1$ all these determinants are nonzero polynomials in $\lambda$ with integer coefficients. Taking any positive transcendental $\lambda_0$ makes every determinant nonzero at the same input.

Suppose a rule decides \eqref{rowexactH} with at most two observations. Run it at $(1,\lambda_0)$. Write $L$ for the list of pairs it uses, completing it to two distinct pairs if necessary. Add an independent compensated jump of size two and rate $\epsilon$, so
\[
                    \kappa_j=\lambda c^j+\epsilon\,2^j
                    \qquad(j\ge2).
\]
Write $G_{jk}(c,\lambda,\epsilon)$ for the two entries in this family. They extend polynomially to signed $\epsilon$. By the implicit function theorem we can vary $c$ and $\lambda$ near $(1,\lambda_0)$ while keeping both answers fixed,
\[
 G_{jk}\bigl(c(\epsilon),\lambda(\epsilon),\epsilon\bigr)
   =G_{jk}(1,\lambda_0,0)\qquad((j,k)\in L).
\]
For small positive $\epsilon$, both parameters remain positive and $c\ne2$. The determinant in the exactness test \eqref{rowexactH} changes from zero to a positive value,
\[
                 G_{11}G_{13}-G_{12}^2
                =4\lambda\epsilon c^2(c-2)^2>0 .
\]
The identical answers force the same successive choices and stopping decision. The rule cannot be correct for both laws.
\end{proof}

\subsection{Recovery at one state}\label{stateproof}
Recall from Section~\ref{entrycost} that $\tau=T-s$ is the time remaining, $q=\tau v$ is the variance of the remaining increment and $u_j=\E X_\tau^j/q$ for $j\ge2$. In the expansion \eqref{statevalue}, $\mathcal U_y$ lists the indices $j\ge3$ with nonzero coefficient and $h_y$ counts them. Write $\mathcal U=\mathcal U_y$, $h=h_y$ and $N=p+1$. In particular $N\in \mathcal U$. Throughout this subsection a generic rank is the largest rank attained on an open set of the moment coordinates. We first explain why a differential condition for a fixed list applies when the choice of indices is adaptive.

\begin{proof}[Proof of Theorem~\ref{statecost}]
The first $p$ entries of the first row suffice by \eqref{optimalrow}. For the lower bound fix any finite list and take $M$ at least $N$ and at least every index sum in the list. The coordinates
\[
            (q,u_3,\ldots,u_M),\qquad q>0,
\]
are equivalent to $\kappa_2,\ldots,\kappa_M$ by triangular inversion of the moments at time $\tau$. Since the process is centred, every block in the moment formula has size at least two. Hence for $j=a+b$,
\begin{equation}\label{entryform}
 G_{ab}=\kappa_j+Q_{ab}(\kappa_2,\ldots,\kappa_{j-2})
       =\frac q\tau u_j+q^2 \widetilde Q_{ab}(q,u_3,\ldots,u_{j-2}),
\end{equation}
where $u_2=1$ and $\widetilde Q_{ab}$ is a polynomial, zero for $j<4$. Indeed, $\tau\kappa_j$ equals $q u_j$ plus terms containing at least two moments of orders at most $j-2$. In particular $\partial_qG_{ab}$ is not the zero polynomial.

\smallskip
\noindent\emph{One law for all finite lists.}
Choose distinct jump sizes $z_i\in[1,2]$ and independent rates $\lambda_i$ uniform on $(2^{-i-1},2^{-i})$, $i\ge1$. We use this random choice only to select a law. For each realisation the compensated compound Poisson process has finite total rate, bounded jumps and all moments. Conditional on the rates after $M-1$,
\[
        \kappa_j=\sum_{i=1}^{M-1}\lambda_i z_i^j
                   +\sum_{i\ge M}\lambda_i z_i^j,\qquad 2\le j\le M .
\]
The coefficient matrix of the first $M-1$ rates is a Vandermonde matrix times an invertible diagonal matrix. Thus these cumulants have a density and vary over a local open set, as do the moment coordinates.

For each list consider its Jacobian and the Jacobian obtained by adjoining the scalar \eqref{statevalue}. Both have maximal rank outside the zero sets of nonzero minors. There are only countably many lists, so we may fix one law at which all these ranks are maximal simultaneously and every $\partial_qG_{ab}$ is nonzero.

Run a successful rule at this law. Let $L$ be the list of index pairs it actually selects and $\mathbf G_L=(G_{ab})_{(a,b)\in L}$ the corresponding observations. Throughout this argument we differentiate with respect to the moment coordinates, keeping the time $s$ and state $y$ fixed.

If adding the target increased the rank, varying the first $M-1$ rates would give, by the constant rank theorem, a local level set of the observations along which the target has nonzero derivative. Two points on this set would give identical answers at every step, hence identical choices, yet different values of \eqref{statevalue}. Thus adding the target leaves the rank unchanged,
\[
 \operatorname{rank}D(\mathbf G_L,H^*(s,y))
       =\operatorname{rank}D\mathbf G_L .
\]
Equivalently, the differential of the target lies in the span of the observation differentials,
\[
 \dd H^*(s,y)\in W,\qquad
 W=\operatorname{span}\{\dd G_{ab}:(a,b)\in L\}.
\]
Both ranks are maximal at this point, so the inclusion holds in a neighbourhood for the same fixed list. This is the necessary Jacobian condition for scalar identifiability, as in Meshkat, Sullivant and Eisenberg \cite[Definition~3.5 and Proposition~3.6 in the preprint]{MSE}. We keep this list fixed even if the rule chooses a different one at nearby laws. We impose no regularity on the rule.

\smallskip
\noindent\emph{Separating the terms of the payoff.}
Fix a point where both ranks are maximal and all the observed $q$-derivatives are nonzero. Scale the process by $c>0$ close to one and pull the differentials back to the original point. The differential of $G_{ab}$ is multiplied by $c^{a+b}$, so the span $W$ is unchanged. Since $u_j$ scales by $c^{j-2}$, the differential of the scaled target satisfies
\[
        \sum_{j\in \mathcal U} c^{j-2}
                   \frac{\Psi^{(j-1)}(y)}{(j-1)!}\,\dd u_j\in W
\]
for every $c$ close to one. Passing to the quotient by $W$ gives a polynomial in $c$ which vanishes on an interval. Each coefficient must therefore vanish in the quotient. Hence $\dd u_j\in W$ for every $j\in\mathcal U$.

These $h$ independent differentials all vanish on $\partial_q$. Since $N\in\mathcal U$, the list is nonempty. By \eqref{entryform} and the choice of point, each observation has nonzero $q$-derivative. The inclusion is therefore strict,
\[
 \operatorname{span}\{\dd u_j:j\in\mathcal U\}\subsetneq W,\qquad
 |L|\ge\dim W\ge h+1.
\]
Away from the zeros of the nonzero polynomial $\prod_{r=2}^p \Psi^{(r)}$, we have $h=p-1$. Evaluating a recovered polynomial at any such state also gives the lower bound for the whole polynomial.
\end{proof}

The lower bound still holds for processes with finitely many jump sizes, with no common upper bound on their number. To match the cumulants through order $M$, truncate the jumps after $K\ge M-1$ sizes and add $\delta\lambda_i$ to the first $M-1$ rates. The adjustments must replace the omitted contributions,
\[
 \sum_{i=1}^{M-1}\delta\lambda_i z_i^j
       =\sum_{i>K}\lambda_i z_i^j\qquad(2\le j\le M).
\]
The matrix on the left is invertible and the right side tends to zero as $K\to\infty$. The adjustments therefore tend to zero, so the corrected rates stay positive for large $K$. Thus, for a rule with a fixed worst-case budget, every successive finite list of answers is realisable within this smaller class. After the final answer the same local perturbations are available at the matching finite law.

\subsection{A finite test at exceptional states}
Keep $\mathcal U,h,N$ as above. Each ratio in \eqref{statevalue} contributes an independent differential. An entry of the corresponding sum may also involve other moments. The following test uses the full polynomial in \eqref{entryform} at the specified value of $\tau$.

\begin{proposition}[Attaining the lower bound]\label{attain}
The minimum number of observations at $y$ equals $h+1$ if and only if for each $j\in \mathcal U$ there is an unordered pair $(\ell,j-\ell)$ of positive indices such that
\begin{equation}\label{admissiblesplit}
                 G_{\ell,j-\ell}\in\R[q,u_t:t\in \mathcal U].
\end{equation}
If the smallest missing index $a$ in $\{3,\ldots,N\}\setminus \mathcal U$ exists and $a\le N-2$, attainment is possible only at finitely many rational values of $\tau$ in $(0,1)$.
\end{proposition}

\begin{proof}
Given such pairs, read $G_{11}$ to obtain $q$ and then read one chosen entry at each sum in $\mathcal U$ in increasing order. Equation \eqref{entryform} gives the next ratio at every step.

Conversely, suppose a rule succeeds with at most $h+1$ observations. Run it at the law selected in the proof of Theorem~\ref{statecost}. Let $L$ be the list of pairs selected by the rule and let $\mathbf G_L$ be the vector of their covariances. As in Section~\ref{stateproof}, choose $M\ge N$ so that $a+b\le M$ for all $(a,b)\in L$. The rank bound determines both the length of $L$ and the rank of the Jacobian $D\mathbf G_L$. Its row space contains all $h$ differentials,
\[
 |L|=\operatorname{rank}D\mathbf G_L=h+1,\qquad
 \dd u_j\in\operatorname{rowspan}(D\mathbf G_L)\quad(j\in\mathcal U).
\]
We may work over the field of rational functions in the moment coordinates, since generic rank is determined by polynomial minors. Restrict the rows to the columns for $q$ and the omitted $u_t$, $3\le t\le M$, $t\notin \mathcal U$. Their rank is one, since the kernel of this restriction on the row span contains all $h$ differentials and the $q$ column is nonzero. Every $2\times2$ minor on these columns therefore vanishes identically.

\smallskip
\noindent\emph{Excluding dependence on omitted ratios.}
Let $S$ be the largest observed sum and $F$ an entry of sum $S$. We have $S\ge N$ since the span contains $\dd u_N$. Take another entry of smaller sum, or subtract $F$ from another entry of the same sum if all sums coincide. The resulting polynomial $B$ is independent of $u_S$ by \eqref{entryform}. Its differential is nonzero by row independence, and $B$ is divisible by $q$, so $B_q\not\equiv0$. Subscripts here denote partial derivatives.

If $S\notin \mathcal U$, the minor on $q,u_S$ gives $-(q/\tau)B_q=0$, a contradiction. Hence $S=N$. For any omitted $t<S$ the minor
\[
                         F_q B_{u_t}-F_{u_t} B_q=0
\]
has coefficient $B_{u_t}/\tau$ at $u_S$. It follows that $B_{u_t}=0$ and then $F_{u_t}=0$. For any other observed entry $E$ and any omitted $t<S$, the vanishing minor gives
\[
                          F_q E_{u_t}-F_{u_t}E_q=0 .
\]
Since $F_{u_t}=0$ and $F_q\not\equiv0$, we have $E_{u_t}=0$. Thus no observed entry depends on an omitted ratio. By \eqref{entryform} every observed sum lies in $\{2\}\cup\mathcal U$, and each entry of sum in $\mathcal U$ satisfies \eqref{admissiblesplit}.

\smallskip
\noindent\emph{Which sums must occur?}
If no index is missing, the first row suffices. Otherwise let $a$ be the smallest missing index. For $j\in \mathcal U$ with $j\le a+1$ the first row already meets \eqref{admissiblesplit} by the gap in \eqref{entryform}. We show that at any sum $j\ge a+2$ at most one unordered split can avoid $u_a$.

Put $b=\min(a,j-a)$ and $c=j-b$, so $2\le b\le c$ and $c\ge3$. Colour $\ell$ of $j$ labels red and the others blue, where $1\le \ell\le\lfloor j/2\rfloor$. Let $\pi_\ell$ be the probability that a uniform $b$-subset and its complement both contain both colours. The coefficient of $q^2u_bu_c$ in $G_{\ell,j-\ell}$, with $u_2=1$, is
\begin{equation}\label{twoblocks}
                \frac{\binom jb}{(1+\one_{\{b=c\}})\tau^2}
                         (\pi_\ell-\tau).
\end{equation}
Indeed, \eqref{gram} counts partitions into two mixed blocks with weight $\tau^{-2}$ after substituting the leading moment terms. Inverting the moment of order $j$ in $\kappa_j$ subtracts all two-block partitions with weight $\tau^{-1}$. The denominator corrects for interchange of equal-sized blocks. Products with three or more blocks are divisible by $q^3$.

To count the failures put $f(r)=\binom rb+\one_{\{r>c\}}\binom rc$, with impossible choices counted as zero. Then
\[
                  1-\pi_\ell=\frac{f(\ell)+f(j-\ell)}{\binom jb}.
\]
A monochromatic $b$-block is counted first. A monochromatic $c$-block occupying its entire colour class has already been counted through its complement, which explains the strict inequality $r>c$. Write $\Delta f(r)=f(r+1)-f(r)$. Both terms of $f$ have nondecreasing first differences. For the second term these are zero up to $r=c-1$, then $c+1$ at $r=c$, then $\binom r{c-1}$ for $r\ge c+1$. For the first term the difference is $\binom r{b-1}$. When $\ell<\lfloor j/2\rfloor$, we have $j-\ell-1>\ell$ and $j-\ell-1\ge b$, so this difference is strictly larger at $j-\ell-1$ than at $\ell$. Subtracting the two failure probabilities now gives
\[
 \pi_{\ell+1}-\pi_\ell
  =\frac{\Delta f(j-\ell-1)-\Delta f(\ell)}{\binom jb}>0
       \qquad(1\le\ell<\lfloor j/2\rfloor).
\]
Thus $\pi_\ell$ increases strictly. Avoiding $u_a$ forces \eqref{twoblocks} to vanish, so at most one split at this sum can qualify.

Finally restrict the rows to columns $u_j$ with $j\in \mathcal U$ and $j\ge a+2$. They span every such column direction. Sums below $a+2$ contribute zero, and each higher sum in $\mathcal U$ contributes at most one row. Hence every such sum occurs. This proves necessity. If $a\le N-2$, taking $j=N$ forces $\tau=\pi_\ell$ for one of finitely many splits. These probabilities are rational and strictly less than one, since the larger colour class can contain a monochromatic $b$-subset. We have $\tau>0$ by assumption.
\end{proof}

Cancellation in \eqref{twoblocks} is a necessary condition. To apply Proposition~\ref{attain} one checks all coefficients in \eqref{admissiblesplit}. If $N-1$ is the only missing index, omit $G_{1,N-2}$ from the first $p$ entries of the first row. By \eqref{entryform} none of the remaining $p-1=h+1$ entries depends on $u_{N-1}$. These entries therefore attain the lower bound for every $\tau>0$. Example~\ref{quarticcost} shows how a lower missing index can make the answer depend on $\tau$.

\section{Determination by a primitive and one-sided sequences}\label{sequences}
Recall the setting of Proposition~\ref{anchor}. The two bijections $P,Q:V\to\SSS$ take the same vector to $1$ and give the same transported primitive. Thus $T=QP^{-1}$ fixes $1$ and commutes with integration $J$ from zero.

Proposition~\ref{anchor} is a special case of a convolution theorem of Jacob and Partington \cite[Definitions~2.1--2.2 and Theorem~2.3]{JP}. We give the reduction because no continuity of $T$ is assumed. Send each $f$ to its sequence of derivatives at zero,
\[
             Bf=(f^{(n)}(0))_{n\ge0}.
\]
By hypothesis $B$ is injective. Its range is stable under the left shift, induced by differentiation, and under the right shift $S(a_0,a_1,\ldots)=(0,a_0,a_1,\ldots)$, induced by $J$. After complexification, $U=BTB^{-1}$ is a linear operator on a subspace of all one-sided sequences and commutes with $S$.

An operator is \emph{causal} here if the first $N$ terms of the output are determined by the first $N$ terms of the input, for every $N$. Given $a$ in the domain, remove its first $N$ terms to obtain $b$. Stability under the left shift keeps $b$ in the domain. Since $U$ commutes with $S$, it preserves initial zeros,
\[
 \begin{aligned}
 a_0=\cdots=a_{N-1}=0
    &\ \Longrightarrow\ a=S^Nb\ \Longrightarrow\ Ua=S^NUb\\
    &\ \Longrightarrow\ (Ua)_0=\cdots=(Ua)_{N-1}=0 .
 \end{aligned}
\]
Applying this implication to the difference of two inputs proves causality. The cited theorem therefore gives
\[
             (Ua)_n=\sum_{j=0}^n g_j a_{n-j},
             \qquad g=U(1,0,\ldots).
\]
Since $T1=1$, the sequence $g$ equals $(1,0,\ldots)$. This proves $U=I$. Thus the absence of a continuity assumption is already covered by the sequence theorem.

For continuous operators on holomorphic function spaces, Nagnibida \cite[Theorem~1, (7) and Corollary~1]{Nagn} explicitly determines an operator commuting with integration by its value on $1$. He credits the case of base point zero to I.~Raichinov \cite[footnote~3 and reference~2]{Nagn}. See also Ivanov and Melikhov \cite[Theorem~2.2]{Ivan} for several variables and Tapdigoglu and Torebek \cite{TT} for the smooth Fr\'echet space on $[0,1]$. The finite Taylor identity underlying the argument has an algebraic form in \cite[Lemma~6.4]{Raab}.

For $\R[t,e^t]$ one can identify the sequence space explicitly. Write $Bf$ as the formal series $\sum_{n\ge0} f^{(n)}(0)z^n$, without factorials. Then
\[
 B(t^je^{kt}/j!)=\frac{z^j}{(1-kz)^{j+1}},\qquad j,k\ge0 .
\]
By partial fractions these images span $\R[z,(1-kz)^{-1}:k\ge1]$. Here $k=0$ gives the polynomials, and increasing $j$ gives successively all pole orders at $1/k$ for $k>0$. Each $\R[z]$-linear endomorphism of this localisation satisfies $qU(p/q)=pU(1)$ for every allowed fraction \cite{Stacks}. This argument concerns the action of $J$ alone. The map $B$ need not preserve pointwise products. Since its coefficients are derivatives without factorial denominators,
\[
 B(t^2)=2z^2\ne z^2=(Bt)^2.
\]
The injectivity of $B$ is essential. In Example~\ref{flat} the symbol of $bh_0$ varies with $a$, yet flatness of $h_0$ at zero gives the same derivative sequence for every $a$,
\[
                 T_a(bh_0)=a h_0,\qquad B(a h_0)=0,\qquad 0<a\le1 .
\]

% Keep each declaration and bibliography entry together.
\raggedbottom
\interlinepenalty=10000
\section*{Statements and Declarations}

\noindent\textbf{Funding.} This work received no specific funding.

\smallskip\noindent\textbf{Competing interests.} The author declares no competing interests.

\smallskip\noindent\textbf{Author contributions.} Elena Boguslavskaya conceived the research programme, directed the mathematical investigation and is responsible for the manuscript and the accompanying code.

\smallskip\noindent\textbf{Data and code availability.} The calculations use no external datasets. Online Resource~1 (\texttt{ESM\_1.zip}) contains a Python program, reference output, checksums and instructions. The program checks selected identities in Example~\ref{twoaverages}, Theorem~\ref{rateclassification} and Section~\ref{primitivefromzero}. It also verifies the quartic calculations in Section~\ref{productintegral} and Example~\ref{quarticcost} and the partition calculations at weights four, six and seven in Section~\ref{selectedcoords}, Proposition~\ref{growth} and Example~\ref{seven}.

\smallskip\noindent\textbf{Use of generative artificial intelligence.} The author used ChatGPT (OpenAI) to explore examples, develop and check mathematical arguments, search the literature, draft and revise the text, and write and test the verification program. Responsibility for the results, references and code rests with the author.

\begingroup
\renewcommand{\refname}{References}
\raggedbottom
\linespread{1.02}\selectfont

\endgroup
\end{document}